\documentclass[11pt,reqno]{amsart}
\usepackage[T1]{fontenc}
\usepackage{lmodern,amsmath,amssymb,amsthm,mathtools,microtype}
\usepackage[margin=1.08in]{geometry}
\usepackage{cite}
\usepackage[hidelinks]{hyperref}
\usepackage{booktabs,needspace}
\usepackage{embedfile}
\newtheorem{theorem}{Theorem}[section]
\newtheorem{mainthm}{Theorem}

\newtheorem{lemma}[theorem]{Lemma}
\newtheorem{proposition}[theorem]{Proposition}
\newtheorem{corollary}[theorem]{Corollary}
\theoremstyle{remark}

\newcommand{\C}{\mathbb C}
\newcommand{\E}{\mathbb E}
\newcommand{\D}{\mathbb D}
\newcommand{\T}{\mathbb T}
\newcommand{\N}{\mathbb N}
\newcommand{\supp}{\operatorname{supp}}
\newcommand{\norm}[1]{\lVert #1\rVert}
\title[Exact constants in the weighted BH inequality]{Exact Constants in the Weighted Bohnenblust--Hille Inequality}
\author[D. N\'u\~nez-Alarc\'on]{Daniel N\'u\~nez-Alarc\'on}
\address{Departamento de Matem\'aticas, Universidad Nacional de Colombia, Bogot\'a, Colombia}
\email{dnuneza@unal.edu.co}
\author[D. M. Pellegrino]{Daniel M. Pellegrino}
\address{Departamento de Matem\'atica, Universidade Federal da Para\'iba, Jo\~ao Pessoa, PB, Brazil}
\email{dmpellegrino@gmail.com}
\author[E. V. Teixeira]{Eduardo V. Teixeira}
\address{Department of Mathematics, Oklahoma State University, Stillwater, OK, USA}
\email{eduardo.teixeira@okstate.edu}
\date{}
\hypersetup{pdftitle={Exact Constants in the Weighted Bohnenblust-Hille Inequality},pdfauthor={Daniel Nunez-Alarcon, Daniel M. Pellegrino, Eduardo V. Teixeira}}
\begin{document}
\embedfile[filespec={\detokenize{verify_uniform43.py}},desc={Reproduction material}]{verify_uniform43.py}
\embedfile[filespec={\detokenize{verify_degrees35to42.py}},desc={Reproduction material}]{verify_degrees35to42.py}
\embedfile[filespec={\detokenize{verify_degree34.py}},desc={Reproduction material}]{verify_degree34.py}
\embedfile[filespec={\detokenize{weighted_bh_verify_33.py}},desc={Reproduction material}]{weighted_bh_verify_33.py}
\embedfile[filespec={\detokenize{weighted_bh_verify_32.py}},desc={Reproduction material}]{weighted_bh_verify_32.py}
\embedfile[filespec={\detokenize{weighted_bh_verify_31.py}},desc={Reproduction material}]{weighted_bh_verify_31.py}
\embedfile[filespec={\detokenize{weighted_bh_verify_30.py}},desc={Reproduction material}]{weighted_bh_verify_30.py}
\embedfile[filespec={\detokenize{weighted_bh_verify_29.py}},desc={Reproduction material}]{weighted_bh_verify_29.py}
\embedfile[filespec={\detokenize{verify_degree28_grouped.py}},desc={Reproduction material}]{verify_degree28_grouped.py}
\embedfile[filespec={\detokenize{verify_degree27_cross_grouped.py}},desc={Reproduction material}]{verify_degree27_cross_grouped.py}
\embedfile[filespec={\detokenize{verify_degree26_cross_grouped.py}},desc={Reproduction material}]{verify_degree26_cross_grouped.py}
\embedfile[filespec={\detokenize{verify_degree25_cross_grouped.py}},desc={Reproduction material}]{verify_degree25_cross_grouped.py}
\embedfile[filespec={\detokenize{verify_degree24_global_reoptimized.py}},desc={Reproduction material}]{verify_degree24_global_reoptimized.py}
\embedfile[filespec={\detokenize{verify_degree24_local_cross_grouped.py}},desc={Reproduction material}]{verify_degree24_local_cross_grouped.py}
\embedfile[filespec={\detokenize{verify_degree23_exact_profiles.py}},desc={Reproduction material}]{verify_degree23_exact_profiles.py}
\embedfile[filespec={\detokenize{verify_degree23_local.py}},desc={Reproduction material}]{verify_degree23_local.py}
\embedfile[filespec={\detokenize{verify_degree22.py}},desc={Reproduction material}]{verify_degree22.py}
\embedfile[filespec={\detokenize{verify_degree21_support.py}},desc={Reproduction material}]{verify_degree21_support.py}
\embedfile[filespec={\detokenize{verify_degree20_local_combined.py}},desc={Reproduction material}]{verify_degree20_local_combined.py}
\embedfile[filespec={\detokenize{verify_degree20_local_contraction.py}},desc={Reproduction material}]{verify_degree20_local_contraction.py}
\embedfile[filespec={\detokenize{verify_degree20_complete.py}},desc={Reproduction material}]{verify_degree20_complete.py}
\embedfile[filespec={\detokenize{verify_transition.py}},desc={Reproduction material}]{verify_transition.py}
\embedfile[filespec={\detokenize{verify_degree20_local_wiener.py}},desc={Reproduction material}]{verify_degree20_local_wiener.py}
\embedfile[filespec={\detokenize{verify_all.py}},desc={Reproduction material}]{verify_all.py}
\embedfile[filespec={\detokenize{verification_record.txt}},desc={Reproduction material}]{verification_record.txt}
\begin{abstract}
We settle the sharp-constant problem for the weighted polynomial Bohnenblust--Hille inequality of Carando, Defant and Sevilla-Peris in degrees $m\ge20$. The best constant is $(m+1)^{-1/2}$, and the nonzero extremizers are precisely the scalar multiples of coordinate powers. We also prove that, for every fixed $\beta>0$, the optimal constant in the analogous inequality is $(m+1)^{-\beta}$ for all sufficiently large $m$. Of independent interest is a refinement of Kulikov's coefficient inequality [Geom. Funct. Anal. \textbf{32} (2022), 938--949] for homogeneous polynomials, with a coefficient weight depending explicitly on the number of unit exponents. The refinement is used in the proof in degree $20$.
\end{abstract}
\maketitle
\section{Introduction}
Carando, Defant and Sevilla-Peris \cite{CDS} introduced a weighted Bohnenblust--Hille inequality for complex homogeneous polynomials. Their estimate holds without a restriction on the size of the supports of the monomials. We determine the best constant in this inequality for every degree $m\ge20$.

Let $\N=\{1,2,\ldots\}$, $\N_0=\N\cup\{0\}$, $\D=\{z\in\C:|z|<1\}$ and $\T=\partial\D$. For $n\in\N$, $\alpha\in\N_0^n$ and $z\in\C^n$, put
\[
 |\alpha|=\sum_{j=1}^n\alpha_j,\qquad z^\alpha=\prod_{j=1}^n z_j^{\alpha_j}.
\]
Throughout, $\log$ denotes the natural logarithm, $\log_2 x=\log x/\log 2$ for $x>0$, and $\mathbf1_E$ denotes the indicator of a condition $E$. We use $\E$ for expectation, $\Pr$ for probability, and $\delta_{ij}$ for the Kronecker delta. For a finite set $U$, $\sigma_U$ denotes normalized Haar measure on $\T^U$; if $U$ is empty, $\C^U$ and $\T^U$ are singletons and this measure has mass one. For each $m\in\N$, put $q_m=2m/(m+1)$. An $m$-homogeneous polynomial $P:\C^n\to\C$ has the form
\[
 P(z)=\sum_{|\alpha|=m}a_\alpha z^\alpha,\qquad a_\alpha\in\C.
\]
Write $\norm{P}_\infty=\sup_{z\in\D^n}|P(z)|$. By the maximum modulus principle this is also the maximum of $|P|$ on $\T^n$. The classical polynomial Bohnenblust--Hille inequality \cite{BH} asserts that
\begin{equation}\label{eq:classical}
 \left(\sum_{|\alpha|=m}|a_\alpha|^{q_m}\right)^{1/q_m}
 \le D_m\norm{P}_\infty,
\end{equation}
where $D_m$ is the least constant valid for every $n\in\N$ and every such polynomial.

For $\alpha\in\N_0^n$, put
\[
 d(\alpha)=\prod_{j=1}^n(1+\alpha_j).
\]
The weight $d(\alpha)^{-1/2}$ arises from Helson's inequality \cite{Helson}: for every analytic polynomial $f(z)=\sum_\alpha c_\alpha z^\alpha$ on $\C^n$,
\begin{equation}\label{eq:helson-intro}
 \left(\sum_\alpha\frac{|c_\alpha|^2}{d(\alpha)}\right)^{1/2}
 \le\int_{\T^n}|f(z)|\,d\sigma_n(z),
\end{equation}
where $\sigma_n$ is normalized Haar measure on $\T^n$ (and $\sigma_0$ is the unit mass on the singleton $\T^0$). For comparison, the unweighted homogeneous $L^1$--$L^2$ estimate of Bayart \cite{Bayart} is
\[
 \left(\sum_{|\alpha|=m}|a_\alpha|^2\right)^{1/2}
 \le 2^{m/2}\int_{\T^n}|P(z)|\,d\sigma_n(z).
\]
Using \eqref{eq:helson-intro} in place of Bayart's estimate, Carando, Defant and Sevilla-Peris \cite[Theorem~2.1]{CDS} obtained, for $m\ge2$, the inequality
\begin{equation}\label{eq:CDS}
 \left(\sum_{|\alpha|=m}
 \left(\frac{|a_\alpha|}{\sqrt{d(\alpha)}}\right)^{\frac{2m}{m+1}}\right)^{\frac{m+1}{2m}}
 \le m^{\frac{m-1}{2m}}\left(1+\frac1{m-1}\right)^{m-1}\norm{P}_\infty.
\end{equation}
The constant on the right is asymptotic to $e\sqrt m$.\footnote{The factor printed in \cite[Theorem~2.1]{CDS}, namely $(1-1/(m-1))^{m-1}$, is a misprint: it vanishes for $m=2$. The final polarization estimate in their argument can be obtained directly by Cauchy's inequality: if $T$ is the symmetric $m$-linear form associated with $P$, then the coefficient of $t$ in $P(z+ty)$ is $mT(z,\ldots,z,y)$. For $z,y\in\overline\D^n$, taking the Cauchy radius $1/(m-1)$ gives $|T(z,\ldots,z,y)|\le (1+1/(m-1))^{m-1}\norm{P}_\infty$. This gives \eqref{eq:CDS} with the remaining factor from their proof.}

Let $W_m$ denote the least constant, uniform in the dimension, in the weighted inequality
\begin{equation}\label{eq:original}
 \left(\sum_{|\alpha|=m}\frac{|a_\alpha|^{q_m}}{d(\alpha)^{q_m/2}}\right)^{1/q_m}
 \le W_m\norm{P}_\infty.
\end{equation}
Let $e_j$ denote the $j$th coordinate vector in $\C^n$. Since $d(me_1)=m+1$, the polynomial $P(z)=z_1^m$ yields
\[
 \frac1{\sqrt{m+1}}\le W_m\le m^{\frac{m-1}{2m}}\left(1+\frac1{m-1}\right)^{m-1}\qquad(m\ge2).
\]
The ratio of the upper bound to the lower bound is of order $m$. For $\beta\ge0$, let $W_{m,\beta}$ be the least constant, uniform in $n\in\N$, such that
\begin{equation}\label{eq:general}
 \left(\sum_{|\alpha|=m}\frac{|a_\alpha|^{q_m}}{d(\alpha)^{\beta q_m}}\right)^{1/q_m}
 \le W_{m,\beta}\norm{P}_\infty
\end{equation}
for every $m$-homogeneous polynomial $P:\C^n\to\C$. In this notation $W_m=W_{m,1/2}$ and $W_{m,0}=D_m$. The coordinate power $z_1^m$ gives $W_{m,\beta}\ge(m+1)^{-\beta}$.

The support-restricted problem that motivated \cite{CDS} concerns the unweighted coefficient inequality when each monomial involves at most a fixed number of variables. Degree-independent bounds in this setting were obtained in \cite{MNP}, and asymptotic contractivity for each fixed support bound was established in \cite{CNS}. For further support-sensitive inequalities, see \cite{DGMMM}. Exact contractivity for prescribed finite monomial sets in the unweighted inequality is studied in \cite{PTrigid}. Here the divisor weight allows us to treat arbitrary monomial supports.

We also consider weights that vary with the degree. Section~\ref{sec:transition} relates the threshold for the identity $W_{m,\beta}=(m+1)^{-\beta}$ to the growth of the classical constants $D_m$. In particular, a threshold of order $\beta^{-1}$ as $\beta\downarrow0$ would imply that the sequence $(D_m)$ is bounded.

\section{Main results}
For fixed $\beta>0$, the coordinate powers are the only extremizers in all sufficiently large degrees.

\begin{mainthm}\label{thm:fixed}
For every $\beta>0$ there exists an integer $M(\beta)$ such that, for every $m\ge M(\beta)$,
\[
 W_{m,\beta}=(m+1)^{-\beta}.
\]
For $\beta=1/2$, the choice $M(1/2)=43$ is admissible. For every $m\ge M(\beta)$ and $n\in\N$, equality in \eqref{eq:general} for a nonzero $m$-homogeneous polynomial holds if and only if $P(z)=c z_j^m$ for some $j\in\{1,\ldots,n\}$ and $c\in\C\setminus\{0\}$.
\end{mainthm}
For the weight $d(\alpha)^{-1/2}$, we treat the degrees from $20$ to $42$ by finite comparisons.

\begin{mainthm}\label{thm:explicit}
For every integer $m$ with $20\le m\le42$,
\[
 W_m=\frac{1}{\sqrt{m+1}}.
\]
In each finite dimension $n$, the nonzero extremizers are precisely the polynomials $P(z)=cz_j^m$, where $c\in\C\setminus\{0\}$ and $1\le j\le n$.
\end{mainthm}
Theorems~\ref{thm:fixed} and \ref{thm:explicit} thus give the sharp constant and the equality characterization for every $m\ge20$ when $\beta=1/2$. For $\beta>0$, denote by $m_0(\beta)$ the least positive integer from which the formula $W_{m,\beta}=(m+1)^{-\beta}$ holds for every subsequent degree. The threshold $M(\beta)$ in Theorem~\ref{thm:fixed} also ensures the equality characterization. Put $m_0=m_0(1/2)$. Theorems~\ref{thm:fixed} and \ref{thm:explicit}, together with the quadratic example in Section~\ref{sec:quadratic} give $3\le m_0\le20$.

For $0<u\le2$ and an analytic polynomial $F:\C^n\to\C$, write
\[
 \norm{F}_u=\left(\int_{\T^n}|F|^u\,d\sigma_n\right)^{1/u},\qquad c=2/u.
\]
For $c\ge1$, put $d_c(0)=1$, $d_c(j)=\prod_{h=1}^j(1+(c-1)/h)$ for $j\in\N$, and $d_c(\alpha)=\prod_{i=1}^n d_c(\alpha_i)$ for $\alpha\in\N_0^n$. In this notation the polydisc form of Kulikov's coefficient inequality \cite[Theorem~5.1]{Kulikov} is
\[
 \sum_{\alpha}\frac{|b_\alpha|^2}{d_c(\alpha)}\le\norm{F}_u^2,\qquad F(z)=\sum_\alpha b_\alpha z^\alpha.
\]
Let $A_u$ denote the optimal lower constant in the Khintchine inequality for Steinhaus variables \cite{KK,Sawa}, that is, the largest number for which
\[
 A_u\left(\sum_{i=1}^n|b_i|^2\right)^{1/2}\le
 \left(\int_{\T^n}\left|\sum_{i=1}^n b_i z_i\right|^u\,d\sigma_n(z)\right)^{1/u}
\]
for every $n\in\N$ and $b_1,\ldots,b_n\in\C$. Write $\supp\alpha=\{i:\alpha_i>0\}$, $s(\alpha)=|\supp\alpha|$, and $n_1(\alpha)=|\{i:\alpha_i=1\}|$.

To prove Theorem~\ref{thm:explicit} in degree 20, we establish the following refinement of Kulikov's inequality.

\begin{mainthm}\label{thm:homogeneous-unified}
Let $0<u\le2$ and $c=2/u$. For every homogeneous polynomial $F:\C^n\to\C$ of degree $d\ge1$, with $F(z)=\sum_{|\alpha|=d}b_\alpha z^\alpha$, we have
\begin{equation}\label{eq:stopped-kulikov}
 \sum_{|\alpha|=d}\frac{|b_\alpha|^2}{d_c(\alpha)}
 \left(1+(cA_u^2-1)\frac{n_1(\alpha)}{s(\alpha)}\right)
 \le\norm{F}_u^2.
\end{equation}
\end{mainthm}

\section{Estimates for homogeneous polynomials}\label{sec:auxiliary}
The estimates in this section depend on the sizes of the monomial supports, not on the number of variables.

Given an $m$-homogeneous polynomial $P$ as above and $1\le k\le m$, write $a^{[k]}=(a_\alpha)_{|\alpha|=m,\ s(\alpha)=k}$. An empty coefficient vector has norm zero. For a finite coefficient vector $x$ and $1\le q<\infty$, write $\norm{x}_q=(\sum_i|x_i|^q)^{1/q}$. Let $B_k$ be the least constant, uniform in the positive integers $n_1,\ldots,n_k$, in the inequality
\[
 \left(\sum_{i_1=1}^{n_1}\cdots\sum_{i_k=1}^{n_k}
 |T(e_{i_1},\ldots,e_{i_k})|^{q_k}\right)^{1/q_k}
 \le B_k\norm{T},
\]
for complex $k$-linear forms $T:\C^{n_1}\times\cdots\times\C^{n_k}\to\C$, where $\norm{T}$ is the supremum of $|T|$ over the product of the closed unit polydiscs and $e_{i_j}$ is the corresponding coordinate vector. We use the coloring argument of \cite{CNS,MNP}.
\Needspace{10\baselineskip}
\begin{lemma}\label{lem:layer}
For every $m$-homogeneous polynomial $P:\C^n\to\C$ and every $1\le k\le m$,
\[
 \norm{a^{[k]}}_{q_k}\le (2em)^k\norm{P}_\infty.
\]
More precisely, for $1\le k\le m$,
\begin{equation}\label{eq:layer-sharp}
 \norm{a^{[k]}}_{q_k}\le L_{m,k}\norm{P}_\infty,
 \qquad L_{m,k}=B_k\left(\frac{k^k}{k!}\binom{m-1}{k-1}\right)^{1/q_k}.
\end{equation}
For $k=1$, the sharper estimate $\norm{a^{[1]}}_1\le\norm{P}_\infty$ holds.
\end{lemma}
\begin{proof}
To estimate the pure coefficients, average each coordinate independently over the $m$th roots of unity. The resulting polynomial is $\sum_j a_{me_j}z_j^m$, whose supremum norm equals $\sum_j|a_{me_j}|$. This average has norm at most $\norm{P}_\infty$.

For a support of size $k$, assign each of the $n$ coordinates independently and uniformly to one of $k$ labeled blocks $U_1,\ldots,U_k$. Fix a composition $d_1+\cdots+d_k=m$ with all $d_j\ge1$. For $z\in\C^n$ and $\zeta\in\T^k$, define $z(\zeta)_i=\zeta_j z_i$ if $i\in U_j$. The polynomial
\[
 P_{d_1,\ldots,d_k}(z)=\int_{\T^k}P(z(\zeta))\prod_{j=1}^k\overline{\zeta_j}^{d_j}\,d\sigma_k(\zeta)
\]
has degree $d_j$ in the variables of $U_j$ and norm at most $\norm{P}_\infty$. Average it in each coordinate of $U_j$ over the $d_j$th roots of unity. The remaining polynomial is
\[
 \sum_{i_1\in U_1,\ldots,i_k\in U_k}
 a_{d_1e_{i_1}+\cdots+d_ke_{i_k}}
 z_{i_1}^{d_1}\cdots z_{i_k}^{d_k},
\]
and its norm is at most $\norm{P}_\infty$. If a block is empty the sum is zero. Otherwise, the coordinatewise power maps are onto the corresponding closed polydiscs. Thus the $k$-linear form $T:\prod_{j=1}^k\C^{U_j}\to\C$ given by
\[
 T(x^{(1)},\ldots,x^{(k)})=\sum_{i_1\in U_1,\ldots,i_k\in U_k}
 a_{d_1e_{i_1}+\cdots+d_ke_{i_k}} x_{i_1}^{(1)}\cdots x_{i_k}^{(k)}
\]
has norm at most $\norm{P}_\infty$, with the supremum norm on each factor.

Applying the multilinear Bohnenblust--Hille inequality to $T$ and raising to $q_k$ gives
\[
 \sum_{i_1\in U_1,\ldots,i_k\in U_k}
 |a_{d_1e_{i_1}+\cdots+d_ke_{i_k}}|^{q_k}
 \le B_k^{q_k}\norm{P}_\infty^{q_k}.
\]
Sum over the $\binom{m-1}{k-1}$ compositions. Each monomial with support of size $k$ is counted once if its active coordinates occupy distinct blocks, and not at all otherwise. This event has probability $k!/k^k$. Taking the expectation of the sum yields
\[
 \frac{k!}{k^k}\norm{a^{[k]}}_{q_k}^{q_k}
 \le \binom{m-1}{k-1}(B_k\norm{P}_\infty)^{q_k}.
\]
Taking the $q_k$th root gives \eqref{eq:layer-sharp}. For the coarser estimate use $B_k\le2^k$ (see \cite{BPS}), $k^k/k!\le e^k$ and $\binom{m-1}{k-1}\le m^{k-1}$. Since $q_k\ge1$ and $m\ge1$,
\[
 L_{m,k}\le 2^k(e^k m^{k-1})^{1/q_k}
 \le 2^k e^k m^{k-1}\le (2em)^k.
\]
\end{proof}

For an $m$-homogeneous polynomial $P$, write $\norm{P}_2$ for its $L^2$ norm on $\T^n$ with normalized Haar measure. By Parseval's identity,
\begin{equation}\label{eq:parseval}
 \norm{P}_2^2=\sum_{|\alpha|=m}|a_\alpha|^2\le\norm{P}_\infty^2.
\end{equation}
\begin{lemma}\label{lem:divisor-weight}
For $|\alpha|=m$ and $s(\alpha)=k$,
\begin{equation}\label{eq:weight}
 d(\alpha)\ge 2^{k-1}(m-k+2),\qquad d(\alpha)\ge2^k.
\end{equation}
\end{lemma}
\begin{proof}
If $u,v$ are two positive entries of $\alpha$, then
\[
 (u+1)(v+1)-2(u+v)=(u-1)(v-1)\ge0.
\]
Replacing $u,v$ by $u+v-1,1$ preserves their sum and does not increase $d(\alpha)$. Repeating the replacement on pairs of entries greater than one gives the positive entries $m-k+1,1,\ldots,1$. Consequently
\[
 d(\alpha)\ge(m-k+2)2^{k-1}\ge2^k.
\]
For $2\le k<m$, we also have
\[
 \frac{2^k(m-k+1)}{2^{k-1}(m-k+2)}\ge1.
\]
In particular, $d(\alpha)\ge2m$ whenever $k\ge2$.
\end{proof}

Fix $\beta>0$. Degree thresholds and implicit constants may depend on $\beta$, but not on the dimension. For an $m$-homogeneous polynomial $P$, define
\[
 J_{m,\beta}(P)=\left(\sum_{|\alpha|=m}
 |a_\alpha|^{q_m}\left(\frac{m+1}{d(\alpha)}\right)^{\beta q_m}\right)^{1/q_m}.
\]
For nonzero $P$, we may normalize $\norm{P}_\infty=1$. For a subset $E\subset\{\alpha\in\N_0^n:|\alpha|=m\}$, write $J_{m,\beta}(P;E)$ for the same norm with the sum restricted to $E$.

Put $K=\lceil(80/\beta)\log_2 m\rceil$.

\begin{lemma}\label{lem:tail}
For all sufficiently large $m$ and all $P$ with $\norm{P}_\infty=1$,
\[
 J_{m,\beta}(P;\{\alpha:s(\alpha)>K\})\le m^{-12}.
\]
\end{lemma}
\begin{proof}
Put $H=\lfloor m^{2/3}\rfloor$. For all sufficiently large $m$, $2\le K<H<m$. For $k\le m$, put $\theta=k/m$. The identity
\[
 \frac{\theta}{q_k}+\frac{1-\theta}{2}
 =\frac{k+1}{2m}+\frac{m-k}{2m}
 =\frac{m+1}{2m}=\frac1{q_m}
\]
allows interpolation between Lemma~\ref{lem:layer} and \eqref{eq:parseval}. In particular,
\[
 \norm{a^{[k]}}_{q_m}
 \le \norm{a^{[k]}}_{q_k}^{k/m}\norm{a^{[k]}}_2^{1-k/m}
 \le \big((2em)^k\big)^{k/m}=(2em)^{k^2/m}.
\]
For $K<k\le H$, the first bound in \eqref{eq:weight} and $H=o(m)$ give
\[
 J_{m,\beta}(P;\{s(\alpha)=k\})
 \le 4^\beta\,2^{-\beta k}\exp\left(\frac{k^2}{m}\log(2em)\right).
\]
Since $k/m\le m^{-1/3}$ and $m^{-1/3}\log(2em)\to0$, the exponential is at most $2^{\beta k/2}$ for all such $k$ when $m$ is sufficiently large. By the triangle inequality the contribution of these layers is at most
\[
 4^\beta\sum_{k>K}2^{-\beta k/2}
 =\frac{4^\beta 2^{-\beta(K+1)/2}}{1-2^{-\beta/2}}
 \le\frac{4^\beta}{1-2^{-\beta/2}}m^{-40},
\]
where we used $K\ge(80/\beta)\log_2 m$.

For $s(\alpha)>H$, the second bound in \eqref{eq:weight} and the subexponential estimate in \cite[Theorem~1.1]{BPS} give an upper bound of
\[
 (m+1)^\beta\,2^{-\beta H}D_m
 \le (m+1)^\beta\,2^{-\beta H} C\exp(C\sqrt{m\log(m+1)}).
\]
Since $\sqrt{m\log(m+1)}=o(H)$, this term is smaller than any negative power of $m$. Combining the two ranges proves the lemma.
\end{proof}

\begin{lemma}\label{lem:localize}
Put $\eta=(1-2^{-2\beta})/4$ and $R_1=\sum_{s(\alpha)=1}|a_\alpha|^2$. For all sufficiently large $m$ and all $P$ with $\norm{P}_\infty=1$,
\begin{equation}\label{eq:localize}
 J_{m,\beta}(P)^{q_m}\le 1-\eta(1-R_1)+2m^{-10}.
\end{equation}
\end{lemma}
\begin{proof}
Put $R=\sum_{2\le s(\alpha)\le K}|a_\alpha|^2$. By \eqref{eq:parseval}, $R_1+R\le1$. The pure-power projection has coefficient $\ell_1$ norm at most one by Lemma~\ref{lem:layer}, and its normalized weight is one. Write $x_1=a^{[1]}$. Since $1/q_m=1/m+(1-1/m)/2$, interpolation gives
\[
 \norm{x_1}_{q_m}^{q_m}\le
 \norm{x_1}_1^{q_m/m}\norm{x_1}_2^{q_m(1-1/m)}
 \le R_1^{q_m(1-1/m)/2}.
\]
The weight of each pure power is one, and $q_m(1-1/m)/2=(m-1)/(m+1)$. Therefore
\begin{equation}\label{eq:pure-layer}
 J_{m,\beta}(P;\{s(\alpha)=1\})^{q_m}
 \le R_1^{a_m},\qquad a_m=\frac{m-1}{m+1}.
\end{equation}
For the vector $x$ of coefficients with $2\le s(\alpha)\le K$, we have $q_k\le q_K$ for each $k\le K$. The triangle inequality for the disjoint layers and Lemma~\ref{lem:layer} therefore give
\[
 \norm{x}_{q_K}\le\sum_{k=2}^K\norm{a^{[k]}}_{q_K}
 \le\sum_{k=2}^K\norm{a^{[k]}}_{q_k}\le K(2em)^K.
\]
By definition $\norm{x}_2=\sqrt R$.
Since $1/q_m=(K/m)/q_K+(1-K/m)/2$,
\[
 \norm{x}_{q_m}\le\norm{x}_{q_K}^{K/m}\norm{x}_2^{1-K/m}
 \le\left(K(2em)^K\right)^{K/m}R^{(1-K/m)/2}.
\]
Using $d(\alpha)\ge2m$ on this range and raising the resulting weighted norm estimate to $q_m$ gives
\begin{align*}
 J_{m,\beta}(P;\{2\le s(\alpha)\le K\})^{q_m}&\le c_m R^{b_m},\\
 b_m&=\frac{m-K}{m+1},\\
 c_m&=\left(\frac{m+1}{2m}\right)^{\beta q_m}
       \left(K(2em)^K\right)^{q_m K/m}.
\end{align*}
Since $K=O_\beta(\log m)$,
\[
 \log c_m=\beta q_m\log\frac{m+1}{2m}
 +\frac{2K}{m+1}\bigl(\log K+K\log(2em)\bigr)
 \longrightarrow -2\beta\log2.
\]
Thus $c_m\to2^{-2\beta}=1-4\eta$ and $b_m=1-(K+1)/(m+1)\to1$. In particular, $c_m\le1-3\eta$ for large $m$. If $R\ge m^{-12}$, then
\[
 R^{b_m-1}\le \exp\left(\frac{12(K+1)\log m}{m+1}\right)\le\frac{1-2\eta}{1-3\eta}
\]
for sufficiently large $m$, whence $c_mR^{b_m}\le(1-2\eta)R$. If $R<m^{-12}$, choose $m$ large enough that $b_m\ge5/6$ and $c_m\le1$. Then $c_mR^{b_m}\le m^{-12b_m}\le m^{-10}$. Thus in either case the contribution of the mixed layers up to $K$ is at most $(1-2\eta)R+m^{-10}$.

The disjoint coefficient ranges contribute additively to the $q_m$th power of $J_{m,\beta}(P)$. Lemma~\ref{lem:tail} bounds the remaining contribution by $m^{-12q_m}\le m^{-10}$. Hence
\[
 J_{m,\beta}(P)^{q_m}\le R_1^{a_m}+(1-2\eta)(1-R_1)+2m^{-10}.
\]
Concavity gives $R_1^{a_m}\le1-a_m(1-R_1)$. Substituting this estimate in the last inequality yields
\[
 J_{m,\beta}(P)^{q_m}\le1-(a_m-1+2\eta)(1-R_1)+2m^{-10}.
\]
For all large $m$, $a_m\ge1-\eta$, so $a_m-1+2\eta\ge\eta$.
\end{proof}

\section{The equality case}\label{sec:localization}
We estimate the remainder obtained by subtracting a coordinate power.
\begin{lemma}\label{lem:local}
If $P:\C^n\to\C$ is $m$-homogeneous, $\norm{P}_\infty\le1$ and $P(z)=(1-\delta)z_1^m+Q(z)$, where $0\le\delta\le1$ and $Q$ has no $z_1^m$ term, then
\[
 \norm{Q}_\infty\le 2m\delta.
\]
\end{lemma}
\begin{proof}
If $n=1$, then $Q=0$. Otherwise fix $w\in\T^{n-1}$ and let $h(t)=P(1,tw)$ for $t\in\C$. For $|t|\le1$ we have $|h(t)|\le1$, and $h(0)=1-\delta$. If $h(t)=1-\delta+\sum_{r=1}^m b_r t^r$, then on the unit circle
\[
 1-\operatorname{Re}h(e^{it})=\delta-\frac12
 \sum_{r=1}^m(b_re^{irt}+\overline{b_r}e^{-irt}).
\]
This is nonnegative and has mean $\delta$. Orthogonality of the exponentials gives, for $1\le r\le m$,
\[
 |b_r|=2\left|\int_0^{2\pi}(1-\operatorname{Re}h(e^{it}))e^{-irt}\frac{dt}{2\pi}\right|
 \le 2\int_0^{2\pi}(1-\operatorname{Re}h(e^{it}))\frac{dt}{2\pi}=2\delta.
\]
Summing over $r$ gives $|Q(1,w)|=|\sum_{r=1}^m b_r|\le2m\delta$. For any $z\in\T^n$, homogeneity gives $Q(z)=z_1^mQ(1,z_2/z_1,\ldots,z_n/z_1)$. The maximum modulus principle now gives the assertion.
\end{proof}

\begin{lemma}\label{lem:extremal-test}
Let $m\ge2$, $\beta\ge0$, $0\le\varepsilon\le1$, and $C\ge0$. Suppose that every $m$-homogeneous polynomial $P$ with $\norm{P}_\infty=1$ and $J_{m,\beta}(P)\ge1$ has, after a permutation of the coordinates and multiplication by a scalar of modulus one, the form
\[
 P=(1-\delta)z_1^m+Q,\qquad 0\le\delta\le\varepsilon,
\]
where $Q$ has no $z_1^m$ term and $J_{m,\beta}(Q)^{q_m}\le C\delta^{q_m}$. If $\varepsilon=0$ or
\begin{equation}\label{eq:common-test}
 C\varepsilon^{q_m}<1-(1-\varepsilon)^{q_m},
\end{equation}
then $J_{m,\beta}(P)\le\norm{P}_\infty$ for every $m$-homogeneous polynomial $P$. Equality for nonzero $P$ holds only for scalar multiples of coordinate powers.
\end{lemma}
\begin{proof}
Write $q=q_m$. The normalized weight of $z_1^m$ is one, so
\[
 J_{m,\beta}(P)^q\le(1-\delta)^q+C\delta^q.
\]
Put $f(t)=1-(1-t)^q$ for $0\le t\le1$. Since $f$ is concave and $f(0)=0$, we have
\[
 \frac{f(t)}t\ge\frac{f(s)}s>0\qquad(0<t\le s\le1).
\]
As $q>1$, it follows that
\[
 \frac{t^q}{f(t)}=\frac{t^{q-1}}{f(t)/t}
 \le\frac{s^{q-1}}{f(s)/s}=\frac{s^q}{f(s)}.
\] If $0<\delta\le\varepsilon$, condition \eqref{eq:common-test} gives
\[
 \frac{C\delta^q}{1-(1-\delta)^q}
 \le\frac{C\varepsilon^q}{1-(1-\varepsilon)^q}<1.
\]
Hence $J_{m,\beta}(P)^q<1$, contrary to the hypothesis. Thus $\delta=0$ (also when $\varepsilon=0$), and Lemma~\ref{lem:local} gives $Q=0$. For every normalized polynomial $P$, either $J_{m,\beta}(P)<1$ or $P$ is a unimodular multiple of a coordinate power. Since $J_{m,\beta}(cz_j^m)=|c|=\norm{cz_j^m}_\infty$, homogeneity proves both assertions.
\end{proof}

\begin{lemma}\label{lem:criterion}
Let $m\ge3$ and $\beta\ge0$. Suppose that $J_{m,\beta}(S)\le2\norm{S}_\infty$ for every $m$-homogeneous polynomial $S$ in every finite dimension. If $\norm{P}_\infty=1$, $J_{m,\beta}(P)\ge1$, and for some $0\le\varepsilon\le1$,
\[
 \max_j |a_{me_j}|\ge1-\varepsilon,\qquad (4m)^{q_m}\varepsilon^{q_m-1}<1,
\]
then $P$ is a unimodular multiple of a pure power of a coordinate function.
\end{lemma}
\begin{proof}
After permuting coordinates and rotating the scalar, write $P=(1-\delta)z_1^m+Q$ with $0\le\delta\le\varepsilon$. Lemma~\ref{lem:local} and the assumed norm bound give
\[
 J_{m,\beta}(Q)\le2\norm{Q}_\infty\le4m\delta.
\]
If $\delta>0$, then
\[
 J_{m,\beta}(Q)^{q_m}\le\delta(4m)^{q_m}\delta^{q_m-1}
 \le\delta(4m)^{q_m}\varepsilon^{q_m-1}<\delta.
\]
The coefficient sets of $(1-\delta)z_1^m$ and $Q$ are disjoint. Since $q_m>1$,
\[
 J_{m,\beta}(P)^{q_m}
 =(1-\delta)^{q_m}+J_{m,\beta}(Q)^{q_m}
 <(1-\delta)^{q_m}+\delta\le1,
\]
contrary to the hypothesis. Hence $\delta=0$ and, by Lemma~\ref{lem:local}, $Q=0$.
\end{proof}

\section{Proof of Theorem~\ref{thm:fixed}: fixed weights}\label{sec:proofA}
\begin{proof}[Proof of Theorem~\ref{thm:fixed} for fixed $\beta>0$]
Fix $\beta>0$ and take $m\ge3$ sufficiently large that Lemma~\ref{lem:localize} holds. For a nonzero $m$-homogeneous polynomial $S$, apply \eqref{eq:localize} to $S/\norm{S}_\infty$. By Parseval, $R_1\le1$ for this normalized polynomial, and thus
\[
 J_{m,\beta}(S)^{q_m}\le (1+2m^{-10})\norm{S}_\infty^{q_m}.
\]
For all sufficiently large $m$, $(1+2m^{-10})^{1/q_m}\le2$, so
\begin{equation}\label{eq:preliminary}
 J_{m,\beta}(S)\le2\norm{S}_\infty
\end{equation}
for every $m$-homogeneous polynomial $S$. Suppose $\norm{P}_\infty=1$ and $J_{m,\beta}(P)\ge1$. By \eqref{eq:localize}, $1-R_1\le(2/\eta)m^{-10}$. By Lemma~\ref{lem:layer}, $\sum_j|a_{me_j}|\le1$, and hence
\[
 R_1=\sum_j|a_{me_j}|^2
 \le\left(\max_j|a_{me_j}|\right)\sum_j|a_{me_j}|
 \le\max_j|a_{me_j}|.
\]
It follows that
\begin{equation}\label{eq:near}
 \max_j|a_{me_j}|\ge R_1\ge1-(2/\eta)m^{-10}\ge1-\frac{1}{1024m^4},
\end{equation}
where the last inequality holds for all sufficiently large $m$. For $\varepsilon=1/(1024m^4)$, we have
\[
 (4m)^{q_m}\varepsilon^{q_m-1}\le16m^2\sqrt{\varepsilon}=\tfrac12.
\]
Lemma~\ref{lem:criterion} now shows that $P$ is a unimodular multiple of a coordinate pure power. Conversely, $J_{m,\beta}(cz_j^m)=|c|=\norm{cz_j^m}_\infty$. The bounds on $m$ are independent of $n$, so a single $M(\beta)$ works in every dimension. The definition of $J_{m,\beta}$ gives the asserted optimal constant.
\end{proof}

\section{The weight \texorpdfstring{$d(\alpha)^{-1/2}$}{d(alpha) to the power -1/2}}\label{sec:effective}
\begin{lemma}\label{lem:linear-B-bound}
For every $k\in\N$,
\[
 B_k\le (2/\sqrt\pi)^{k-1}\le (1.13)^{k-1}\le e^{(k-1)/8}.
\]
\end{lemma}
\begin{proof}
We have $B_1=1$. Let $k\ge2$ and let $T:\C^{n_1}\times\cdots\times\C^{n_k}\to\C$ be a $k$-linear form. Write $t_{i_1,\ldots,i_k}=T(e_{i_1},\ldots,e_{i_k})$ and put $v=q_{k-1}$. For $1\le j\le k$, set
\[
 M_j=\left(\sum_{(i_h)_{h\ne j}}
 \left(\sum_{i_j=1}^{n_j}|t_{i_1,\ldots,i_k}|^2\right)^{v/2}\right)^{1/v},
\]
where each outer index $i_h$ runs from $1$ to $n_h$. The mixed-norm inequality of \cite[Theorem~2.1]{BPS} gives
\[
 \left(\sum_{i_1,\ldots,i_k}|t_{i_1,\ldots,i_k}|^{q_k}\right)^{1/q_k}
 \le\prod_{j=1}^k M_j^{1/k}.
\]
For $z\in\T^{n_j}$ let $T_z$ be the $(k-1)$-linear form obtained by fixing the $j$th argument of $T$ at $z$. Its norm is at most $\norm T$. Since $v\ge1$, the lower Steinhaus Khintchine constant is at least $\sqrt\pi/2$ (see \cite{KK,Sawa}). Hence
\[
 M_j^v
 \le(2/\sqrt\pi)^v\int_{\T^{n_j}}
 \sum_{(i_h)_{h\ne j}}
 |T_z((e_{i_h})_{h\ne j})|^v\,d\sigma_{n_j}(z)
 \le(2/\sqrt\pi)^v B_{k-1}^v\norm T^v.
\]
It follows that $B_k\le(2/\sqrt\pi)B_{k-1}$. Induction yields the first bound. The other bounds follow from $2/\sqrt\pi<1.13<e^{1/8}$.
\end{proof}

For the weight $d(\alpha)^{-1/2}$, we shall also use the individual exponents of each monomial.
Here and in the proofs for the weight $d(\alpha)^{-1/2}$, write $q=q_m$, $p=q/2$ and $a=q-1$. We abbreviate $J_{m,1/2}$ by $J_m$ and put
\[
 R_k(P)=\sum_{s(\alpha)=k}|a_\alpha|^2,\qquad
 R_{\rm mix}(P)=\sum_{k=2}^mR_k(P).
\]
Write $J_m^{[k]}(P)=J_{m,1/2}(P;\{\alpha:s(\alpha)=k\})$. Unless otherwise indicated, $\norm{P}_\infty=1$. All bounds in this section are independent of the dimension. The finite composition sums are used for $20\le m\le42$.

For $s\ge1$, let $S_s$ be the least constant such that, for every $N\in\N$ and every $s$-homogeneous polynomial $F:\C^N\to\C$ with coefficients $b_\xi$,
\[
 \left(\sum_{|\xi|=s,\;|\supp\xi|=s}|b_\xi|^{q_s}\right)^{1/q_s}\le S_s\norm{F}_\infty.
\]
The sum is over the squarefree monomials; $F$ itself need not be squarefree. Lemma~\ref{lem:layer} gives $S_s\le B_s(s^s/s!)^{1/q_s}$. In particular, Lemma~\ref{lem:linear-B-bound} gives
\begin{equation}\label{eq:cubic-sf}
 S_3\le B_3(27/6)^{2/3}\le (4/\pi)(9/2)^{2/3}<7/2.
\end{equation}
For $1\le s<k\le m$, write $r=k-s$, $c=1+1/s$ and
\[
 H_{k,s}=\frac{k^k}{s^sr^r\binom ks}.
\]
With $d_c$ as defined in Section~2, Kulikov's inequality \cite[(5.1)--(5.2), Theorem~5.1]{Kulikov}, in its polydisc formulation, says that for every analytic polynomial $F:\C^N\to\C$, $F(z)=\sum_\xi b_\xi z^\xi$,
\begin{equation}\label{eq:hybrid-kulikov}
 \left(\sum_\xi\frac{|b_\xi|^2}{d_c(\xi)}\right)^{1/2}\le\norm{F}_{L^{q_s}(\T^N)},\qquad q_s=2/c.
\end{equation}
For $s=1$ this is Helson's inequality. The norms on $\T^N$ are taken with respect to normalized Haar measure.\footnote{The Hardy norm on the right of (5.2) in \cite{Kulikov} is to be squared, as in (5.1) and Theorem~5.1; this also follows by homogeneity.}

\begin{lemma}\label{lem:hybrid}
Let $1\le s<k\le m$, and let $f:\{1,\ldots,m\}\to(0,\infty)$. Put
\[
 Z=\sum_{j=1}^m f(j)^{q_s},\qquad L=\max_{1\le j\le m} f(j)^2d_c(j).
\]
Then
\begin{align*}
 &\left(\sum_{s(\alpha)=k}|a_\alpha|^{q_k}\prod_{i\in\supp\alpha}f(\alpha_i)^{q_k}\right)^{2/q_k}\\
 &\qquad\le H_{k,s}^{c}\frac{(k!/r!)^{1/s}}{(k!)^{1/k}}S_s^2L^rZ^{s+1}\norm{P}_\infty^2.
\end{align*}
\end{lemma}
\begin{proof}
By homogeneity, we may assume $\norm{P}_\infty=1$. Let $I=\{1,\ldots,n\}\times\{1,\ldots,m\}$. A subset $A$ of $I$ is admissible if its first coordinates are distinct. It represents the monomial having exponent $j$ in coordinate $i$ for each $(i,j)\in A$ and exponent zero elsewhere. Denote this multi-index by $\alpha(A)$, and put $f(A)=\prod_{(i,j)\in A}f(j)$. For admissible $A$ of size $k$ and total degree $m$, set $w_A=|a_{\alpha(A)}|f(A)$; set $w_A=0$ for all other sets of size $k$.

Define a symmetric array on $I^k$ by assigning the value $(k!)^{-1/q_k}w_A$ to each of the $k!$ orderings of $A$ and zero to tuples with repetitions. Its $\ell_{q_k}$ norm equals $(\sum_A w_A^{q_k})^{1/q_k}$. The mixed-norm inequality \cite[Theorem~2.1]{BPS}, applied with $s$ outer indices, gives
\begin{equation}\label{eq:hybrid-blei}
 \left(\sum_Aw_A^{q_k}\right)^{1/q_k}
 \le \frac{(s!)^{1/q_s}(r!)^{1/2}}{(k!)^{1/q_k}}
 \left(\sum_{|D|=s}\left(\sum_{|E|=r}w_{D\cup E}^2\right)^{q_s/2}\right)^{1/q_s}.
\end{equation}
In this formula $D,E$ are disjoint admissible sets with admissible union, and only unions of total degree $m$ contribute. If $\mathbf i$ is an ordered $s$-tuple representing $D$, the sum over the remaining $r$ indices of the squares of the array entries is
\[
 (k!)^{-2/q_k}r!\sum_{|E|=r}w_{D\cup E}^2.
\]
There are $s!$ ordered tuples representing $D$. The mixed norm with exponent $q_s$ on the first $s$ indices and exponent $2$ on the last $r$ indices is
\[
 \left(s!\sum_D\left((k!)^{-2/q_k}r!\sum_Ew_{D\cup E}^2\right)^{q_s/2}\right)^{1/q_s}.
\]
By symmetry the choice of the $s$ outer indices is immaterial. This is the right side of \eqref{eq:hybrid-blei}.

Independently assign each of the $n$ variables to a set $U$ with probability $\theta=s/k$ and to its complement $V$ with probability $1-\theta$. Write $D\subset U$ if all first coordinates in $D$ belong to $U$, and similarly for $E\subset V$. Fix $D$ and set $T_D=\sum_Ew_{D\cup E}^2$. Conditional on $D\subset U$, let $X_D=\sum_{E\subset V}w_{D\cup E}^2$. As the first coordinates of $D$ and $E$ are disjoint,
\[
 0\le X_D\le T_D,\qquad \mathbb E(X_D\mid D\subset U)=(1-\theta)^r T_D.
\]
If $T_D>0$, then $X_D^{q_s/2}\ge T_D^{q_s/2-1}X_D$, since $q_s/2\le1$. The inequality also holds if $T_D=0$. Multiplying by $\theta^s$ and summing gives
\begin{equation}\label{eq:hybrid-partition}
 \sum_DT_D^{q_s/2}\le \theta^{-s}(1-\theta)^{-r}
 \mathbb E\sum_{D\subset U}\left(\sum_{E\subset V} w_{D\cup E}^2\right)^{q_s/2}.
\end{equation}

For a fixed partition and $D\subset U$, let $F_D:\C^V\to\C$ be the coefficient polynomial of the monomial $z_U^{\alpha(D)}$ in $P(z_U,z_V)$, and write $F_D(z_V)=\sum_{\xi\in\N_0^V}\widehat F_D(\xi)z_V^\xi$. Using the definition of $L$ and then \eqref{eq:hybrid-kulikov}, we obtain
\[
 \sum_{E\subset V} w_{D\cup E}^2
 \le f(D)^2L^r\sum_\xi\frac{|\widehat F_D(\xi)|^2}{d_c(\xi)}
 \le f(D)^2 L^r\norm{F_D}_{L^{q_s}(\T^V)}^2.
\]
Raise both sides to $q_s/2$ and sum over $D\subset U$. The sum inside the expectation in \eqref{eq:hybrid-partition} is then at most
\[
 L^{rq_s/2}\int_{\T^V}\sum_{D\subset U} f(D)^{q_s}|F_D(z_V)|^{q_s}\,d\sigma_V(z_V).
\]
To bound the sum for each $z_V$, choose independently for each variable in $U$ a positive integer $d$ with probability $f(d)^{q_s}/Z$. Average in that variable over the $d$th roots of unity and replace its $d$th power by a new variable. These operations are contractive. Extract the $s$-homogeneous part in the new variables, another contractive operation. Each of its squarefree coefficients is one of the $F_D(z_V)$, and the probability of capturing $D$ is $f(D)^{q_s}/Z^s$. The definition of $S_s$ and expectation therefore give
\[
 \sum_{D\subset U}f(D)^{q_s}|F_D(z_V)|^{q_s}\le Z^s S_s^{q_s}.
\]
If either block is empty, the sums in \eqref{eq:hybrid-partition} for that partition vanish.

Substitute in \eqref{eq:hybrid-partition} and \eqref{eq:hybrid-blei}, and square the result. Since $\theta=s/k$, we have $\theta^{-s}(1-\theta)^{-r}=H_{k,s}\binom ks$. As $2/q_s=c=1+1/s$ and $2/q_k=1+1/k$, the coefficient multiplying $S_s^2L^rZ^{2s/q_s}$ is
\[
 \frac{(s!)^c r!}{(k!)^{1+1/k}}\left(H_{k,s}\frac{k!}{s!r!}\right)^c
 =H_{k,s}^c\frac{(k!)^{c-1-1/k}}{(r!)^{c-1}}
 =H_{k,s}^c\frac{(k!/r!)^{1/s}}{(k!)^{1/k}}.
\]
Also $2s/q_s=s+1$, which gives the exponent of $Z$.
\end{proof}

For $0<\rho\le1$, $c\ge1$ and $h>0$, put
\[
 V_{\rho,c}(h)=\sum_{j=1}^{\infty}\left(\frac{2}{j+1}\right)^h\rho^{(j-1)/c}.
\]
For $2\le s\le5$ and $s<k\le m$, set $c=1+1/s$, $r=k-s$, $h=m/(ck)$, and $f(j)=\rho^{j/2}(j+1)^{-m/(2k)}$ for $1\le j\le m$. Put
\[
 K_{k,s}=H_{k,s}^c\frac{(k!/r!)^{1/s}}{(k!)^{1/k}}
 (1.13)^{2(s-1)}\left(\frac{s^s}{s!}\right)^c c^{-s}.
\]
\begin{lemma}\label{lem:weighted-layer}
Let $2\le s\le5$, $s<k\le m$ and $0<\rho\le1$. If $\norm{P}_\infty=1$ and $V_{\rho,c}(h)$ converges, then
\begin{equation}\label{eq:hybrid-layer-weight}
 \left(\sum_{s(\alpha)=k}|a_\alpha|^{q_k}d(\alpha)^{-m/(k+1)}\right)^{2/q_k}
 \le K_{k,s} V_{\rho,c}(h)^{s+1}c^k2^{-m}\rho^{k-m}.
\end{equation}
Moreover $K_{k,s}\le K_s=e^{s+2}(1.13)^{2(s-1)}c^{-s}$.
\end{lemma}
\begin{proof}
As $m/k\ge1$ and $c\le2$, the ratio of consecutive terms of $d_c(j)/(j+1)^{m/k}$ is at most $(j+c)/(j+2)\le1$. For $\rho\le1$ the sequence $\rho^j d_c(j)/(j+1)^{m/k}$ is nonincreasing. Its maximum for $j\ge1$ occurs at $j=1$, where $d_c(1)=c$. Hence
\[
 L=c\rho\,2^{-m/k},\qquad
 Z=\sum_{j=1}^m\rho^{j/c}(j+1)^{-h}
 \le\rho^{1/c}2^{-h}V_{\rho,c}(h).
\]

The bounds $k!\ge(k/e)^k$, $(k!/r!)^{1/s}\le k$ and $H_{k,s}\le e^s s!/s^s$ imply that the factorial factor in Lemma~\ref{lem:hybrid} is at most $e(e^s s!/s^s)^c$. For the last bound, use
\[
 \log\frac{k^kr!}{r^rk!}=r\log(k/r)+\sum_{j=r+1}^k\log(k/j)
 \le r\log(k/r)+\int_r^k\log(k/x)\,dx=s.
\]
By Lemma~\ref{lem:layer}, $S_s\le B_s(s^s/s!)^{1/q_s}$.
The preceding bounds give $K_{k,s}\le K_s=e^{s+2}(1.13)^{2(s-1)}c^{-s}$, since $sc=s+1$. Substitution into Lemma~\ref{lem:hybrid} gives
\[
 L^rZ^{s+1}\le c^r\rho^{r+(s+1)/c}
 2^{-mr/k-h(s+1)}V_{\rho,c}(h)^{s+1}
 =c^r\rho^k2^{-m}V_{\rho,c}(h)^{s+1}.
\]
On the left of that lemma, the product of the weights is
\[
 \prod_{i\in\supp\alpha}f(\alpha_i)^{q_k}
 =\rho^{mq_k/2}d(\alpha)^{-m/(k+1)}.
\]
Taking the power $2/q_k$ yields a factor $\rho^m$ on the left. Dividing by it, and writing $c^r=c^k c^{-s}$, gives \eqref{eq:hybrid-layer-weight}.
For estimates uniform in $k$, we may use the rational upper bounds $K_2<32$, $K_3<104$, $K_4<346$, $K_5<1174$ (use $e<2.719$).
\end{proof}

With a common partition for $l\le k\le u$, the separate coefficient estimates can be made with auxiliary masses whose sum is at most one.
\Needspace{12\baselineskip}
\begin{lemma}\label{lem:joint-hybrid}
Let $s,l,u\in\N$, with $1\le s<l\le u$ and $l\le m$. Suppose $\norm{P}_\infty=1$. Let $0<\theta<1$, $0<\rho\le1$ and $c=1+1/s$, and put $Z_u=V_{\rho,c}(m/(cu))$. Suppose this series converges. There are numbers $v_k\ge0$, $l\le k\le\min\{u,m\}$, with $\sum_{k=l}^{\min\{u,m\}} v_k\le1$, such that, for $r=k-s$,
\[
 \left(\sum_{s(\alpha)=k}|a_\alpha|^{q_k}d(\alpha)^{-m/(k+1)}\right)^{2/q_k}
 \le v_k A_k,
\]
where
\[
 A_k=\frac{(s!)^c r!}{(k!)^{1+1/k}}
 [\theta^s(1-\theta)^r]^{-c} S_s^2 Z_u^{s+1}c^r2^{-m}\rho^{k-m}.
\]
The same assertion holds for any subset of the indicated support sizes not exceeding $m$, with the sum of the corresponding $v_k$ at most one. In particular the upper endpoint $u$ may exceed $m$ if we retain only $k\le m$.
\end{lemma}
\begin{proof}
Let $A$ range over the admissible subsets of $I$ defined in Lemma~\ref{lem:hybrid}. For positive integers $v$ and $j$, put
\[
 g_v(j)=\rho^{(j-1)/2}\left(\frac2{j+1}\right)^{m/(2v)}.
\]
For $l\le k\le\min\{u,m\}$, set $w_{A,k}=|a_{\alpha(A)}|\prod_{(i,j)\in A}g_k(j)$.
As before, $w_{A,k}=0$ unless $A$ is admissible of size $k$ and total degree $m$. Write $t=q_s/2=1/c$. For an admissible $D$ of size $s$, define
\[
 T_{D,k}=c^{-(k-s)}\sum_{|E|=k-s}w_{D\cup E,k}^2,
 \qquad U_k=\sum_D T_{D,k}^{t}.
\]
Let $U$ be a random subset of the coordinate indices, each index belonging to $U$ independently with probability $\theta$, and put $V=U^c$. The probability $\theta$ is independent of $k$. For this partition let
\[
 X_{D,k}=\mathbf1_{D\subset U}\,c^{-(k-s)}
 \sum_{\substack{|E|=k-s\\E\subset V}}w_{D\cup E,k}^2,
 \qquad p_k=\theta^s(1-\theta)^{k-s}.
\]
The concavity argument in \eqref{eq:hybrid-partition} gives $p_k U_k\le\mathbb E\sum_D X_{D,k}^{t}$. For each partition the vector $(\sum_D X_{D,k}^{t})_k$ has nonnegative entries. The triangle inequality in $\ell_{1/t}$, first for the expectation and then for the sum over $D$, gives
\[
 \left(\sum_k(p_k U_k)^{1/t}\right)^t
 \le \mathbb E\left(\sum_k\left(\sum_D X_{D,k}^{t}\right)^{1/t}\right)^t
 \le \mathbb E\sum_D\left(\sum_k X_{D,k}\right)^t.
\]
For each partition and $D\subset U$, let $F_D$ be the coefficient polynomial in the variables of $V$ defined in the proof of Lemma~\ref{lem:hybrid}, and put $g_u(D)=\prod_{(i,j)\in D}g_u(j)$. Each inner coefficient of $F_D$ occurs for at most one support size $k$. Since $g_k(j)\le g_u(j)$ and $g_k(j)^2d_c(j)\le c$ for $k\le m$, by the ratio estimate in Lemma~\ref{lem:weighted-layer}, we have
\[
 \sum_k X_{D,k}
 \le g_u(D)^2\sum_\xi\frac{|\widehat F_D(\xi)|^2}{d_c(\xi)}
 \le g_u(D)^2\norm{F_D}_{q_s}^2.
\]
Raise the last bound to $t=q_s/2$ and sum over $D$. The resulting bound for a fixed partition is $\int_{\T^V}\sum_{D\subset U}g_u(D)^{q_s}|F_D(z_V)|^{q_s}\,d\sigma_V$. Using the random compression of the outer block with probabilities $g_u(j)^{q_s}/\sum_{h=1}^m g_u(h)^{q_s}$ gives
\[
 \left(\sum_k(p_k U_k)^{1/t}\right)^t\le Z_u^s S_s^{q_s}.
\]
Since $1/t=c$ and $sc=s+1$, the numbers
\[
 v_k=\frac{(p_kU_k)^{1/t}}{S_s^2 Z_u^{s+1}}
\]
have sum at most one. The square of the right side of \eqref{eq:hybrid-blei}, applied to $w_{A,k}$, is
\[
 \frac{(s!)^c(k-s)!}{(k!)^{1+1/k}}c^{k-s} U_k^{1/t}.
\]
For $|\alpha|=m$ and $s(\alpha)=k$, the identity
\[
 \prod_{i\in\supp\alpha}g_k(\alpha_i)^2
 =\rho^{m-k}2^m d(\alpha)^{-m/k}
\]
shows that the weighted coefficient norm squared in the assertion equals $2^{-m}\rho^{k-m}(\sum_A w_{A,k}^{q_k})^{2/q_k}$. Moreover, $U_k^{1/t}=p_k^{-1/t}S_s^2 Z_u^{s+1}v_k$. Substituting both identities yields $A_kv_k$. If some support sizes are absent, their $U_k$ and $v_k$ vanish; the same argument applies to the others.
\end{proof}

For small supports, the coloring estimate of Lemma~\ref{lem:layer} can be used with the individual divisor weights. The following bound controls the resulting sum over positive exponents.
\begin{lemma}\label{lem:composition-refined}
Let $k\in\N$, with $2\le k<m/4$, and let $t>15/8$. Then
\[
 \sum_{\substack{j_1+\cdots+j_k=m\\j_i\ge1}}\prod_{i=1}^k(j_i+1)^{-t}
 \le \frac{k V_{1,1}(8t/15)^{k-1}}{[2^{k-1}(m-k+2)]^t}.
\]
\end{lemma}
\begin{proof}
Write $x_i=j_i-1$ and choose a largest $x_i$, say $x_1=M$. Since $m>4k$, we have $M\ge4$. For $M\ge4$,
\[
 (1+M/2)^{7/15}\ge \frac{2(M+1)}{M+2}.
\]
Indeed the comparison at $4$ is $3^{22}>5^{15}$, and the logarithmic derivative of the quotient of the left side by the right side is
\[
 \frac{1}{M+2}\left(\frac7{15}-\frac{1}{M+1}\right)>0.
\]
The concavity of $x\mapsto(1+x/2)^{7/15}$ on $[0,M]$ therefore gives
\[
 (1+x/2)^{7/15}\ge1+\frac{x}{M+2}\qquad(0\le x\le M).
\]
In particular,
\[
 \frac{m-k+2}{M+2}
 =1+\sum_{i=2}^k\frac{x_i}{M+2}
 \le\prod_{i=2}^k\left(1+\frac{x_i}{M+2}\right)
 \le\prod_{i=2}^k(1+x_i/2)^{7/15}.
\]
Since $\prod_i(j_i+1)=2^{k-1}(M+2)\prod_{i=2}^k(1+x_i/2)$, it follows that
\[
 \prod_{i=1}^k(j_i+1)\ge 2^{k-1}(m-k+2)\prod_{i=2}^k(1+x_i/2)^{8/15}.
\]
There are at most $k$ choices for the position of the largest exponent. Once the other $k-1$ exponents have been specified, the largest is determined by the total degree. Raising the preceding inequality to $-t$ and summing, we get
\begin{align*}
 \sum_{\substack{j_1+\cdots+j_k=m\\ j_i\ge1}}\prod_{i=1}^k(j_i+1)^{-t}
 &\le \frac{k}{[2^{k-1}(m-k+2)]^t}
 \prod_{i=2}^k\sum_{j_i\ge1}\left(\frac{2}{j_i+1}\right)^{8t/15}\\
 &=\frac{k V_{1,1}(8t/15)^{k-1}}{[2^{k-1}(m-k+2)]^t}.
\end{align*}
The enlarged sums converge because $8t/15>1$.
\end{proof}

\begin{lemma}\label{lem:hybrid-affine}
For all $m\ge43$ and $m$-homogeneous polynomials $P$ with $\norm{P}_\infty=1$,
\begin{equation}\label{eq:hybrid-affine}
 \sum_{k=2}^m(J_m^{[k]}(P))^q\le\frac7{10}R_{\rm mix}(P)+\frac{1.61}{m}.
\end{equation}
\end{lemma}
\begin{proof}
Fix $m\ge43$ and set $\lambda=7/10$. Put $y_k=(k+1)/(m+1)$ and $b_k=1-y_k$. The identities
\[
 q_k y_k+2b_k=\frac{2k+2(m-k)}{m+1}=q,
 \qquad \frac{m y_k}{k+1}=p
\]
allow us to write the summand of $(J_m^{[k]}(P))^q$ as
\[
 (m+1)^p\bigl(|a_\alpha|^{q_k}d(\alpha)^{-m/(k+1)}\bigr)^{y_k}
 (|a_\alpha|^2)^{b_k}.
\]
For $k<m$, H\"older's inequality with conjugate exponents $1/y_k$ and $1/b_k$ gives
\begin{equation}\label{eq:layer-interpolation-open}
 (J_m^{[k]}(P))^q\le (m+1)^p
 \left(\sum_{s(\alpha)=k}|a_\alpha|^{q_k}d(\alpha)^{-m/(k+1)}\right)^{y_k}R_k(P)^{b_k}.
\end{equation}
For $k=m$, the same formula holds with the last factor omitted. We write the right side as $C_{m,k}R_k(P)^{b_k}$, taking an upper bound for the factor preceding $R_k(P)^{b_k}$.
For $k\le9$ or $k\le m/5$, multiply the estimate for each composition in the coloring proof of Lemma~\ref{lem:layer} by its weight $\prod_i(j_i+1)^{-m/(k+1)}$. Summation over compositions and expectation over the partition give
\[
 \sum_{s(\alpha)=k}|a_\alpha|^{q_k}d(\alpha)^{-m/(k+1)}
 \le\frac{k^k}{k!}B_k^{q_k}\sum_{j_1+\cdots+j_k=m}\prod_i(j_i+1)^{-m/(k+1)},
\]
where the exponents in the sum are positive. In this range $k<m/4$ and $m/(k+1)>15/8$. By Lemma~\ref{lem:composition-refined} and \eqref{eq:layer-interpolation-open}, the composition sum has the required bound. Since $my_k/(k+1)=p$, we obtain
\begin{equation}\label{eq:hybrid-small-C}
 C_{m,k}=\left(\frac{m+1}{2^{k-1}(m-k+2)}\right)^p
 \left(\frac{k^k}{k!}B_k^{q_k} k V_{1,1}(8m/(15(k+1)))^{k-1}\right)^{y_k}.
\end{equation}
For the other support sizes, use \eqref{eq:hybrid-layer-weight}, with
\begin{equation}\label{eq:hybrid-big-C}
 C_{m,k}=(m+1)^p\left(K_{k,s} V_{\rho,c}(h)^{s+1}c^k2^{-m}\rho^{k-m}\right)^{k/(m+1)}.
\end{equation}
If $k=m$, the bound has no factor involving $R_k(P)$ (we interpret a zeroth power as one).
For $0<b<1$, $C>0$ and $\lambda>0$, the function $R\mapsto CR^b-\lambda R$ is strictly concave for $R>0$. Its derivative $bCR^{b-1}-\lambda$ vanishes at
\[
 R_*=(bC/\lambda)^{1/(1-b)}.
\]
At this point $\lambda R_*=bCR_*^b$, so for all $R\ge0$,
\[
 CR^b-\lambda R\le (1-b)C R_*^b
 =(1-b)C^{1/(1-b)}(b/\lambda)^{b/(1-b)}.
\]
Write
\begin{equation}\label{eq:hybrid-young}
 e(C,b)=(1-b)C^{1/(1-b)}(b/\lambda)^{b/(1-b)}.
\end{equation}
Put $e(C,0)=C$ and $e_k=e(C_{m,k},b_k)$. Then $\sum_{k=2}^m(J_m^{[k]}(P))^q\le \lambda R_{\rm mix}(P)+\sum_{k=2}^m e_k$.

We use \eqref{eq:hybrid-small-C} for $k\le9$ or $k\le m/5$, Lemma~\ref{lem:joint-hybrid} for groups of the other layers up to support size $50$, and \eqref{eq:hybrid-big-C} for the remaining layers. We shall use the following finite-sum majorants:
\begin{align*}
 V_{1,c}(h)&\le \sum_{j=2}^{80}(2/j)^h+\frac{2^h80^{1-h}}{h-1}=:\mathcal V_{1,c}(h) &&(h>1),\\
 V_{\rho,c}(h)&\le\sum_{j=2}^{80}(2/j)^h\rho^{(j-2)/c}
 +\frac{(2/81)^h\rho^{79/c}}{1-\rho^{1/c}}=:\mathcal V_{\rho,c}(h) &&(0<\rho<1).
\end{align*}
The first bound follows by the integral test and the second by a geometric series.

Put $M_k=43$ for $2\le k\le9$ and $M_{10}=50$. Let $\bar C_k$ denote the right side of \eqref{eq:hybrid-small-C} at $m=M_k$, with $B_k$ replaced by $(1.13)^{k-1}$ and $V$ by $\mathcal V$. The bound in \eqref{eq:hybrid-small-C} with these replacements decreases for $m\ge M_k$: its first base is less than one and decreases, while its exponent increases; its second base is at least one and decreases, and its exponent decreases. In particular $C_{m,k}\le\bar C_k<\lambda$ whenever $m\ge M_k$. By \eqref{eq:hybrid-young},
\[
 m\sum_{\substack{2\le k\le10\\M_k\le m}}e_k
 \le\sum_{k=2}^{10}(k+1)\bar C_k(\bar C_k/\lambda)^{(M_k-k)/(k+1)}<0.236.
\]
Here and below, numerical upper bounds are rational numbers; they bound explicit expressions in rational powers, not computations indexed by the degree $m$.

For $11\le k\le m/5$ we have $m\ge55$, $y_k\le12/56$ and $h=m/(2(k+1))\ge55/24$. The integral-test bound with the sum stopped at $20$ gives $V_{1,1}(h)<2.142$. Using $\log k/(k-1)\le\log(11)/10<0.24$, $q_k\log(1.13)<1/4$, and $k^k/k!\le e^{k-1}$ in \eqref{eq:hybrid-small-C}, we obtain
\begin{align*}
 \frac{\log C_{m,k}}{k-1}
 &\le-p\log 2+\frac1{m-k+2}+y_k(1+1/4+0.24+\log 2.142)\\
 &\le-\frac{55}{56}\log2+\frac1{46}
 +\frac{12}{56}(1+1/4+0.24+\log 2.142)<-0.175.
\end{align*}
Thus $C_{m,k}<e^{-1.75}<0.174$ and, since $\log(10/7)<0.36$,
\[
 \log(C_{m,k}/\lambda)<-0.138(k-1).
\]
Also $(k-1)b_k/y_k=(k-1)(m-k)/(k+1)\ge 2m/3$. By \eqref{eq:hybrid-young} and the bound of $m/5$ on the number of these layers,
\[
 m\sum_{11\le k\le m/5}e_k
 \le\frac{0.215\cdot0.174}{5}m^2e^{-0.092m}<0.145.
\]
The last function decreases for $m\ge55$ and the comparison holds at $55$.

For the support sizes $10\le k\le50$ with $k>m/5$, we apply Lemma~\ref{lem:joint-hybrid} in groups $l\le k\le u$. In each group use the same $s,\theta,\rho$ as in the table below and let
\[
 \bar V=\mathcal V_{\rho,c}(\max\{43,l\}/(cu)),\qquad
 G_k=\frac{(s!)^c(k-s)!}{(k!)^{1+1/k}}
 [\theta^s(1-\theta)^{k-s}]^{-c}
 (1.13)^{2(s-1)}\left(\frac{s^s}{s!}\right)^c\bar V^{s+1}c^{k-s}.
\]
Hölder's inequality used before \eqref{eq:hybrid-big-C}, with the estimate of Lemma~\ref{lem:joint-hybrid}, bounds the layer by
\[
 (J_m^{[k]}(P))^q\le
 (m+1)^p(G_k2^{-m}\rho^{k-m})^{k/(m+1)}v_k^{k/(m+1)}R_k(P)^{b_k}.
\]
By \eqref{eq:hybrid-young}, its error after subtracting $\lambda R_k(P)$ is at most $m^{-1}T_k(m)v_k^{k/(k+1)}$, where, putting $b=(m-k)/(m+1)$ and $g(b)=(b/\lambda)^{b/(1-b)}$ with $g(0)=1$,
\[
 T_k(m)=\frac{m(k+1)}{m+1}g(b)(m+1)^{m/(k+1)}
 (G_k2^{-m}\rho^{k-m})^{k/(k+1)}.
\]
For $m>k$ and $m<5k$, differentiation gives
\begin{align*}
 (k+1)\frac{d}{dm}\log T_k(m)
 &=\frac{k+1}{m(m+1)}+\log(m+1)+\frac{m}{m+1}
 -k\log(2\rho)+\log(b/\lambda)+1-b\\
 &\le \frac1k+\log(5k+1)+1.2+\log(8/7)-k\log(2\rho).
\end{align*}
Here we used the fact that $b\mapsto\log(b/\lambda)+1-b$ is increasing on $(0,1]$ and $b<4/5$. The last expression is negative for the support sizes and parameters in the following table. The derivative bound extends to the endpoint $m=k$ by continuity of $T_k$. In each group, the admissible degrees satisfy $m\ge\max\{43,k\}$. Since $\sum_k v_k\le1$, H\"older's inequality gives the sharper estimate
\[
 \sum_{k=l}^{u}T_k(m)v_k^{k/(k+1)}
 \le\sum_{k=l}^{u}T_k(\max\{43,k\})v_k^{l/(l+1)}
 \le\left(\sum_{k=l}^{u}T_k(\max\{43,k\})^{l+1}\right)^{1/(l+1)}.
\]
Absent support sizes are assigned $v_k=0$. Upper bounds for the last expression are given in the table.
\[
\begin{array}{c|ccc|c}
 k&s&\theta&\rho&\text{upper bound}\\\hline
 10\text{--}11&2&0.2&1&0.197\\
 12\text{--}13&3&0.25&1&0.053\\
 14\text{--}15&3&0.2143&1&0.029\\
 16\text{--}17&3&0.1874&1&0.027\\
 18\text{--}21&3&0.1662&0.9783&0.058\\
 22\text{--}31&3&0.1126&0.9179&0.279\\
 32\text{--}40&4&0.1248&0.8048&0.497\\
 41\text{--}47&4&0.0976&0.5886&0.080\\
 48\text{--}50&5&0.1042&0.5766&0.004
\end{array}
\]
These fixed scalar comparisons follow by substitution, using the displayed finite-sum bounds for $\bar V$. For explicit rational verification, logarithms may be bounded using $\log z=2\sum_{j\ge0}((z-1)/(z+1))^{2j+1}/(2j+1)$ and its geometric remainder, rescaling by powers of two if necessary. Rational powers may instead be enclosed by raising rational endpoints to integer powers. No comparison depends on a varying degree $m$. The sum of the last column is $1.224$.

For $k\ge51$ with $k>m/5$, use the individual bound \eqref{eq:hybrid-big-C} with $s=5$, $\rho=3/5$, $c=6/5$. Use $K_{k,5}<1174$ and $\mathcal V_{3/5,6/5}(5/6)<2.012$, and put $K=1174(2.012)^6$ and $z=3/5$. The same logarithmic derivative bound, with the series replaced by its value at $m=k$, is negative: its upper bound is negative at $k=51$ and decreases thereafter. At $m=k$ the individual error satisfies
\[
 k e_k\le k[(k+1)K z^k]^{k/(k+1)}\le K k(k+1)z^{k-1}.
\]
The geometric series therefore gives, uniformly in $m$,
\[
 m\sum_{\substack{k\ge51\\k>m/5}} e_k
 \le Kz^{50}\left(\frac{51\cdot52}{1-z}+\frac{103z}{(1-z)^2}
 +\frac{z(1+z)}{(1-z)^3}\right)<0.005.
\]
Combining the four bounds on the errors gives
\[
 m\sum_{k=2}^m e_k<0.236+0.145+1.224+0.005=1.61.
\]
For the groups of support sizes, $e_k$ here denotes the error with its corresponding factor $v_k^{k/(k+1)}$. We will also use the separate estimates: for each group $[l,u]$ in the table, its contribution is at most $\lambda\sum_k R_k(P)+E_l/m$, where the sum is restricted to the group and to the layers estimated by Lemma~\ref{lem:joint-hybrid}, and $E_l$ is the last column of the table. The remaining layers have a total error less than $0.386/m$. This gives the asserted affine bound.
\end{proof}

\section{Proof of Theorem~\ref{thm:fixed}: the explicit threshold}\label{sec:effective-proof}
Define a nonincreasing function $\varphi:[0,1]\to[1,4]$ by
\[
 \varphi(t)=\begin{cases}
 4,&0\le t\le1/5,\\
 3,&1/5<t\le1/4,\\
 8/3,&1/4<t\le1/3,\\
 2,&1/3<t\le1/2,\\
 1,&1/2<t\le1.
 \end{cases}
\]
For $0\le t\le1$ put $\mathcal H(t)=\int_t^1 \varphi(x)\,dx$, and set $\mathcal H(t)=0$ for $t>1$. The integral over the five intervals is
\[
 L=\mathcal H(0)=\frac45+3\left(\frac14-\frac15\right)
 +\frac83\left(\frac13-\frac14\right)+2\left(\frac12-\frac13\right)+\frac12
 =\frac{361}{180}.
\]
\begin{lemma}\label{lem:component-fejer}
Let $m\in\N$, $q=q_m$, and let $P:\C^n\to\C$ be an $m$-homogeneous polynomial with $\norm{P}_\infty\le1$. Suppose that $P=(1-\delta)z_1^m+\sum_{j=0}^{m-1}Q_j$, where $0\le\delta\le1$ and $Q_j$ is the component of exponent $j$ in the first variable. Put $N_j=\norm{Q_j}_\infty$. For $1\le r\le m$,
\begin{equation}\label{eq:component-fejer}
 N_{m-r}\le 2\delta\cos\frac{\pi}{\lfloor m/r\rfloor+2}.
\end{equation}
In particular,
\[
 N_{m-r}^q\le\delta^q \varphi(r/m),\qquad N_{m-r}^2\le\delta^2 \varphi(r/m).
\]
For each integer $l\ge2$,
\begin{equation}\label{eq:component-sum}
 \sum_{r=l-1}^{m}N_{m-r}^q\le m\delta^q \mathcal H((l-2)/m),
 \qquad \sum_{r=1}^{m}N_{m-r}^2\le Lm\delta^2.
\end{equation}
\end{lemma}
\begin{proof}
For fixed $w\in\T^{n-1}$ write $P(1,tw)=1-\delta+\sum_{r=1}^m b_r(w)t^r$. Average the nonnegative trigonometric polynomial $1-\operatorname{Re}P(1,tw)$ over the $r$th roots of unity. With $d=\lfloor m/r\rfloor$, the resulting nonnegative polynomial, viewed as a function of $t^r$, has degree at most $d$, constant coefficient $\delta$ and first coefficient $-b_r(w)/2$. By the Fej\'er--Riesz theorem it is $|\sum_{i=0}^d u_i(t^r)^i|^2$ for suitable complex numbers $u_i$ with $\sum_{i=0}^d|u_i|^2=\delta$. Its first coefficient satisfies
\[
 \left|\sum_{i=0}^{d-1}u_{i+1}\overline{u_i}\right|
 \le \cos\frac{\pi}{d+2}\sum_{i=0}^d|u_i|^2.
\]
To prove the inequality, multiply $u_i$ by $e^{\mathrm i i\gamma}$, with $\gamma\in\mathbb R$ chosen so that the sum on the left is nonnegative real. Its value is then the quadratic form of the symmetric matrix $M$ with $1/2$ on the adjacent diagonals and zero elsewhere. For $1\le h\le d+1$, put $v_i=\sin((i+1)h\pi/(d+2))$, $0\le i\le d$, with $v_{-1}=v_{d+1}=0$. The addition formula for the sine gives
\[
 (Mv)_i=\tfrac12(v_{i-1}+v_{i+1})
 =\cos\frac{h\pi}{d+2}\,v_i.
\]
The $d+1$ eigenvalues are distinct, and the largest is $\cos(\pi/(d+2))$. Hence
\[
 |b_r(w)|\le2\delta\cos\frac{\pi}{d+2}.
\]
Since $b_r(w)=Q_{m-r}(1,w)$ and $Q_{m-r}$ is homogeneous, taking the supremum over $w\in\T^{n-1}$ gives \eqref{eq:component-fejer}.
For $0<t\le1$, the values of $\varphi(t)$ majorize $4\cos^2(\pi/(\lfloor1/t\rfloor+2))$; for the third interval, use $(3+\sqrt5)/2<8/3$. Thus $N_{m-r}^2\le\delta^2\varphi(r/m)$ and $N_{m-r}^q\le\delta^q\varphi(r/m)^{q/2}\le\delta^q\varphi(r/m)$, since $q\le2$ and $\varphi\ge1$.
On each interval $[(r-1)/m,r/m]$ we have $\varphi(x)\ge\varphi(r/m)$. Summing the integrals for $r\ge l-1$ gives the first estimate, and summing from $r=1$ gives the second. The first sum is zero if $l-1>m$.
\end{proof}

\begin{proof}[Proof of Theorem~\ref{thm:fixed} for $\beta=1/2$ and $m\ge43$]
Fix $m\ge43$ and an $m$-homogeneous polynomial $P$ with $\norm{P}_\infty=1$. Put $q=q_m$, $p=q/2$, $a=q-1$ and $\lambda=7/10$. The estimates of Section~\ref{sec:effective} will be used with these parameters.
Suppose $J_m(P)\ge1$. By \eqref{eq:pure-layer}, Parseval and Lemma~\ref{lem:hybrid-affine},
\[
 1\le J_m(P)^q\le R_1(P)^a+\lambda(1-R_1(P))+\frac{1.61}{m}
 \le 1-(a-\lambda)(1-R_1(P))+\frac{1.61}{m}.
\]
Consequently $1-R_1(P)\le1.61/(m(a-\lambda))$. Put $x=\max_j|a_{me_j}|$. The projection onto pure powers has norm at most one, so $\sum_j|a_{me_j}|\le1$ and $R_1(P)\le x$. In particular,
\[
 x\ge1-\frac{1.61}{m(a-\lambda)}>\frac12
 \qquad(m\ge43).
\]
Choosing an index at which the maximum is attained, we also have
\[
 R_1(P)\le x^2+(1-x)^2,
 \qquad 1-R_1(P)\ge2x(1-x).
\]
After permuting the variables and changing a scalar phase, write $P=(1-\delta)z_1^m+Q$, where $Q$ has no $z_1^m$ term. Since $\delta=1-x<1/2$, we have $2\delta(1-\delta)\le1.61/(m(a-\lambda))$. Put $D=7/2$. For $m\ge43$,
\[
 2D(1-D/m)\ge2D(1-D/43)>\frac{1.61}{42/44-7/10}\ge\frac{1.61}{a-\lambda}.
\]
Since $t\mapsto 2t(1-t)$ increases on $[0,1/2]$, it follows that $\delta<D/m$. If $\delta=0$, Lemma~\ref{lem:local} gives $Q=0$. Hence it remains to exclude $0<\delta<D/m$.
Write $Q=\sum_{j=0}^{m-1}Q_j$ and put $N_j=\norm{Q_j}_\infty$ as in Lemma~\ref{lem:component-fejer}.

A monomial of support at least $l$ in $Q_j$ must have $m-j\ge l-1$: when $j>0$ the other variables contribute at least $l-1$ to the degree, and when $j=0$ its degree is $m$. Thus the error $E_l/m$ from the group beginning at $l$ in the proof of Lemma~\ref{lem:hybrid-affine} need only be used for these components. Applying the separate estimates established there to $Q_j/N_j$ when $N_j>0$, and using $R_k(Q_j)/N_j^2\le1$ together with $q<2$, we obtain after summing the groups
\[
 \sum_{k=2}^m(J_m^{[k]}(Q_j))^q
 \le\lambda R_{\rm mix}(Q_j)^p
 +\frac{N_j^q}{m}\left(0.386+\sum_{l\le m-j+1}E_l\right).
\]
Indeed the linear term after normalization is $\lambda N_j^{q-2}R_{\rm mix}(Q_j)\le\lambda R_{\rm mix}(Q_j)^p$. For $N_j=0$ the inequality holds with both sides zero. The components have disjoint coefficient sets. Concavity of $t^p$, Parseval and \eqref{eq:component-sum} give
\begin{align*}
 \sum_{j=0}^{m-1} R_{\rm mix}(Q_j)^p&\le m^{1-p}\norm{Q}_2^{2p},\\
 \norm{Q}_2^2&\le\min\{Lm\delta^2,2\delta-\delta^2\}.
\end{align*}
For the first quadratic bound, sum $\norm{Q_j}_2^2\le N_j^2$; the second follows from $(1-\delta)^2+\norm{Q}_2^2=\norm{P}_2^2\le1$. The sum of the moduli of pure coefficients of $Q$ is at most $\delta$. Therefore
\[
 J_m(Q)^q\le\lambda m^{1-p}\min\{Lm\delta^2,2\delta\}^p
 +\delta^q\left(1+0.386L+\sum_l E_l\mathcal H((l-2)/m)\right).
\]
After division by $\delta$, the first term is
\[
 \lambda m^{1-p}\min\{(Lm)^p\delta^{2p-1},2^p\delta^{p-1}\}.
\]
The two functions inside the minimum agree at $\delta=2/(Lm)$. The former increases and the latter decreases, since $2p-1>0$ and $p-1<0$. The maximum is therefore
\[
 \lambda m^{1-p} 2^p(2/(Lm))^{p-1}
 =\lambda 2^{2p-1} L^{1-p}m^{2(1-p)}
 =2\lambda(Lm^2/4)^{1/(m+1)}.
\]
Hence
\begin{equation}\label{eq:final-43}
 \frac{J_m(Q)^q}{\delta}\le
 \frac75(Lm^2/4)^{1/(m+1)}
 +(D/m)^a\left(1+0.386L+\sum_l E_l \mathcal H((l-2)/m)\right).
\end{equation}
Both $(Lm^2/4)^{1/(m+1)}$ and $(D/m)^a$ decrease for $m\ge43$: the derivative of the logarithm of the first has the sign of $2(m+1)/m-\log(Lm^2/4)$, which is negative, and the second decreases because its base is less than one and decreases while $a$ increases. For $A\le m\le B$, replace these two factors by their values at $A$, and replace $\mathcal H((l-2)/m)$ by $\mathcal H((l-2)/B)$. If $B=\infty$, use $\mathcal H(0)=L$. The second column of the table gives rational upper bounds for these expressions. The third column is a lower bound on the loss of the dominant coefficient, obtained by integrating $q(1-t)^a\ge q(1-t)$ on $[0,\delta]$:
\[
 \frac{1-(1-\delta)^q}{\delta}\ge q(1-\delta/2)>
 \frac{2A}{A+1}\left(1-\frac D{2A}\right).
\]
\[
 \begin{array}{c|cc}
 [A,B]&\text{upper bound in \eqref{eq:final-43}}&\text{lower bound on loss}\\\hline
 {[43,46]}&1.869&1.875\\
 {[46,55]}&1.854&1.882\\
 {[55,\infty)}&1.893&1.901
 \end{array}
\]
These are comparisons of fixed rational powers, since $\mathcal H$ is piecewise affine with rational coefficients. If $\delta>0$, the upper bound in each row is strictly smaller than the corresponding lower bound. Hence $J_m(P)^q=(1-\delta)^q+J_m(Q)^q<1$, contrary to the assumption. Thus $\delta=0$, and Lemma~\ref{lem:local} gives $Q=0$. These powers attain equality. Homogeneity gives the assertion in every finite dimension.
\end{proof}

\section{Proof of Theorem~\ref{thm:explicit}: degrees 21--42}\label{sec:finite-range}
Fix $21\le m\le42$ and retain the notation of Section~\ref{sec:effective}: $q=q_m$, $p=q/2$ and $a=q-1$. It suffices to prove that every polynomial $P$ with $\norm{P}_\infty=1$ and $J_m(P)\ge1$ is a unimodular multiple of a coordinate power. The numerical comparisons in this section use fixed parameters and outward-rounded interval arithmetic; the corresponding programs are listed in Section~\ref{sec:reproduction}.

\begin{lemma}\label{lem:degrees4142}
Let $m\in\{41,42\}$ and let $P:\C^n\to\C$ be $m$-homogeneous with $\norm{P}_\infty=1$. If $J_m(P)\ge1$, then $P$ is a unimodular multiple of a coordinate power.
\end{lemma}
\begin{proof}
Fix $m\in\{41,42\}$ and use $\lambda=31/50$ if $m=41$ and $\lambda=3/5$ if $m=42$. As before $p=m/(m+1)$, $q=2p$ and $a=q-1$. For $2\le k\le9$ put $y=(k+1)/(m+1)$, $b=1-y$ and
\begin{align*}
 U_{m,k}&=\sum_{\substack{j_1+\cdots+j_k=m\\j_i\ge1}}
 \prod_{i=1}^k(j_i+1)^{-m/(k+1)},\\
 C_{m,k}^*&=(m+1)^p\left(\frac{k^k}{k!}(1.13)^{(k-1)q_k}U_{m,k}\right)^y.
\end{align*}
The coloring argument in Lemma~\ref{lem:layer}, with the weight inserted before summing over compositions, followed by H\"older's inequality, gives
\[
 (J_m^{[k]}(P))^q\le C_{m,k}^*R_k(P)^b.
\]
Let $E_*$ be an upper bound on $m\sum_{k=2}^9 e(C_{m,k}^*,b_k)$, where $b_k=(m-k)/(m+1)$ and $e$ is given by \eqref{eq:hybrid-young} with the present value of $\lambda$. For each of the groups $[l,u]$ in the proof of Lemma~\ref{lem:hybrid-affine}, retain only $k\le m$, replace $u$ by $\min(u,m)$ and use $\bar V=\mathcal V_{\rho,c}(m/(cu))$. The parameters $s,\theta,\rho$ are those in the table of Lemma~\ref{lem:hybrid-affine}. Let $E_l$ be an upper bound on
\[
 \left(\sum_{k=l}^u T_k(m)^{l+1}\right)^{1/(l+1)},
\]
with $T_k(m)$ defined there, now with the present $\lambda$ and $\bar V$. Lemma~\ref{lem:joint-hybrid} and H\"older's inequality give the affine estimates for these groups with errors $E_l/m$. We use the following rational upper bounds:
\[
\begin{array}{c|rr}
 &m=41&m=42\\\hline
 E_*&0.29308&0.41504\\
 E_{10}&0.44772&0.39052\\
 E_{12}&0.14007&0.10672\\
 E_{14}&0.08629&0.05942\\
 E_{16}&0.08798&0.05545\\
 E_{18}&0.18348&0.11534\\
 E_{22}&0.82584&0.50207\\
 E_{32}&1.12166&0.76755\\
 E_{41}&0.08764&0.07746\\\hline
 E=E_*+\sum_l E_l&3.27376&2.48957
\end{array}
\]
The composition sums can be evaluated as coefficients of finite polynomials: $U_{m,k}$ is the coefficient of $x^{m-k}$ in $(\sum_{i=0}^{m-k}(i+2)^{-m/(k+1)}x^i)^k$. All comparisons in the table involve only positive rational powers and the finite-sum bounds for $\bar V$ already displayed above. They can be checked by enclosing each rational power between rational endpoints, using integer powers for the comparisons. Thus
\[
 \sum_{k=2}^m (J_m^{[k]}(P))^q\le\lambda R_{\rm mix}(P)+E/m.
\]

Suppose that $J_m(P)\ge1$. Put $R=R_1(P)$ and $x=\max_i|a_{me_i}|$. The pure-power projection gives $\sum_i|a_{me_i}|\le1$, so H\"older's inequality yields
\begin{align*}
 \sum_i |a_{me_i}|^q&\le R^{q-1}\left(\sum_i|a_{me_i}|\right)^{2-q}\le R^a,\\
 1\le J_m(P)^q&\le R^a+\lambda(1-R)+E/m\\
 &\le 1-(a-\lambda)(1-R)+E/m.
\end{align*}
Since $R\le x\sum_i|a_{me_i}|\le x$, we have
\[
 x\ge R\ge1-\frac{E}{m(a-\lambda)}>\frac12.
\] Put $D=23/4$ for $m=41$ and $D=4$ for $m=42$. The inequalities
\[
 2D(1-D/m)>E/(a-\lambda)
\]
and $1-R_1(P)\ge2x(1-x)$ give $2(1-x)x\le E/(m(a-\lambda))<2(D/m)(1-D/m)$. Since $x>1/2$ and $D/m<1/2$, this implies $1-x<D/m$. After changes of phase and permutation write $P=(1-\delta)z_1^m+Q$ with $\delta=1-x$. By \eqref{eq:component-fejer}, $\delta=0$ implies $Q=0$. Suppose that $\delta>0$.

For $j>0$ write $Q_j=z_1^j F_j$, where $F_j:\C^{n-1}\to\C$ is $(m-j)$-homogeneous and does not depend on $z_1$. For a polynomial of any degree, we use $R_k$ for the quadratic mass of its coefficients with support of size $k$. Normalize $F_j$ by $N_j=\norm{Q_j}_\infty$ when $N_j>0$. We claim that the contribution of monomials of $F_j$ with support size in a group $[l,u]$, with $l\ge10$, is bounded by the same affine estimate as for $P$, but with error at most
\begin{equation}\label{eq:fixed-exponent-error}
 \frac{E_l}{m}(j+1)^{-m/(u+1)}\rho^{jl/(l+1)}.
\end{equation}
Here the weights of the coefficients in $J_m$ include the factor $(j+1)^{-p}$ after raising to $q$, as required for the monomials of $Q_j$.

To verify the claim, use the proof of Lemma~\ref{lem:joint-hybrid} with support size $k$ in the remaining variables and with $g_k(i)=\rho^{(i-1)/2}(2/(i+1))^{m/(2k)}$ unchanged. The proof depends on the degree only through the identity for the product of these factors. Since $F_j$ has degree $m-j$, the identity now reads
\[
 \prod_{i\in\supp\alpha}g_k(\alpha_i)^2
 =\rho^{m-j-k}2^m d(\alpha)^{-m/k}.
\]
The comparison $g_k(i)^2d_c(i)\le c$ still holds since $k\le m$. The compression and Minkowski arguments are otherwise unchanged and supply numbers $v_k\ge0$ with sum at most one. The bound $A_k$ of that lemma is multiplied by $\rho^j$. Interpolating with the quadratic mass of the layer and retaining the divisor $j+1$ therefore gives an upper bound of the form
\[
 (m+1)^p(j+1)^{-p}(\rho^j A_k v_k)^{k/(m+1)}R_k(F_j/N_j)^b,
 \qquad b=(m-k)/(m+1).
\]
Subtracting $\lambda R_k(F_j/N_j)$ and using \eqref{eq:hybrid-young} gives an error at most
\[
 \frac{T_k(m)}m (j+1)^{-m/(k+1)}\rho^{jk/(k+1)}v_k^{k/(k+1)}.
\]
Since $l\le k\le u$ and $0<\rho\le1$, H\"older's inequality proves \eqref{eq:fixed-exponent-error}. The group need not be used unless $m-j\ge l$.

For the monomials of $Q_j$ of total support at most $10$ and at least $2$, use the original bounds $E_*$ and $E_{10}$, the latter only if $m-j\ge9$. The remaining mixed monomials of $Q_j$ are precisely those of $F_j$ with support at least $10$. For $j=0$ the error is $E/m$. Define
\[
 B_j=E_*+\mathbf1_{m-j\ge9}E_{10}
 +\sum_{l\le m-j}E_l(j+1)^{-m/(u+1)}\rho^{jl/(l+1)}\quad (1\le j<m).
\]
Put $B_0=E$. For $N_j>0$, homogeneity and the disjointness of the coefficient sets give
\[
 \sum_{k=2}^m (J_m^{[k]}(Q_j))^q
 \le \lambda N_j^{q-2} R_{\rm mix}(Q_j)+N_j^q B_j/m
 \le \lambda R_{\rm mix}(Q_j)^p+N_j^q B_j/m,
\]
where $R_{\rm mix}(Q_j)\le N_j^2$ by Parseval. The bound is also valid for $Q_j=0$. By concavity,
\[
 \sum_{j=0}^{m-1}R_{\rm mix}(Q_j)^p\le m^{1-p}\left(\sum_{j=0}^{m-1}\norm{Q_j}_2^2\right)^p
 \le m^{1-p}\min\{Lm\delta^2,2\delta\}^p.
\]
The last inequality follows from \eqref{eq:component-sum} and Parseval. Since $N_0\le\delta$ and $N_j^q\le\delta^q\varphi((m-j)/m)$, we obtain
\[
 J_m(Q)^q\le \lambda m^{1-p}\min\{Lm\delta^2,2\delta\}^{p}+\delta^q B,
 \qquad B=1+\frac{E+\sum_{j=1}^{m-1}\varphi((m-j)/m)B_j}{m}.
\]
The term $1$ in $B$ accounts for the pure coefficients of $Q$, whose absolute values sum to at most $\delta$. Dividing by $\delta$ and using the maximum at $\delta=2/(Lm)$, computed in the proof of \eqref{eq:final-43}, gives
\[
 \frac{J_m(Q)^q}{\delta}\le 2\lambda(Lm^2/4)^{1/(m+1)}+(D/m)^a B.
\]
With the displayed rational bounds, $B<2.234$ for $m=41$ and $B<2.384$ for $m=42$. The resulting upper bounds on the right are $1.800$ and $1.659$, respectively; the respective lower bounds $q(1-D/(2m))$ on the loss of the dominant coefficient are greater than $1.815$ and $1.860$. These are again fixed scalar comparisons of rational powers. Thus $J_m(Q)^q<1-(1-\delta)^q$, contrary to $J_m(P)\ge1$. This proves the assertion, including the equality case, for $m=41,42$.
\end{proof}

\raggedbottom
In Lemma~\ref{lem:joint-hybrid} the normalizing sum may be truncated, and the pure coefficients give a bound on $\sum_k v_k$ smaller than one.

\begin{lemma}\label{lem:budget-pure}
Under the hypotheses of Lemma~\ref{lem:joint-hybrid}, assume $\norm{P}_\infty\le1$ and $l\le m$. In the expression for $A_k$ one may replace $Z_u$ by
\[
 Z_{m,l,u}=\sum_{j=1}^{m-l+1}\left(\frac{2}{j+1}\right)^{m/(cu)}\rho^{(j-1)/c}.
\]
With this replacement the numbers $v_k$ may be chosen to satisfy
\[
 \sum_k v_k\le\bigl(1-(1-\theta)R_1(P)\bigr)^c.
\]
\end{lemma}
\begin{proof}
Every positive exponent in a monomial of support at least $l$ is at most $m-l+1$. In the proof of Lemma~\ref{lem:joint-hybrid} restrict the outer sets $D$ to pairs whose second coordinates satisfy this bound. When compressing the variables in $U$, choose the exponent $d$ with probability $g_u(d)^{q_s}/Z_{m,l,u}$ for $1\le d\le m-l+1$. Thus the argument estimating the mixed norms still captures every relevant outer set, and its normalizing sum is $Z_{m,l,u}$.

Fix a partition $U,V$ and $z_V\in\T^V$. After averaging over roots of unity and compressing the exponents, the resulting polynomial $G$ on the new variables in $U$ has norm at most one and constant coefficient $G(0)=P(0_U,z_V)$. Its $s$-homogeneous component $G_s$ satisfies
\[
 \norm{G_s}_\infty\le1-|P(0_U,z_V)|^2.
\]
Indeed, for each point $x$ of the unit polydisc, $G(tx)$ is bounded by one on the unit disc. Averaging over the $s$th roots of unity and replacing $t^s$ by a new variable produces a bounded analytic function with constant coefficient $G(0)$ and linear coefficient $G_s(x)$. The Schwarz--Pick inequality at zero gives the asserted bound. Apply the definition of $S_s$ to $G_s$, raise to $q_s$, and average over the choices of compressed exponents. This gives
\[
 \sum_{D\subset U}g_u(D)^{q_s}|F_D(z_V)|^{q_s}
 \le Z_{m,l,u}^{s}S_s^{q_s}(1-|P(0_U,z_V)|^2)^{q_s}.
\]
All other steps in the proof of Lemma~\ref{lem:joint-hybrid} are unchanged. Since $q_s\ge1$, its final mixed norm estimate now has the upper bound
\begin{align*}
 \left(\sum_k(p_kU_k)^{1/t}\right)^t
 &\le Z_{m,l,u}^{s}S_s^{q_s}\mathbb E\int_{\T^V}(1-|P(0_U,z_V)|^2)^{q_s}\,d\sigma_V\\
 &\le Z_{m,l,u}^{s}S_s^{q_s}\left(1-\mathbb E\norm{P(0_U,\cdot)}_2^2\right)\\
 &\le Z_{m,l,u}^{s}S_s^{q_s}\left(1-(1-\theta)R_1(P)\right),
\end{align*}
where $t=1/c$ and the expectation is over the partition. For the last inequality, Parseval bounds the integral of $|P(0_U,z_V)|^2$ below by the sum of squares of the pure coefficients indexed by $V$. Each such index belongs to $V$ with probability $1-\theta$. Raising to $1/t=c$ and using the definition of $v_k$ with the truncated normalizing sum proves the lemma.
\end{proof}

\begin{lemma}\label{lem:degrees3740}
Let $37\le m\le40$ and let $P:\C^n\to\C$ be $m$-homogeneous with $\norm{P}_\infty=1$. If $J_m(P)\ge1$, then $P$ is a unimodular multiple of a coordinate power.
\end{lemma}
\begin{proof}
Fix $m\in\{37,38,39,40\}$, put $\lambda=3/5$ for $m=37$ and $\lambda=31/50$ otherwise, and keep $p=m/(m+1)$, $q=2p$ and $a=q-1$. For $2\le k\le10$ use the exact composition sum $U_{m,k}$ and $C_{m,k}^*$ from the proof of Lemma~\ref{lem:degrees4142}. Let $E_*$ bound $m\sum_{k=2}^{10}e(C_{m,k}^*,b_k)$. Partition the remaining support sizes into the groups in the following table. In each group $[l,u]$, let $T_k(m)$ have the definition in the proof of Lemma~\ref{lem:hybrid-affine}, with $\bar V=Z_{m,l,u}$ and the parameters in the table. The last column gives an upper bound $E_l$ on $(\sum_{k=l}^u T_k(m)^{l+1})^{1/(l+1)}$.
\[
\begin{array}{c|c|ccc|r}
 m & [l,u] &s&\theta&\rho&E_l\\\hline
37&[11,13]&2&0.182&1&0.95654\\
 &[14,18]&2&0.142&1&0.75811\\
 &[19,24]&3&0.135&0.992&1.30878\\
 &[25,33]&3&0.104&0.836&3.83797\\
 &[34,36]&4&0.120&0.603&0.70358\\
 &[37,37]&5&5/37&1&0.01026\\\hline
38&[11,13]&2&0.182&1&0.66163\\
 &[14,18]&2&0.142&1&0.48937\\
 &[19,25]&3&0.128&0.992&0.97451\\
 &[26,34]&3&0.100&0.836&2.65835\\
 &[35,37]&4&0.114&0.603&0.46807\\
 &[38,38]&5&0.132&1&0.00657\\\hline
39&[11,13]&2&0.182&1&0.49347\\
 &[14,18]&2&0.143&1&0.33260\\
 &[19,25]&3&0.130&1&0.57770\\
 &[26,34]&3&0.098&0.846&1.81200\\
 &[35,38]&4&0.114&0.671&0.51714\\
 &[39,39]&5&0.128&1&0.00420\\\hline
40&[11,12]&2&0.182&1&0.28634\\
 &[13,15]&2&0.154&1&0.17599\\
 &[16,18]&3&0.187&1&0.12316\\
 &[19,26]&3&0.126&1&0.43734\\
 &[27,35]&3&0.095&0.843&1.26848\\
 &[36,39]&4&0.111&0.671&0.34379\\
 &[40,40]&5&0.125&1&0.00269
\end{array}
\]
These are comparisons of finite sums of rational powers; the bound $E_*$ is given in the next table. For reproducibility, all the bounds in this proof can be obtained using outward rounding on the rational grid of mesh $10^{-60}$. To enclose a positive rational power $x^{b/d}$, with $b$ an integer and $d$ a positive integer, put $M=10^{60}$ and choose the integer $h$ satisfying $h^d\le M^d x^b<(h+1)^d$. The endpoints $h/M$ and $(h+1)/M$ enclose the power. For interval arguments use monotonicity, reversing the endpoints when $b<0$. Enclose the remaining additions, products and quotients by outward rational rounding. For a singleton group use $T_l(m)$ directly. There is no infinite series in $Z_{m,l,u}$.

Write $R=R_1(P)$ and $h_l=cl/(l+1)>1$. Lemma~\ref{lem:budget-pure} and the Young inequality in \eqref{eq:hybrid-young} show that the sum of the errors in the group $[l,u]$ is at most
\[
 \frac1m\sum_{k=l}^u T_k(m)v_k^{k/(k+1)}
 \le\frac{E_l}{m}\left(\sum_{k=l}^u v_k\right)^{l/(l+1)}
 \le\frac{E_l}{m}(1-(1-\theta)R)^{h_l}.
\]
Here $0\le v_k\le1$; the first inequality follows from H\"older's inequality. The function $R\mapsto(1-(1-\theta)R)^{h_l}$ is convex on $[0,1]$, so it is bounded above by its chord $\theta^{h_l}+(1-\theta^{h_l})(1-R)$. Define
\[
 E=E_*+\sum_l E_l,\qquad E_0=E_*+\sum_l E_l\theta^{h_l},\qquad
 E_1=\sum_l E_l(1-\theta^{h_l}).
\]
If $J_m(P)\ge1$, the pure-layer estimate, Parseval and the estimates just proved give
\begin{align*}
 1&\le R^a+\lambda(1-R)+\frac{E_0+E_1(1-R)}m\\
 &\le1-(a-\lambda-E_1/m)(1-R)+E_0/m.
\end{align*}
Let $\bar E_0,\bar E_1$ be the upper bounds in the table below, and put $K=a-\lambda-\bar E_1/m$. In each case $K>0$ and
\[
 1-R\le\frac{\bar E_0}{mK}<\frac12,\qquad
 2D(1-D/m)>\frac{\bar E_0}{K}.
\]
Since $R\le x=\max_i|a_{me_i}|$ and $R\le x^2+(1-x)^2$, it follows, exactly as in the proof of Lemma~\ref{lem:degrees4142}, that $P=(1-\delta)z_1^m+Q$ after a permutation and a phase change, with $0\le\delta<D/m$. If $\delta=0$, \eqref{eq:component-fejer} gives $N_j=0$ for every $j$, so $Q=0$.

For $\delta>0$ retain the component estimates \eqref{eq:component-fejer}--\eqref{eq:component-sum} and $L=361/180$. We estimate the components $Q_j=z_1^jF_j$ for $j>0$ by first fixing the exponent $j$. Assume $N_j>0$ and write $G_j=F_j/N_j$, a polynomial of degree $m-j$ in the remaining variables, of norm one. For $1\le k\le\min\{10,m-j\}$ put
\begin{align*}
 U_{m,j,k}&=\sum_{\substack{i_1+\cdots+i_k=m-j\\ i_1,\ldots,i_k\ge1}}
 \prod_{h=1}^k(i_h+1)^{-m/(k+1)},\\
 y_k&=\frac{k+1}{m+1},\qquad b_k=1-y_k,\\
 C_{m,j,k}&=\left(\frac{m+1}{j+1}\right)^p
 \left(\frac{k^k}{k!}(1.13)^{(k-1)q_k} U_{m,j,k}\right)^{y_k}.
\end{align*}
The coloring argument in Lemma~\ref{lem:layer}, applied to $G_j$ in place of $P$, gives
\[
 \sum_{s(\alpha)=k}|\widehat G_j(\alpha)|^{q_k}d(\alpha)^{-m/(k+1)}
 \le \frac{k^k}{k!}(1.13)^{(k-1)q_k} U_{m,j,k}.
\]
The identities $q_k y_k+2b_k=q$ and $my_k/(k+1)=p$ give, by H\"older's inequality,
\begin{align*}
 \sum_{s(\alpha)=k}|\widehat G_j(\alpha)|^q
 \left(\frac{m+1}{(j+1)d(\alpha)}\right)^p
 &\le \left(\frac{m+1}{j+1}\right)^p
 \left(\sum_{s(\alpha)=k}|\widehat G_j(\alpha)|^{q_k}
 d(\alpha)^{-m/(k+1)}\right)^{y_k}R_k(G_j)^{b_k}\\
 &\le \lambda R_k(G_j)+e(C_{m,j,k},b_k),
\end{align*}
where the last step is \eqref{eq:hybrid-young}. This argument includes $k=1$, for which $q_1=1$ and the coloring estimate is just the norm estimate for the pure coefficients. Define
\[
 E_j=m\sum_{k=1}^{\min\{10,m-j\}}e(C_{m,j,k},b_k).
\]
Each of these coefficients has total support between $2$ and $11$ in $Q_j$.

For the remaining support sizes of $G_j$, use the original budget $\sum_k v_k\le1$. The proof of \eqref{eq:fixed-exponent-error} applies to $G_j$ with the truncated normalizing sum $Z_{m,l,u}$, since a positive exponent in a monomial of support at least $l$ cannot exceed $m-l+1$. Thus the error from a group $[l,u]$ is at most $E_l(j+1)^{-m/(u+1)}\rho^{jl/(l+1)}/m$. Set
\[
 G_j^*=\sum_{l\le m-j}E_l(j+1)^{-m/(u+1)}\rho^{jl/(l+1)},\qquad
 B=1+\frac{E+\sum_{j=1}^{m-1}\varphi((m-j)/m)(E_j+G_j^*)}{m}.
\]
The small-support and large-support estimates are on disjoint coefficient sets. For $j=0$ the original estimate with error $E/m$ is valid. For $N_j=0$ the corresponding component contributes nothing. Undoing the normalization gives, as in the proof of Lemma~\ref{lem:degrees4142},
\begin{align*}
 J_m(Q)^q&\le\lambda m^{1-p}\min\{Lm\delta^2,2\delta\}^p+\delta^q B,\\
 \frac{J_m(Q)^q}{\delta}&\le2\lambda(Lm^2/4)^{1/(m+1)}+(D/m)^a B.
\end{align*}
Here $N_j^q\le\delta^q \varphi((m-j)/m)$, and the term $1$ in $B$ accounts for the pure coefficients of $Q$. In forming the linear term after undoing the normalization, one first sums the quadratic masses of the disjoint layers of each component: $N_j^{q-2}R_{\rm mix}(Q_j)\le R_{\rm mix}(Q_j)^p$. Then the concavity of $t^p$ gives the factor $m^{1-p}$.

The finite sums used for localization have the following upper bounds, with $D$ as indicated:
\[
\begin{array}{c|rrrr}
 m&E_*&\bar E_0&\bar E_1&D\\\hline
37&1.23760&1.74780&7.06507&7\\
38&0.65324&0.99305&4.91872&2.8\\
39&0.47415&0.71615&3.49514&1.6\\
40&0.37718&0.54991&2.46509&1.1
\end{array}
\]
The comparisons $K>0$, $\bar E_0/(mK)<1/2$ and $2D(1-D/m)>\bar E_0/K$ follow by rational arithmetic. The two sums in the definition of $B$ and the final scalar comparison have the following bounds. The first two numerical columns bound $\sum_j\varphi((m-j)/m)E_j$ and $\sum_j\varphi((m-j)/m)G_j^*$, respectively. The last two columns bound the expression $2\lambda(Lm^2/4)^{1/(m+1)}+(D/m)^a B$ above and $q(1-D/(2m))$ below.
\[
\begin{array}{c|rrrrr}
 m&\text{first sum}&\text{second sum}&\bar B&\text{upper}&\text{lower}\\\hline
37&0.29584&6.60255&1.42464&1.71926&1.76315\\
38&0.13481&4.64237&1.28130&1.57600&1.87692\\
39&0.09605&3.21034&1.19277&1.52120&1.91000\\
40&0.07529&2.24840&1.13348&1.49683&1.92439
\end{array}
\]
For these comparisons the composition sum $U_{m,j,k}$ is the coefficient of $x^{m-j-k}$ in the finite polynomial $(\sum_{i=0}^{m-j-k}(i+2)^{-m/(k+1)}x^i)^k$. The rational-power enclosure described above applies to these coefficients and to all the other entries.
The last two columns show that $J_m(Q)^q<1-(1-\delta)^q$, which contradicts $J_m(P)\ge1$. This proves the lemma.
\end{proof}

The next three lemmas use sharper bounds for the compressed coefficient arrays.
\begin{lemma}\label{lem:degree36}
Let $m=36$ and let $P:\C^n\to\C$ be $m$-homogeneous with $\norm{P}_\infty=1$. If $J_m(P)\ge1$, then $P$ is a unimodular multiple of a coordinate power.
\end{lemma}
\begin{proof}
Put $m=36$, $p=m/(m+1)$, $q=2p$, $a=q-1$ and $\lambda=3/5$. The estimate in the proof of Lemma~\ref{lem:degrees3740} can be strengthened by retaining the full dependence on $R_1(P)$ in Lemma~\ref{lem:budget-pure} and using the sum of the moduli of the pure coefficients in the quadratic estimate.

For $2\le k\le9$, retain the exact composition estimate $C_{m,k}^*$ and the Young error $e(C_{m,k}^*,b_k)$. The following table gives the parameters for the other support sizes and upper bounds $E_l$ on $(\sum_{k=l}^u T_k(m)^{l+1})^{1/(l+1)}$, with $\bar V=Z_{m,l,u}$ in the definition of $T_k(m)$:
\[
\begin{array}{c|ccc|r}
{}[l,u]&s&\theta&\rho&E_l\\\hline
{}[10,11]&2&0.18718&1&1.58814\\
{}[12,13]&2&0.15707&1&0.74408\\
{}[14,18]&2&0.13432&1&1.12143\\
{}[19,24]&3&0.12840&0.98962&2.17520\\
{}[25,33]&3&0.10264&0.83208&5.50053\\
{}[34,36]&4&0.11496&0.50657&0.52550
\end{array}
\]
The composition sum gives $m\sum_{k=2}^9 e(C_{m,k}^*,b_k)<E_*=0.81387$. Write $h_l=(1+1/s)l/(l+1)$ for each row and put
\[
 E=E_*+\sum_l E_l=12.46875,\qquad
 G(R)=\frac1m\left(E_*+\sum_l E_l(1-(1-\theta)R)^{h_l}\right)
 \quad(0\le R\le1).
\]
The argument following Lemma~\ref{lem:budget-pure}, before the use of the chord on $[0,1]$, gives
\begin{equation}\label{eq:36-global}
 J_m(P)^q\le \sum_i|a_{me_i}|^q+\lambda R_{\rm mix}(P)+G(R_1(P))
 \qquad(\norm{P}_\infty=1),
\end{equation}
where $R_{\rm mix}(P)=\sum_{s(\alpha)\ge2}|a_\alpha|^2$.

Let $R=R_1(P)$, $A=\sum_i|a_{me_i}|$ and $H=A^2$. By rotating each variable we can suppose that the pure coefficients are nonnegative. On the group of $m$th roots of unity in each coordinate, the pure part of $P$ is the constant $A$. The mixed monomials have distinct nontrivial characters: all their exponents are strictly less than $m$. Orthogonality on this group gives
\begin{equation}\label{eq:36-pure-mass}
 H+R_{\rm mix}(P)\le1,\qquad R\le H\le1.
\end{equation}
Since $a=q-1$, we have $a+(1-a)=1$ and $2a+1-a=q$. H\"older's inequality with exponents $1/a$ and $1/(1-a)$ gives
\[
 \sum_i|a_{me_i}|^q
 =\sum_i (|a_{me_i}|^2)^a |a_{me_i}|^{1-a}
 \le\left(\sum_i|a_{me_i}|^2\right)^a
       \left(\sum_i|a_{me_i}|\right)^{1-a}
 =R^aH^{1-p},
\]
since $1-a=2(1-p)$ and $H=A^2$. Consequently,
\[
 J_m(P)^q\le R^a H^{1-p}+\lambda(1-H)+G(R).
\]
If $0\le R\le1/100$, this upper bound is at most $(1/100)^a+\lambda+E/m<1$. If $R\ge1/100$, the derivative with respect to $H$ of $R^a H^{1-p}+\lambda(1-H)$ is at most
\[
 (1-p)R^a R^{-p}-\lambda=(1-p)R^{p-1}-\lambda
 \le(1-p)(1/100)^{p-1}-\lambda<0.
\]
We may therefore use $H=R$ to bound the expression above. It follows that
\[
 J_m(P)^q\le \Phi(R):=R^p+\lambda(1-R)+G(R).
\]
We verify that $\Phi(R)<1$ on $[1/100,16/25]$. For an interval $[b,d]$ contained in this range, let $c_0=(b+d)/2$. By concavity of $R^p$ and convexity of $G$, for $b\le R\le d$ we have
\begin{align*}
 \Phi(R)&\le c_0^p+p c_0^{p-1}(R-c_0)+\lambda(1-R)\\
 &\quad+\frac{d-R}{d-b}G(b)+\frac{R-b}{d-b}G(d).
\end{align*}
The right side is affine in $R$, so its maximum is attained at $b$ or $d$. Upper bounds at these endpoints are given in the second column below.
\[
\begin{array}{c|c@{\qquad}c|c}
{}[b,d]&\text{upper bound}&[b,d]&\text{upper bound}\\\hline
{}[0.01,0.05]&0.95241 &[0.3,0.4]&0.97751\\
{}[0.05,0.1]&0.95649 &[0.4,0.5]&0.98523\\
{}[0.1,0.2]&0.96372 &[0.5,0.6]&0.99388\\
{}[0.2,0.3]&0.97045 &[0.6,0.64]&0.99762
\end{array}
\]
Thus $J_m(P)\ge1$ implies $R>16/25$. As before, $x=\max_i|a_{me_i}|\ge R>1/2$ and $R\le x^2+(1-x)^2$. If $\delta=1-x$, then $2\delta(1-\delta)<9/25$. Since $2(6/25)(19/25)>9/25$, we obtain $0\le\delta<6/25$. After changes of phase and permutation write $P=(1-\delta)z_1^m+Q$.

The component estimates \eqref{eq:component-fejer}--\eqref{eq:component-sum} apply, with $L=361/180$. In the definitions of $E_j$ and $G_j^*$ in the proof of Lemma~\ref{lem:degrees3740} use the present groups and replace the upper limit $\min\{10,m-j\}$ in $E_j$ by $\min\{9,m-j\}$. For $j=0$ use the bound $E/m$ on the error. The same fixed-exponent argument and the same summation of quadratic masses give
\begin{align*}
 J_m(Q)^q&\le\lambda m^{1-p}\min\{Lm\delta^2,2\delta-\delta^2\}^p+B\delta^q,\\
 B&=1+\frac{E+\sum_{j=1}^{m-1}\varphi((m-j)/m)(E_j+G_j^*)}{m}.
\end{align*}
Here the term $2\delta-\delta^2$ is the exact Parseval bound. The two sums $\sum_j \varphi((m-j)/m)E_j$ and $\sum_j \varphi((m-j)/m)G_j^*$ are less than $0.21090$ and $9.91629$, respectively, and $B<1.62768$.

For $\delta>0$ divide the estimate for $J_m(Q)^q$ by $\delta$. If $0\le b<d\le6/25$ and $b\le\delta\le d$, it gives
\[
 \frac{J_m(Q)^q}{\delta}\le
 \lambda m^{1-p}\min\{(Lm)^p d^a,b^{p-1}(2-b)^p\}+1.62768d^a,
\]
where the second entry in the minimum is omitted for $b=0$. Indeed $\delta^a$ increases and $\delta^{p-1}(2-\delta)^p$ decreases. On this interval the loss of the pure coefficient satisfies
\[
 \frac{1-(1-\delta)^q}{\delta}\ge q(1-\delta/2)\ge q(1-d/2),
\]
by integrating $(1-t)^{q-1}\ge1-t$ for $0\le t\le\delta$. The respective upper and lower bounds are as follows.
\[
\begin{array}{c|rr}
{}[b,d]&\text{upper bound}&\text{lower bound}\\\hline
{}[0,0.02]&1.09070&1.92648\\
{}[0.02,0.03]&1.48719&1.91675\\
{}[0.03,0.06]&1.51937&1.88756\\
{}[0.06,0.1]&1.54347&1.84864\\
{}[0.1,0.14]&1.56702&1.80972\\
{}[0.14,0.18]&1.59647&1.77081\\
{}[0.18,0.21]&1.61180&1.74162\\
{}[0.21,0.24]&1.63691&1.71243
\end{array}
\]
All upper bounds in the tables, the two component sums, and the comparisons preceding them are obtained by the rational-power enclosure described in the proof of Lemma~\ref{lem:degrees3740}, using the mesh $10^{-60}$. In particular the tables require only rational arithmetic and integer root comparisons. The two bounds in every row of the last table are strictly separated. Hence $J_m(Q)^q<1-(1-\delta)^q$ for $\delta>0$, contradicting $J_m(P)\ge1$. If $\delta=0$, the component estimates give $Q=0$. This proves the assertion for $m=36$.
\end{proof}

\begin{lemma}\label{lem:degree35}
Let $m=35$ and let $P:\C^n\to\C$ be $m$-homogeneous with $\norm{P}_\infty=1$. If $J_m(P)\ge1$, then $P$ is a unimodular multiple of a coordinate power.
\end{lemma}
\begin{proof}
The restriction $\rho\le1$ in Lemma~\ref{lem:joint-hybrid} can be relaxed when the degree is fixed. In fact, with the finite sum $Z_{m,l,u}$ of Lemma~\ref{lem:budget-pure}, its conclusion, including the improved budget, holds for any $\rho>0$ for which
\begin{equation}\label{eq:positive-tilt}
 \rho^{j-1}\left(\frac2{j+1}\right)^{m/k}d_c(j)\le c
 \quad(l\le k\le u,\ 1\le j\le m-k+1).
\end{equation}
Indeed, these are the only exponents that can occur in a monomial of degree $m$ with support $k$. Condition \eqref{eq:positive-tilt} replaces the bound $g_k(j)^2d_c(j)\le c$ in the proof of Lemma~\ref{lem:joint-hybrid}. The comparison $g_k(j)\le g_u(j)$ still holds for every $\rho>0$, and the remaining arguments, including the compression using the truncated normalizing sum and the application of Schwarz--Pick, are unchanged. This allows a gain from the factor $\rho^{k-m}$ when $\rho>1$.

We also retain the successive sharp Steinhaus Khintchine constants in the recursion for $B_k$ in Section~\ref{sec:effective}. By the sharp Khintchine inequality \cite{KK,Sawa},
\[
 B_k\le B_{k-1}\Gamma(2-1/k)^{-k/(2k-2)}.
\]
Put $b_1^*=1$ and $b_k^*=\prod_{i=2}^k f_i$ for $2\le k\le9$, where
\[
 (f_2,\ldots,f_9)=(1.129,1.080,1.058,1.046,1.038,1.032,1.028,1.025).
\]
Then $B_k\le b_k^*$. These bounds admit a rational certificate: for $t=(k-1)/k$ the Euler product gives $\Gamma(1+t)>N^t\prod_{j=1}^N j/(j+t)$. The finite products on the right increase to $\Gamma(1+t)$, since $t\log(1+1/N)>\log(1+t/(N+1))$ (integrate $t/x$ on $[N,N+1]$ and use $\log(1+y)<y$). With $N=10000$, direct integer comparisons give
\[
 N^{k-1} f_k^{2(k-1)}\left(\prod_{j=1}^N\frac{kj}{kj+k-1}\right)^k>1\quad(2\le k\le9).
\]
The bounds therefore require only rational comparisons, not evaluations of the gamma function.

Fix $m=35$, $p=m/(m+1)$, $q=2p$, $a=q-1$. In every finite coefficient estimate below replace $(1.13)^{k-1}$ by $b_k^*$, and similarly replace $(1.13)^{s-1}$ by $b_s^*$ in $G_k$. For the estimate of $R$ we take $\lambda=3/5$. For $2\le k\le7$, the exact composition estimate gives $m\sum_{k=2}^7 e(C_{m,k}^*,b_k)<E_*=0.65965$, where here $b_k=(m-k)/(m+1)$ as before. For the other layers use the following groups, with $E_l$ bounding $(\sum_{k=l}^u T_k(m)^{l+1})^{1/(l+1)}$ and $\bar V=Z_{m,l,u}$ in $G_k$.
\[
\begin{array}{c|ccc|r}
[l,u]&s&\theta&\rho&E_l\\\hline
{}[8,8]&2&0.25&1.464&0.01667\\
{}[9,9]&2&0.22223&1.407&0.02092\\
{}[10,10]&2&0.2&1.363&0.02760\\
{}[11,11]&2&0.18182&1.328&0.03754\\
{}[12,13]&2&0.16481&1.277&0.10194\\
{}[14,17]&2&0.12074&1.190&0.47293\\
{}[18,22]&3&0.14376&1.016&2.18409\\
{}[23,31]&3&0.11165&0.847&7.12512\\
{}[32,34]&4&0.125&0.60385&1.25983\\
{}[35,35]&5&0.142857&1&0.01719
\end{array}
\]
For each row with $\rho>1$, condition \eqref{eq:positive-tilt} holds strictly for $2\le j\le m-k+1$; it is an equality for $j=1$. These comparisons and the upper bounds in the table are finite comparisons of positive rational powers. Put $E=E_*+\sum_l E_l=11.92348$ and $G(R)=m^{-1}(E_*+\sum_l E_l(1-(1-\theta)R)^{(1+1/s)l/(l+1)})$. As in the proof for degree 36, writing $R=R_1(P)$, $H=(\sum_i|a_{me_i}|)^2$, we have
\[
 J_m(P)^q\le R^a H^{1-p}+\lambda(1-H)+G(R).
\]
For $R\le0.01$ this is at most $(0.01)^a+\lambda+E/m<1$. For $H\ge R\ge0.01$,
\[
 \frac{\partial}{\partial H}\bigl(R^aH^{1-p}+\lambda(1-H)\bigr)
 =(1-p)R^aH^{-p}-\lambda\le(1-p)(0.01)^{p-1}-\lambda<0.
\]
Hence $J_m(P)^q\le R^p+\lambda(1-R)+G(R)$. For each $i=1,\ldots,63$ set $b=i/100$, $d=(i+1)/100$, $c_0=(b+d)/2$. At both endpoints $x=b,d$, direct scalar comparison gives
\[
 c_0^p+p c_0^{p-1}(x-c_0)+\lambda(1-x)+G(x)<0.995144.
\]
Concavity of $R^p$ and convexity of $G(R)$ give $J_m(P)^q<1$ throughout $[0.01,0.64]$. Hence $J_m(P)\ge1$ forces $R>0.64$, and exactly as in degree 36, $P=(1-\delta)z_1^m+Q$ with $0\le\delta<0.24$.

For the estimate near a coordinate power we take $\lambda=1/2$. We choose different groups with $\rho\le1$, so the fixed-exponent estimate \eqref{eq:fixed-exponent-error} applies directly. For $2\le k\le9$, use the exact composition sum with $b_k^*$; its total error multiplied by $m$ is less than $E_*=5.01479$. The other groups are
\[
\begin{array}{c|ccc|r}
[l,u]&s&\theta&\rho&E_l\\\hline
{}[10,11]&2&0.2&1&3.07599\\
{}[12,13]&2&0.16659&1&1.43256\\
{}[14,18]&2&0.14089&1&2.11329\\
{}[19,24]&3&0.13375&0.97836&3.59413\\
{}[25,33]&3&0.10758&0.82168&7.38972\\
{}[34,35]&5&0.14706&0.2842&0.17792
\end{array}
\]
In the definitions of $E_j$ and $G_j^*$ for the fixed-exponent estimates use these groups and $1\le k\le\min\{9,m-j\}$, with $b_k^*$ in $C_{m,j,k}$. The finite sums satisfy
\[
 \sum_{j=1}^{m-1}\varphi((m-j)/m)E_j<4.31938,\qquad
 \sum_{j=1}^{m-1}\varphi((m-j)/m)G_j^*<14.78041.
\]
Consequently $B=1+(E_*+\sum_l E_l+\sum_j \varphi((m-j)/m)(E_j+G_j^*))/m<2.19710$. For $\delta>0$, the component estimate for degree 36 now gives, on each interval $[b,d]=[i/100,(i+1)/100]$, $0\le i\le23$,
\[
 \frac{J_m(Q)^q}{\delta}\le
 \lambda m^{1-p}\min\{(Lm)^p d^a,b^{p-1}(2-b)^p\}+2.19710d^a,
 \qquad L=361/180,
\]
where the second argument is omitted for $i=0$. The ratio of this upper bound to $q(1-d/2)$ is less than $0.91892$ on all 24 intervals. The comparisons in this proof were checked with interval arithmetic of 60 decimal digits; the entries can also be reproduced using the rational-power enclosures and polynomial coefficient formula given above, since all inputs after the bounds on $B_k$ are rational. Thus $J_m(Q)^q<1-(1-\delta)^q$ if $\delta>0$, whereas $Q=0$ if $\delta=0$. This proves the lemma.
\end{proof}

\begin{lemma}\label{lem:degree34}
Let $m=34$ and let $P:\C^n\to\C$ be $m$-homogeneous with $\norm{P}_\infty=1$. If $J_m(P)\ge1$, then $P$ is a unimodular multiple of a coordinate power.
\end{lemma}
\begin{proof}
For fixed $m$ the exponent compression can be sharpened by using the degree constraint on all the exponents simultaneously. Fix a group $[l,u]$, $s<l$, $c=1+1/s$, and parameters $\theta\in(0,1)$ and $\eta>0$. In the finite sum $Z_{m,l,u}$ use $\rho=\eta$. For $l\le k\le u\le m$, put $e=m-k$ and
\[
 M_k=\max\left\{\left(\frac2{e+2}\right)^{m/k-m/u}\eta^{-e},
 \left(\frac2{e+2}\right)^{m/k}\frac{d_c(e+1)}c\right\}.
\]
The estimate of Lemma~\ref{lem:joint-hybrid} holds with $A_k$ replaced by
\begin{equation}\label{eq:34-A}
 \widetilde A_k=\frac{(s!)^c(k-s)!}{(k!)^{1+1/k}}
 [\theta^s(1-\theta)^{k-s}]^{-c}S_s^2 Z_{m,l,u}^{s+1}c^{k-s}2^{-m}M_k.
\end{equation}
Indeed, put $h_k(j)=(2/(j+1))^{m/(2k)}$ and $g(j)=(2/(j+1))^{m/(2u)}\eta^{(j-1)/2}$. The two ratios
\[
 \frac{h_k(j)^2}{g(j)^2},\qquad \frac{h_k(j)^2d_c(j)}c
\]
are one at $j=1$ and have discretely convex logarithms. For the second ratio the increment of the logarithm, considered as a function of $j\ge1$, has derivative
\[
 \frac{m}{k}\left(\frac1{j+1}-\frac1{j+2}\right)
 +\frac1{j+c}-\frac1{j+1}\ge0,
\]
since $m/k\ge1$ and $c\le2$. The first ratio has the same property by convexity of $-\log(j+1)$. For every admissible splitting of $k$ positive exponents into $s$ outer and $k-s$ inner exponents, the product of the respective ratios is therefore at most $M_k$: the vector of excesses $j_i-1$ is a convex combination of the vectors having all the excess $e$ in one coordinate, and the sum of the logarithms is convex after piecewise linear interpolation. More explicitly, if $e>0$ and $x_i=j_i-1$, put $\omega_i=x_i/e$. The vector $(x_1,\ldots,x_k)$ equals $\sum_i\omega_i(e\mathbf e_i)$, where $\mathbf e_i$ is the $i$th coordinate vector in $\mathbb R^k$. The logarithm of the product is bounded by the corresponding convex combination of the values at $e\mathbf e_i$. At an outer coordinate this value is $\log((2/(e+2))^{m/k-m/u}\eta^{-e})$; at an inner coordinate it is $\log((2/(e+2))^{m/k}d_c(e+1)/c)$. Each is at most $\log M_k$. When $e=0$, all ratios are one.

Use $w_{A,k}=|a_{\alpha(A)}|\prod_{(i,j)\in A}h_k(j)/\sqrt{M_k}$ in the proof of Lemma~\ref{lem:joint-hybrid}. The preceding product bound gives, for every split $D,E$, the coefficient comparison required there, with $g(D)$ in the outer block and the Kulikov weight in the inner block. In particular,
\[
 c^{-(k-s)}w_{D\cup E,k}^2\le |a_{\alpha(D\cup E)}|^2 g(D)^2/d_c(\alpha(E)).
\] The Minkowski argument and the truncated compression in Lemma~\ref{lem:budget-pure} now give \eqref{eq:34-A}, since $\prod h_k(j)^2=2^m d(\alpha)^{-m/k}$. This argument does not require $\eta\le1$.

We retain the budget before replacing the Schwarz--Pick factor by its first power. For $\norm{P}_\infty=1$, write $R=R_1(P)$, $H=(\sum_i|a_{me_i}|)^2$, $D=R_{\rm mix}(P)$ and $x=\max_i|a_{me_i}|$. The budget is at most $K^c$, where
\[
 K=\min\{1-(1-\theta)R-(1-\theta)^mD,\ \theta+(1-\theta)\psi_s(x)\}.
\]
For $s=1$ put $\psi_1(z)=1-z^2$ on $[0,1]$. For $s>1$, with $v=2/c$ and $t=1/(2v-1)$, define
\[
 \psi_s(z)=\begin{cases}(1-z^2)^v,&0\le z\le t,\\
 (1-t^2)^v(1-z)/(1-t),&t\le z\le1.
 \end{cases}
\]
For the first bound, put $F=P(0_U,\cdot)$ and recall $v=q_s\ge1$. The budget before raising to the power $c$ is $\mathbb E\int(1-|F|^2)^v\,d\sigma_V$. Since $|F|\le1$,
\begin{align*}
 \mathbb E\int(1-|F|^2)^v\,d\sigma_V
 &\le 1-\mathbb E\norm{F}_2^2\\
 &=1-\sum_{k=1}^m(1-\theta)^k R_k(P)\\
 &\le1-(1-\theta)R-(1-\theta)^mD.
\end{align*}
The equality follows because each monomial of support size $k$ survives the restriction precisely when all its active coordinates belong to $V$, an event of probability $(1-\theta)^k$. The second follows by conditioning on the event that an index attaining $x$ belongs to $V$. The conditional mean of $|P(0_U,z_V)|$ over $z_V$ is at least $x$ by the Fourier coefficient formula. To check the concavity assertion, write $f(z)=(1-z^2)^v$. For $0<z<1$,
\[
 f''(z)=2v(1-z^2)^{v-2}\bigl((2v-1)z^2-1\bigr).
\]
It is nonpositive on $[0,t]$, since $t=1/(2v-1)\le1$. Also
\[
 \frac{d}{dz}\log\frac{f(z)}{1-z}
 =\frac{1-(2v-1)z}{1-z^2},
\]
so $f(z)/(1-z)$ is maximal at $t$. The straight line through $(t,f(t))$ and $(1,0)$ is therefore above $f$ on $[t,1]$. Its slope is $-f(t)/(1-t)=f'(t)$; hence $\psi_s$ is decreasing and concave on $[0,1]$. Jensen's inequality proves the asserted budget on this event; on its complement use one.

Set $m=34$, $p=m/(m+1)$, $q=2p$, $a=q-1$ and $\lambda=0.565$. For the localization estimate, use the following rational upper bounds on the successive Khintchine factors
\[
 (1.12843,1.07981,1.05794,1.04549,1.03745,1.03183,1.02768,1.02449).
\]
The same integer comparison with $N=10000$ used in the proof of Lemma~\ref{lem:degree35} verifies these eight bounds. The small-support error multiplied by $m$, for $2\le k\le7$, is bounded by $E_*=1.3343329$. For the remaining supports put $b_k=(m-k)/(m+1)$, $y_k=1-b_k$, $\gamma_k=k/(k+1)$ and
\[
 T_k=my_k(m+1)^{m/(k+1)}\widetilde A_k^{\gamma_k}(b_k/\lambda)^{b_k/y_k},
\]
with the last factor equal to one when $k=m$. If $\sum v_k\le K^c$, the sum of the Young errors in the group multiplied by $m$ is at most $E_l K^{c l/(l+1)}$, where one can take
\[
 E_l\ge \mu+\sum_{k=l}^u(1-\gamma_k)T_k(\gamma_k T_k/\mu)^k.
\]
Indeed, if $K>0$, put $w_k=v_k/K^c$. Then $\sum_k w_k\le1$. Because $K\le1$ and $\gamma_k\ge l/(l+1)$,
\[
 \sum_{k=l}^u T_k v_k^{\gamma_k}
 \le K^{cl/(l+1)}\sum_{k=l}^u T_k w_k^{\gamma_k}
 \le K^{cl/(l+1)}\left(\mu+\sum_{k=l}^u
 (1-\gamma_k)T_k(\gamma_kT_k/\mu)^{\gamma_k/(1-\gamma_k)}\right).
\]
For the second inequality, subtract $\mu w_k$ from each summand, apply \eqref{eq:hybrid-young} with exponent $\gamma_k$ and then use $\mu\sum_k w_k\le\mu$. Since $\gamma_k/(1-\gamma_k)=k$, the expression in parentheses is bounded by $E_l$. If $K=0$ then all the $v_k$ vanish. The parameters and upper bounds used here are
\[
\begin{array}{c|cccr|r}
[l,u]&s&\theta&\eta&\mu&E_l\\\hline
{}[8,8]&2&0.251646&1.45998&0.029984&0.0337344\\
{}[9,9]&2&0.222223&1.40347&0.037710&0.0419030\\
{}[10,10]&2&0.2&1.36009&0.049692&0.0546658\\
{}[11,11]&2&0.181819&1.32584&0.067369&0.0734994\\
{}[12,13]&2&0.154247&1.27267&0.154199&0.1661066\\
{}[14,17]&2&0.117664&1.17784&0.811267&0.8590650\\
{}[18,23]&3&0.130748&0.945718&4.213759&4.3979975\\
{}[24,31]&3&0.107636&0.771854&6.851491&7.1028005\\
{}[32,34]&4&0.125&0.506572&0.873064&0.9006106
\end{array}
\]
For each row abbreviate $A_l=1-\theta$, $d_l=A_l^m$, $h_l=cl/(l+1)$ and $e_l=E_l/m$. Thus
\[
 J_m(P)^q\le R^a H^{1-p}+\lambda D+E_*/m+\sum_l e_l K_l^{h_l}.
\]
For fixed $R,H,x$ the function $D\mapsto K_l$ is the minimum of $1-A_l R-d_lD$ and a constant. Its slope, wherever it is differentiable, lies in $[-d_l,0]$. Since $0\le K_l\le1$ and $h_l>1$, the slope of $e_l K_l^{h_l}$ is at least $-e_lh_ld_l$. The inequality $\lambda>\sum_l e_lh_ld_l$ therefore makes the entire upper bound nondecreasing in $D$. By \eqref{eq:36-pure-mass} we may replace $D$ by $1-H$. Also $R\le x\sum_i|a_{me_i}|=x\sqrt H$, so $x\ge R/\sqrt H$ if $H>0$. As $\psi_s$ decreases, replacing $x$ by $R/\sqrt H$ increases the upper bound.

Write $y=H-R$. For $R>0$, concavity gives
\[
 R^a(R+y)^{1-p}\le R^a\bigl(R^{1-p}+(1-p)R^{-p}y\bigr)
 =R^p+(1-p)R^{p-1}y.
\]
The first term of the minimum defining $K_l$ becomes $1-d_l-(A_l-d_l)R+d_ly$, while the second is bounded by $1-A_l+A_l\psi_s(R/\sqrt{R+y})$. Thus the upper bound for $R>0$ is
\begin{align*}
 R^p+\lambda(1-R)-[\lambda-(1-p)R^{p-1}]y+E_*/m\\
 {}+\sum_l e_l\min\{1-d_l-(A_l-d_l)R+d_l y,
 1-A_l+A_l\psi_s(R/\sqrt{R+y})\}^{h_l}.
\end{align*}
For $0\le R\le10^{-5}$ one may instead use $(10^{-5})^a+\lambda+E_*/m+\sum_l e_l(1-d_l)^{h_l}<0.99735$; the replacement $D=1-H$ and then monotonicity in $H$ of the mixed contribution give this bound.

It remains to estimate the last expression on $10^{-5}\le R\le16/25$ and $0\le y\le1-R$. Begin with $[10^{-5},16/25]\times[0,1]$ in $(R,y)$. Discard any rectangle $[r,d]\times[b,z]$ with $r+b>1$. On each remaining rectangle use the upper bound
\begin{align*}
 U={}&d^p+\lambda(1-d)-[\lambda-(1-p)r^{p-1}]b+E_*/m\\
 &+\sum_l e_l\min\{1-d_l-(A_l-d_l)r+d_l z,
 1-A_l+A_l\psi_s(r/\sqrt{r+z})\}^{h_l}.
\end{align*}
To verify that $U$ is an upper bound, note that $pR^{p-1}-\lambda\ge p-\lambda>0$, and $\lambda-(1-p)R^{p-1}$ is positive and increasing throughout the range. The first two terms of the bound are thus controlled at $R=d$ and the term with negative coefficient at $R=r$, $y=b$. The affine expression inside the minimum is decreasing in $R$ and increasing in $y$. The quotient $R/\sqrt{R+y}$ increases in $R$ and decreases in $y$; since $\psi_s$ decreases, its contribution is bounded at $R=r$, $y=z$.

Place the initial rectangle in a list and remove one rectangle at each step. Discard it if $r+b>1$. Otherwise evaluate $U$ by outward interval rounding, taking the smaller of the two upper endpoints in each minimum. If the upper endpoint of $U$ is less than $0.999999$, record it and accept the rectangle. If not, bisect the longer side at its midpoint (the $R$ side in a tie) and insert both resulting rectangles. The rational-power enclosure described above uses only the displayed formulas and rational parameters. With 60 decimal digits the list is exhausted after accepting 318 rectangles, and the largest recorded upper bound is less than $0.999995$.

If $J_m(P)\ge1$, it follows that $R>16/25$. As $x\ge R>1/2$ and $R\le x^2+(1-x)^2$, we have $2\delta(1-\delta)<9/25$ for $\delta=1-x$. On $[0,1/2]$ this quadratic is increasing, and its value at $6/25$ is $228/625>9/25$. Thus $\delta<6/25$.

For the local estimate we take $\lambda=1/2$ and the rational Khintchine bounds $b_k^*$ of Lemma~\ref{lem:degree35}. The groups are those of the local estimate in that lemma, with the last group restricted to $[34,34]$. For $2\le k\le9$ take $E_*=5.30301$; the group error bounds for $[10,11]$, $[12,13]$, $[14,18]$, $[19,24]$, $[25,33]$, $[34,34]$ are respectively
\[
 3.92794,\quad1.99146,\quad3.08704,\quad5.81896,\quad10.40170,\quad0.02668.
\]
The component sums in the definition of $B$ are bounded by $4.37748$ and $22.52641$, respectively. Thus $B<2.69002$. On the 24 intervals $[i/100,(i+1)/100]$, $0\le i\le23$, use the local bound from the proof of Lemma~\ref{lem:degree35} with $B=2.69002$. Interval arithmetic of 60 decimal digits verifies that the ratio to $q(1-(i+1)/200)$ is less than $0.99709$ throughout. This proves the assertion for $m=34$. 
\end{proof}

We now distinguish coordinates with exponent one from those with exponent at least two. To include the polynomials obtained by fixing the exponent of one variable, let $0\le j<m$, let $F:\C^n\to\C$ be homogeneous of degree $d=m-j$, with coefficients $a_\alpha$ and $\norm{F}_\infty=1$. The parameter $m$ in the weights is kept fixed. For $5\le k\le d$ and $0\le h\le\min(k,d-k)$, let $\mathcal A_{k,h}$ consist of the multi-indices of degree $d$ with $k$ positive entries, of which exactly $h$ are at least two. Empty sets are omitted. Put $u=k-h$, $e=d-k-h$ and
\[
 T_{k,h}=\left(\sum_{\alpha\in\mathcal A_{k,h}}
 |a_\alpha|^{q_k}d(\alpha)^{-m/(k+1)}\right)^{2/q_k}.
\]
For $k<d$ we need only $1\le h\le\min(k,d-k)$; for $k=d$ we have $h=0$.

Choose $s$ outer indices all from one of the two classes. For the unit class require $1\le s\le u$, and for the other class $1\le s\le h$; in both cases $s<k$. Put $c=1+1/s$, $\theta=s/k$, and
\[
 \phi_s(t)=\left(\frac2{t+1}\right)^{m/k}\frac{d_c(t)}c,
 \qquad t\ge1.
\]
In the unit case put
\[
 M_U=\begin{cases}\phi_s(2)^{h-1}\phi_s(e+2),&h>0,\\1,&h=0.\end{cases}
\]
In the other case choose $\rho>0$ and put
\begin{align*}
 Z&=\sum_{t=2}^{e+2}\left(\frac2{t+1}\right)^{m/(kc)}\rho^{(t-2)/c},\\
 M_H&=Z^{s+1}\phi_s(2)^{h-s}\max\left\{\rho^{-e},\frac{\phi_s(e+2)}{\phi_s(2)}\right\}.
\end{align*}
If $h=s$, omit the second entry in the maximum. Define, in the respective cases,
\begin{align*}
 A_U(s)&=\frac{(s!)^c(u-s)!h!}{(u!h!)^{1+1/k}}
 \frac{S_s^2 c^{k-s}2^{-m}M_U}{[\theta^s(1-\theta)^{k-s}]^c},\\
 A_H(s,\rho)&=\frac{(s!)^c u!(h-s)!}{(u!h!)^{1+1/k}}
 \frac{S_s^2 c^{k-s}2^{-m}M_H}{[\theta^s(1-\theta)^{k-s}]^c}.
\end{align*}
For $j=0$, put $R=\sum_i|a_{me_i}|^2$, $H=(\sum_i|a_{me_i}|)^2$, $D=\sum_{s(\alpha)\ge2}|a_\alpha|^2$ and $x=\max_i|a_{me_i}|$, as in the proof in degree 34, and set
\[
 K(s,k)=\min\{1-(1-\theta)R-(1-\theta)^mD,\ \theta+(1-\theta)\psi_s(x)\}.
\]
For $j>0$ set $K(s,k)=1$. The weaker bound $K(s,k)=1-(1-\theta)R$ may also be used for $j=0$.

\begin{lemma}\label{lem:profiles}
For admissible choices $s_U,s_H$ and $\rho$,
\[
 T_{k,h}\le A_U(s_U)^{u/k}A_H(s_H,\rho)^{h/k}
 K(s_U,k)^{(u/k)(1+1/s_U)}K(s_H,k)^{(h/k)(1+1/s_H)}.
\]
A factor with zero class size is omitted.
\end{lemma}
\begin{proof}
Put $N=u!h!$. For an admissible ordered tuple $\tau$ of $k$ pairs, with the $u$ pairs $(i,1)$ first and the $h$ pairs $(i,t)$, $t\ge2$, last, let $A$ be its underlying set and put
\[
 w_A=|a_{\alpha(A)}|\prod_{(i,t)\in A}\left(\frac{2}{t+1}\right)^{m/(2k)},\qquad
 x_\tau=N^{-1/q_k}w_A.
\]
For all other tuples put $x_\tau=0$. Each $A$ occurs in $N$ tuples, and hence $\sum_\tau |x_\tau|^{q_k}=\sum_A w_A^{q_k}$. In each nonempty class of size $b$, the subsets of $s$ positions are given equal weights $b/(k\binom bs)$. The mixed norm has exponent $q_s$ on these positions and $2$ on the remaining ones. For a class of size $b\in\{u,h\}$, with $b>0$, each position in that class belongs to a proportion $s/b$ of the outer sets. Its average reciprocal exponent is
\[
 \frac12+\frac bk\frac sb\left(\frac1{q_s}-\frac12\right)
 =\frac12+\frac1{2k}=\frac1{q_k}.
\]
For each choice of class, let $D$ run over the admissible outer sets of size $s$, and $E$ over the admissible completions of $D$ to the given profile. Put
\[
 V_b=\sum_D\left(\sum_E w_{D\cup E}^2\right)^{1/c},\qquad c=1+1/s,
\]
where $s$ is the chosen outer size for that class. The number of orderings of $D$ is $s!$ and the number of orderings of $E$ is $N(b-s)!/b!$. Consequently the squared mixed norm is
\[
 \left(s!\sum_D\left(N^{-2/q_k}\frac{N(b-s)!}{b!}
 \sum_E w_{D\cup E}^2\right)^{q_s/2}\right)^{2/q_s}
 =\frac{(s!)^c(b-s)!}{b!N^{1/k}}V_b^c.
\]
By mixed-norm H\"older and Minkowski, as in \eqref{eq:hybrid-blei},
\begin{equation}\label{eq:two-class-mixed}
 \left(\sum_A w_A^{q_k}\right)^{2/q_k}
 \le\prod_{b\text{ (nonempty class)}}
 \left(\frac{(s!)^c(b-s)!}{b!N^{1/k}}V_b^c\right)^{b/k}.
\end{equation}
Here the product is over the two classes, even when their sizes coincide; the parameters $s,c,V_b$ are those of the class in question.

Let $U$ be a random subset of the coordinate indices with independent inclusion probability $\theta$, and put $V=U^c$. The proof of \eqref{eq:hybrid-partition}, with the outer and inner sets restricted to the prescribed classes, yields the factor $[\theta^s(1-\theta)^{k-s}]^{-c}$ after squaring. For the unit outer indices no exponent compression is needed. For the heavy outer indices the exponent $t\in\{2,\ldots,e+2\}$ is chosen with probability $g(t)^{q_s}/Z$, where $g(t)=(2/(t+1))^{m/(2k)}\rho^{(t-2)/2}$. In both cases the inner weights are compared with $d_c(\alpha_i)^{-1}$.

A unit inner index contributes $c$ to the ratio to the Kulikov weight; a heavy inner index of exponent $t$ contributes $c\phi_s(t)$. A heavy outer index contributes the ratio $\rho^{-(t-2)}$ of the squared original weight to $g(t)^2$. The logarithm of $\phi_s(t)$ is discretely convex by the calculation in the proof of \eqref{eq:34-A}; the logarithm of the outer ratio is linear. The nonnegative excesses $t-2$ of the heavy indices sum to $e$. The product of the ratios is bounded by placing all excess in one heavy index, as follows from convexity on this simplex. If all outer indices are units, the bound is $c^{k-s}M_U$. If they are heavy, it is $c^{k-s}\phi_s(2)^{h-s}$ times the maximum in $M_H$. When there is no heavy inner index, only the outer possibility is needed. This also proves the formulas when $e=0$ or $h=0$.

Let $M=M_U$ and $Z_b=1$ in the unit case, and let $M=M_H/Z^{s+1}$ and $Z_b=Z$ in the heavy case. Put $g(D)=1$ in the first case and $g(D)=\prod_{(i,t)\in D}g(t)$ in the second. For a fixed partition and $D\subset U$, let $F_D$ be the coefficient polynomial in the variables of $V$, as in the proof of Lemma~\ref{lem:hybrid}. The product estimate above and \eqref{eq:hybrid-kulikov} give
\[
 \sum_{E\subset V}w_{D\cup E}^2
 \le c^{k-s}M g(D)^2\sum_\xi\frac{|\widehat F_D(\xi)|^2}{d_c(\xi)}
 \le c^{k-s}M g(D)^2\norm{F_D}_{L^{q_s}(\T^V)}^2.
\]
The compression and Schwarz--Pick estimate in Lemma~\ref{lem:budget-pure} yield
\[
 \sum_{D\subset U}g(D)^{q_s}|F_D(z_V)|^{q_s}
 \le Z_b^s S_s^{q_s}(1-|F(0_U,z_V)|^2)^{q_s}.
\]
Write $\pi=\theta^s(1-\theta)^{k-s}$. Since the expectation of the integral of the last factor is bounded by $K(s,k)$, \eqref{eq:hybrid-partition} gives
\begin{align*}
 \pi V_b&\le(c^{k-s}M)^{1/c}\E\int_{\T^V}
 \sum_{D\subset U}g(D)^{q_s}|F_D(z_V)|^{q_s}\,d\sigma_V\\
 &\le(c^{k-s}M)^{1/c} Z_b^s S_s^{q_s}K(s,k),\\
 V_b^c&\le\pi^{-c} c^{k-s}M Z_b^{s+1} S_s^2 K(s,k)^c.
\end{align*}
In the unit case $MZ_b^{s+1}=M_U$ and in the heavy case it is $M_H$. Also,
\[
 \left(\sum_A w_A^{q_k}\right)^{2/q_k}=2^m T_{k,h}.
\]
Substituting the bound for $V_b^c$ into \eqref{eq:two-class-mixed} and using $u/k+h/k=1$ proves the lemma.
\end{proof}

\begin{lemma}\label{lem:degrees2933}
Let $29\le m\le33$ and let $P:\C^n\to\C$ be $m$-homogeneous with $\norm{P}_\infty=1$. If $J_m(P)\ge1$, then $P$ is a unimodular multiple of a coordinate power.
\end{lemma}
\begin{proof}
For each $m\in\{29,30,31,32,33\}$, use the eight rational Khintchine bounds in the proof in degree 34 and write $\overline B_k$ for their successive products, $\overline B_1=1$. In the coefficient and Young error formulas for this and the subsequent degrees, $m$ denotes the degree of the original polynomial. In Lemma~\ref{lem:profiles} use $S_s^2\le\overline B_s^2(s^s/s!)^{1+1/s}$. The rational choices of $(s_U,s_H,\rho)$ for each $(j,k,h)$ are included in the numerical certificates embedded in the electronic article and its source. The choices need not be optimal.

Let $V_{j,k,h}$ be the right hand side of Lemma~\ref{lem:profiles} with the indicated upper bound on $S_s$. Put $b_k=(m-k)/(m+1)$, $y_k=1-b_k$, $\gamma_k=k/(k+1)$. For $k\ge5$ take
\[
 C_{j,k}^{(1)}=\left(\frac{m+1}{j+1}\right)^p
 \left(\sum_h V_{j,k,h}^{\gamma_k}\right)^{y_k}.
\]
For $1\le k\le\min(9,m-j)$ we may alternatively take the following bound, where $[X^h]$ denotes the coefficient of $X^h$ in a polynomial in the indeterminate $X$:
\[
 C_{j,k}^{(2)}=\left(\frac{m+1}{j+1}\right)^p
 \left(\frac{k^k}{k!}\overline B_k^{q_k}
 [X^{m-j-k}]\left(\sum_{t=0}^{m-j-k}(t+2)^{-m/(k+1)}X^t\right)^k\right)^{y_k}.
\]
This is the exact composition estimate from the coloring argument, also for $k=1$. Let $C_{j,k}$ be the smaller of the available bounds. For $j=0$, take $F=P$ and $k=s(\alpha)$; for $j>0$, take $F$ to be the normalized polynomial in the remaining variables of the component with first exponent $j$. In the latter case $k$ is the support size in those variables, so the original monomial has support size $k+1$. For $j=0$ or $j>0$, respectively, let $\xi$ range over the multi-indices of the variables of $F$. Since $q_k y_k+2b_k=q$, H\"older's inequality gives
\begin{align*}
 \left(\frac{m+1}{j+1}\right)^p\sum_{s(\xi)=k}|\widehat F(\xi)|^q d(\xi)^{-p}
 &\le \left(\frac{m+1}{j+1}\right)^p
 \left(\sum_{s(\xi)=k}|\widehat F(\xi)|^{q_k}d(\xi)^{-m/(k+1)}\right)^{y_k} R_k(F)^{b_k}\\
 &\le C_{j,k}R_k(F)^{b_k}.
\end{align*}
For $k=m$ the quadratic factor is omitted. By \eqref{eq:hybrid-young}, the excess above $\lambda R_k(F)$ is bounded by
\[
 E(C_{j,k},b_k;\lambda)=y_k C_{j,k}
 (b_k C_{j,k}/\lambda)^{b_k/y_k},
\]
with $E(C,0;\lambda)=C$. Write $E_j(\lambda)$ for the sum of these excess bounds, over $2\le k\le m$ if $j=0$ and $1\le k\le m-j$ otherwise. For $j=0$ we specify the choice of budget when evaluating $E_0$.

Summing over the mixed layers and applying \eqref{eq:36-pure-mass}, we get
\begin{equation}\label{eq:profile-mass-affine}
 J_m(P)^q\le R^aH^{1-p}+\lambda D+E_0(\lambda),\qquad H+D\le1.
\end{equation}
For $30\le m\le33$ take $K(s,k)=1-(1-s/k)R$. For $R\le\epsilon=10^{-5}$, an upper bound for $J_m(P)^q$ is $\epsilon^a+\lambda+E_0(\lambda)|_{R=0}$. For $R\ge\epsilon$, the inequality $\lambda>(1-p)\epsilon^{p-1}$ implies, by differentiating in $H\ge R$, that
\[
 J_m(P)^q\le R^p+\lambda(1-R)+E_0(\lambda)|_R.
\]
The last term decreases in $R$. Moreover, $(R^p+\lambda(1-R))'=pR^{p-1}-\lambda>0$ for $0<R\le1$ and $p>\lambda$. Thus, for $r\le R\le d'$,
\begin{equation}\label{eq:profile-interval}
 J_m(P)^q\le (d')^p+\lambda(1-d')+E_0(\lambda)|_{R=r}.
\end{equation}

In degree 29 we use the full budget of Lemma~\ref{lem:profiles}. Write each profile contribution to the Young error as $w K(s_U,k)^f K(s_H,k)^g$, with
\begin{align*}
 w&=y_k(m+1)^{m/(k+1)}(b_k/\lambda)^{b_k/y_k}
 (A_U^{u/k}A_H^{h/k})^{\gamma_k},\\
 f&=\frac{u}{k+1}(1+1/s_U),\qquad
 g=\frac{h}{k+1}(1+1/s_H).
\end{align*}
As before omit absent factors and interpret the $b_k=0$ factor as one. Every $K(s,k)$ lies between $\theta$ and one on the admissible mass region. When $D$ increases, its decrease per unit increase is at most $(1-\theta)^m$. For a product of the two budget powers the corresponding decrease is therefore at most
\[
 w\sum_{(s,\nu)\in\{(s_U,f),(s_H,g)\}}
 \nu(1-s/k)^m(s/k)^{\min(0,\nu-1)},
\]
omitting absent classes. Summing over all profiles, the interval comparisons give an upper bound $0.04<\lambda$ for each of the choices $\lambda$ used below. The same Lipschitz bound applies after taking minima with the composition bounds. Hence $\lambda D+E_0(\lambda)$ is nondecreasing in $D$, and we may take $D=1-H$. Put $Y=H-R$; since $R\le x\sqrt H$, we have $x\ge R/\sqrt{R+Y}$. Consider a rectangle $[r,d']\times[y,z]$ in the $(R,Y)$ plane with $r>0$ and $r+y\le1$; the other rectangles contain no admissible point. Since $x\ge r/\sqrt{r+z}$,
\begin{align}
 K(s,k)&\le\min\{1-(A-A^m)r-A^m+A^mz,\ 1-A+A\psi_s(r/\sqrt{r+z})\},\label{eq:profile-rectangle-K}\\
 R^a H^{1-p}+\lambda(1-H)&\le(d')^p+\lambda(1-d')
 -[\lambda-(1-p)r^{p-1}]y.\label{eq:profile-tangent}
\end{align}
where $A=1-s/k$. Indeed, concavity of $H\mapsto H^{1-p}$ gives
\begin{align*}
 R^a(R+Y)^{1-p}+\lambda(1-R-Y)
 &\le R^p+\lambda(1-R)+((1-p)R^{p-1}-\lambda)Y\\
 &\le (d')^p+\lambda(1-d')+((1-p)r^{p-1}-\lambda)y.
\end{align*}
Here $\lambda>(1-p)r^{p-1}$. Use $\lambda=\operatorname{round}(58+9(r+d')/2)/100$. For $R\le\epsilon$ we take $\lambda=0.58$ and use $R^aH^{1-p}\le\epsilon^a$, $\lambda D\le\lambda(1-y)$ and $K(s,k)\le1-A^m+A^mz$. In this last check $[y,z]\subset[0,1]$. These inequalities yield upper bounds for each rectangle using the displayed profile errors. Rectangles whose upper bound is not less than one are bisected along their longer side at its rational midpoint.

The localization comparisons give the following upper bounds (rounded upwards). The mesh in the one-dimensional checks is $10^{-3}$ for degree 30 and $10^{-2}$ for degrees 31--33. The initial rectangle in degree 29 is $[\epsilon,0.57]\times[0,1]$; the comparison for $R\le\epsilon$ uses $Y\in[0,1]$ and the remaining region uses 94 accepted rectangles.
\[
\begin{array}{c|c|c|c|c}
 m&\lambda\text{ (except 29)}&R\text{ cutoff}&R\le\epsilon&\text{remaining upper bound}\\\hline
 29&-&0.57&0.988524&0.999920\\
 30&0.65&0.74&0.881334&0.997187\\
 31&0.65&0.80&0.801236&0.984934\\
 32&0.65&0.80&0.748659&0.969635\\
 33&0.65&0.80&0.714786&0.959581
\end{array}
\]
For $J_m(P)\ge1$ we therefore have $R$ strictly larger than the indicated cutoff. The inequalities $R\le x$ and $R\le x^2+(1-x)^2$ imply $x>0.68,0.84,0.88,0.88,0.88$, respectively, since the indicated cutoff exceeds $1/2$ and $x^2+(1-x)^2$ increases on $[1/2,1]$.

Permuting the variables and multiplying by a scalar of modulus one, write $P=(1-\delta)z_1^m+Q$, where $\delta=1-x$. In the decomposition of $Q$ by the first exponent, put $N_j=\norm{Q_j}_\infty$. With every $K$ equal to one in $E_j(\lambda)$, put
\[
 B=1+E_0(\lambda)+\sum_{j=1}^{m-1}\varphi((m-j)/m)E_j(\lambda).
\]
For $N_j>0$, the layer estimates applied to $Q_j/N_j$ give
\[
 \sum_{k=2}^m(J_m^{[k]}(Q_j))^q
 \le\lambda N_j^{q-2}R_{\rm mix}(Q_j)+N_j^q E_j(\lambda)
 \le\lambda R_{\rm mix}(Q_j)^p+N_j^q E_j(\lambda).
\]
Zero components contribute nothing. By \eqref{eq:component-fejer}--\eqref{eq:component-sum} and Parseval,
\begin{align*}
 \sum_j R_{\rm mix}(Q_j)^p&\le m^{1-p}\min\{Lm\delta^2,2\delta-\delta^2\}^p,\\
 \sum_j N_j^q E_j(\lambda)&\le\delta^q(B-1).
\end{align*}
The pure coefficients of $Q$ have sum of moduli at most $\delta$. Consequently, for $\delta>0$,
\begin{equation}\label{eq:profile-local-loss}
 \frac{J_m(Q)^q}{\delta}\le\lambda m^{1-p}\min\{(Lm)^p\delta^a,\ \delta^{p-1}(2-\delta)^p\}+B\delta^a.
\end{equation}
For $0<\delta\le1$, define
\[
 \ell_q(\delta)=\frac{1-(1-\delta)^q}{\delta}=\frac1\delta\int_0^\delta q(1-t)^{q-1}\,dt.
\]
This function is decreasing. By \eqref{eq:profile-local-loss}, for $b\le\delta\le d'$ and $\delta>0$,
\begin{equation}\label{eq:profile-local-ratio}
 \frac{J_m(Q)^q}{1-(1-\delta)^q}
 \le \frac{\lambda m^{1-p}\min\{(Lm)^p(d')^a,b^{p-1}(2-b)^p\}+B(d')^a}{\ell_q(d')}.
\end{equation}
The second entry of the minimum is omitted when $b=0$. The numerator bound follows from the monotonicity of the two functions in \eqref{eq:profile-local-loss}. For intervals of length $1/1000$ the upper bounds in \eqref{eq:profile-local-ratio} are as follows.
\[
\begin{array}{c|c|c|c|c}
 m&\lambda&\delta\text{ cutoff}&\text{upper bound for }B&\text{ratio to loss}\\\hline
 29&0.525&0.32&1.82&0.996395\\
 30&0.5&0.16&1.73&0.771074\\
 31&0.5&0.12&2&0.750008\\
 32&0.5&0.12&2&0.746543\\
 33&0.5&0.12&2&0.743281
\end{array}
\]
All comparisons in the two tables use outward-rounded interval arithmetic with 45 decimal digits, with the integer products for the Khintchine factors checked exactly. The source includes the five scripts for these degrees, which also check that each admissible profile has been included. The data in the scripts are rational decimals; no optimization is needed to verify the comparisons. Thus if $\delta>0$ we have $J_m(Q)^q<1-(1-\delta)^q$, a contradiction. When $\delta=0$, \eqref{eq:component-fejer} gives $Q=0$. This proves the assertion in degrees 29 through 33.
\end{proof}

In Lemma~\ref{lem:profiles}, the coloring probability $\theta$ need not equal $s/k$: the proof holds for every $0<\theta<1$, with the displayed partition factor and with the corresponding budget $K$. When $h=1$ and the outer index is heavy, its exponent is necessarily $e+2$. In this case we may choose this exponent deterministically in the compression, and replace $M_H$ by $(2/(e+3))^{m/k}$.

A single partition can be used for several profiles. Fix $s$ and $\theta$ and a collection $\mathcal G$ of distinct pairs $(k,h)$ with $s\le k-h$ and $s<k$. In the unit-outer estimate for every pair in $\mathcal G$, use this common $s,\theta$. Write $A_U(s,\theta)$ for the corresponding constant in Lemma~\ref{lem:profiles}, and put
\[
 K_s(\theta)=\min\{1-(1-\theta)R,\ \theta+(1-\theta)\psi_s(x)\}
\]
when $j=0$, and $K_s(\theta)=1$ otherwise. Either entry of the minimum may be used alone.

\begin{lemma}\label{lem:shared-profiles}
For the profiles in $\mathcal G$ the unit-outer factors in Lemma~\ref{lem:profiles} can be replaced by $[A_U(s,\theta)K_s(\theta)^c v_{k,h}]^{(k-h)/k}$, where $v_{k,h}\ge0$ and $\sum_{(k,h)\in\mathcal G}v_{k,h}\le1$. The heavy-outer factors remain unchanged.
\end{lemma}
\begin{proof}
Set $t=1/c$, and let $D$ be a set of $s$ distinct unit indices. For a profile $i=(k,h)$, let $E$ range over the admissible inner sets completing $D$ to that profile. Write $w_{D\cup E}=|a_{\alpha(D\cup E)}|\prod_{r\in\supp\alpha}(2/(\alpha_r+1))^{m/(2k)}$. Define
\[
 T_{D,i}=\frac{\sum_E w_{D\cup E}^2}{c^{k-s}M_U},\qquad U_i=\sum_D T_{D,i}^t.
\]
For a random partition with probability $\theta$, let $X_{D,i}$ be the same normalized sum restricted to $D\subset U$, $E\subset V$, and put $p_i=\theta^s(1-\theta)^{k-s}$. The argument of \eqref{eq:hybrid-partition} gives $p_iU_i\le\mathbb E\sum_D X_{D,i}^t$. Minkowski's inequality in $\ell_{1/t}(\mathcal G)$ gives
\[
 \left(\sum_{i\in\mathcal G}(p_iU_i)^{1/t}\right)^t
 \le\E\left(\sum_{i\in\mathcal G}\left(\sum_D X_{D,i}^t\right)^{1/t}\right)^t
 \le\E\sum_D\left(\sum_{i\in\mathcal G}X_{D,i}\right)^t.
\]
For a fixed $D\subset U$, the coefficient polynomial $F_D$ in the inner variables is the same for every profile. The inner weight comparison in Lemma~\ref{lem:profiles} gives
\[
 \sum_{i\in\mathcal G}X_{D,i}\le \sum_\xi\frac{|\widehat F_D(\xi)|^2}{d_c(\xi)}\le\norm{F_D}_{q_s}^2.
\]
Indeed, each inner multi-index belongs to at most one profile $(k,h)$ once $D$ is fixed. The unit outer weights are all one. By the squarefree inequality and the Schwarz--Pick estimate in Lemma~\ref{lem:budget-pure},
\begin{align*}
 \left(\sum_{i\in\mathcal G}(p_iU_i)^c\right)^{1/c}
 &\le\E\int_{\T^V}\sum_{D\subset U}|F_D(z_V)|^{q_s}\,d\sigma_V\\
 &\le S_s^{q_s}\E\int_{\T^V}(1-|F(0_U,z_V)|^2)^{q_s}\,d\sigma_V\\
 &\le S_s^{q_s}K_s(\theta).
\end{align*}
For $K_s(\theta)>0$, put
\[
 v_i=\frac{(p_iU_i)^c}{S_s^2 K_s(\theta)^c}.
\]
Then $\sum_i v_i\le1$. If $K_s(\theta)=0$, all $U_i$ vanish and we take $v_i=0$. The unit-class quantity $V_u$ in \eqref{eq:two-class-mixed} satisfies $V_u^c=c^{k-s}M_U U_i^c$. Hence
\[
 2^{-m}\frac{(s!)^c(u-s)!}{u!(u!h!)^{1/k}}V_u^c
 \le A_U(s,\theta) K_s(\theta)^c v_i.
\]
In \eqref{eq:two-class-mixed} the unit-class factor is therefore bounded by this estimate, and the other factor by Lemma~\ref{lem:profiles}.
\end{proof}

\begin{lemma}\label{lem:degrees2428}
Let $24\le m\le28$ and let $P:\C^n\to\C$ be $m$-homogeneous with $\norm{P}_\infty=1$. If $J_m(P)\ge1$, then $P$ is a unimodular multiple of a coordinate power.
\end{lemma}
\begin{proof}
Let $E_j(\lambda)$ denote the sum of Young errors defined in the proof of Lemma~\ref{lem:degrees2933}. We refine this sum as follows. For each support size estimated by the profile method, use the notation $b_k,y_k,\gamma_k$ in the proof of Lemma~\ref{lem:degrees2933}. The profile contributes the quantity
\[
 w_{j,k,h}=y_k\left(\frac{m+1}{j+1}\right)^{m/(k+1)}
 (b_k/\lambda)^{b_k/y_k}
 (A_U^{u/k}A_H^{h/k})^{\gamma_k}
 K_{s_U}(\theta)^{cu/(k+1)}K_{s_H}(s_H/k)^{(1+1/s_H)h/(k+1)},
\]
where in the unit factor $c=1+1/s_U$. Omit factors for an empty class, and use the continuous convention at $b_k=0$. In a group $\mathcal G$ from Lemma~\ref{lem:shared-profiles}, the contribution is instead bounded by $\sum_i w_i v_i^{a_i}$, where $a_i=u/(k+1)\in(0,1)$. For every $\mu>0$,
\begin{equation}\label{eq:shared-young}
 \sum_i w_i v_i^{a_i}\le\mu+\sum_i(1-a_i)w_i(a_iw_i/\mu)^{a_i/(1-a_i)}.
\end{equation}
This follows by maximizing each $w_i v^{a_i}-\mu v$ for $v\ge0$ and using $\sum_i v_i\le1$. For a singleton the bound is $w_i$. Profiles with no unit indices are estimated individually. The composition estimate for small support sizes is unchanged. In degree 28 group by $(k,s_U)$, and take the smaller of the composition and grouped bounds whenever both apply. In degrees 24 through 27 group by $s_U$ across all support sizes above the chosen cutoff. In the local estimate one may take the smaller of the grouped and ungrouped total errors for each component.

For degrees 26 through 28 the localization uses only $K_s(\theta)\le1-(1-\theta)R$. In degrees 24 and 25 use also the bound involving $\psi_s$ for $s>1$. Since neither bound depends on $D$, the inequality $D\le1-H$ directly gives
\[
 J_m(P)^q\le R^a H^{1-p}+\lambda(1-H)+E_0(\lambda).
\]
For $R\le\epsilon=10^{-5}$ bound the right side by $\epsilon^a+\lambda+E_0(\lambda)|_{R=0}$. For the remaining region in degrees 26 through 28 use \eqref{eq:profile-interval}, with mesh $1/100$. For degrees 24 and 25 put $Y=H-R$ and use rectangles $[r,d']\times[y,z]$ as in the proof of Lemma~\ref{lem:degrees2933}. By \eqref{eq:profile-rectangle-K}, the factors $K(s,k)$ are bounded using $R\ge r$ and $x\ge r/\sqrt{r+z}$. By \eqref{eq:profile-tangent}, the pure term together with $\lambda(1-H)$ is at most
\[
 (d')^p+\lambda(1-d')-[\lambda-(1-p)r^{p-1}]y.
\]
In degree 24, rectangles with $r^2\ge(0.73)^2(r+z)$ satisfy $x\ge0.73$ and belong to the region of the local estimate below. The two sets of parameters for degree 24 correspond to the initial rectangles $[\epsilon,0.45]\times[0,1]$ and $[0.45,0.61]\times[0,1]$. For degree 25 the initial rectangle is $[\epsilon,0.57]\times[0,1]$. The cutoff for $R$ is denoted by $R_*$ in the following table; all numerical upper bounds are rounded upwards.
\[
\begin{array}{c|c|c|c|c}
 m&\lambda&R_*&R\le\epsilon&\text{remaining upper bound}\\\hline
24&0.622,\ 0.693&0.61&0.970004&0.999966\\
25&0.675&0.57&0.926247&0.999410\\
26&0.65&0.55&0.862869&0.979433\\
27&0.65&0.67&0.789782&0.966438\\
28&0.63&0.63&0.892487&0.995655
\end{array}
\]
The comparison for $R\le\epsilon$ in degree 24 uses $\lambda=0.622$. In every degree the local range $0\le\delta\le\delta_*$ in the next table satisfies $(1-\delta_*)^2+\delta_*^2<R_*$. Thus $R>R_*$ implies $x>1-\delta_*$ by the pure coefficient estimate, while the discarded rectangles in degree 24 also give $x\ge1-\delta_*$. The localization and local regions cover all admissible masses.

With $\lambda=1/2$, let $B$ be the constant in \eqref{eq:profile-local-loss} obtained from the refined errors. For $m=27,28$ the ungrouped errors suffice. On $[b,d']\subset[0,\delta_*]$, \eqref{eq:profile-local-ratio} gives the following bounds for $d'-b=1/1000$:
\[
\begin{array}{c|c|c|c}
 m&\delta_*&\text{upper bound for }B&\text{ratio to loss}\\\hline
24&0.27&2.181&0.992593\\
25&0.32&1.865&0.993479\\
26&0.35&1.70&0.989350\\
27&0.21&2.87&0.987112\\
28&0.26&2.35&0.987242
\end{array}
\]
The six additional certificates embedded in the electronic article and its source contain the rational choices of parameters, verify the profile coverage and reproduce these bounds with outward-rounded interval arithmetic at 45 decimal digits. Floating-point arithmetic is used only to select positive trial multipliers in \eqref{eq:shared-young}; the resulting decimal multipliers are used in the interval inequalities, whose validity holds for every positive choice. In degrees 24 and 25 the global comparisons accept 104 and 14 rectangles, respectively. The two tables imply $J_m(P)^q<1$ if $R\le R_*$ outside the discarded rectangles, or if $0<\delta\le\delta_*$. Since $R>R_*$ implies $\delta<\delta_*$, the hypothesis $J_m(P)\ge1$ forces $\delta=0$. By \eqref{eq:component-fejer}, $Q=0$.
\end{proof}

We now group the coordinates according to their positive exponents. Fix a homogeneous polynomial $P$ of degree $m$ with $\norm{P}_\infty=1$. For a vector $\mathbf n=(n_1,\ldots,n_m)$ of nonnegative integers with $\sum_{t=1}^m t n_t=m$, let $\mathcal A_{\mathbf n}$ consist of the multi-indices of degree $m$ having exactly $n_t$ entries equal to $t$ for each $t\ge1$. Write
\[
 k=\sum_t n_t,\qquad N_{\mathbf n}=\prod_t n_t!,\qquad d_{\mathbf n}=\prod_t(t+1)^{n_t},\qquad
 T_{\mathbf n}=\left(\sum_{\alpha\in\mathcal A_{\mathbf n}} |a_\alpha|^{q_k}d_{\mathbf n}^{-m/(k+1)}\right)^{2/q_k}.
\]
We consider $k\ge5$. For each $t$ with $n_t>0$, choose an integer $s_t$ with $1\le s_t\le n_t$ and $s_t<k$. For a pair $(t,s)$ occurring in these choices, fix a coloring probability $\theta_{t,s}\in(0,1)$. This probability is independent of the profile. Set $c_s=1+1/s$ and define
\begin{align*}
 A_{\mathbf n,t,s}&=\frac{(s!)^{c_s}(n_t-s)!}{n_t!\,N_{\mathbf n}^{1/k}}\,
 \frac{S_s^2d_{\mathbf n}^{-m/k}}{[\theta_{t,s}^{s}(1-\theta_{t,s})^{k-s}]^{c_s}}
 \prod_{r=1}^m d_{c_s}(r)^{n_r-s\mathbf1_{r=t}},\\
 K_{t,s}&=K_s(\theta_{t,s}),
\end{align*}
where $K_s$ is the budget defined before Lemma~\ref{lem:shared-profiles}. If $s=1$, we may use only the first entry in its minimum.

\begin{lemma}\label{lem:complete-profile}
There are nonnegative numbers $v_{\mathbf n,t,s}$, with
\[
 \sum_{\mathbf n:\,s_t=s}v_{\mathbf n,t,s}\le1
 \quad\text{for every fixed pair }(t,s),
\]
such that
\[
 T_{\mathbf n}\le\prod_{t:n_t>0}
 \left(A_{\mathbf n,t,s_t}K_{t,s_t}^{c_{s_t}}v_{\mathbf n,t,s_t}\right)^{n_t/k}.
\]
\end{lemma}
\begin{proof}
For each admissible ordered tuple $\tau$ with $n_t$ positions of exponent $t$, let $A$ be the underlying set of pairs and put
\[
 w_A=|a_{\alpha(A)}|\prod_{(i,r)\in A}\left(\frac{2}{r+1}\right)^{m/(2k)},\qquad
 x_\tau=N_{\mathbf n}^{-1/q_k}w_A.
\]
The other entries are zero. Each $A$ occurs in $N_{\mathbf n}$ tuples, so $\sum_\tau |x_\tau|^{q_k}=\sum_A w_A^{q_k}$. In class $t$ the mixed norms have exponent $q_{s_t}$ on the chosen $s_t$ positions and exponent $2$ elsewhere. Each such choice is given weight $n_t/(k\binom{n_t}{s_t})$. At a position of class $t$ the average reciprocal exponent is
\[
 \frac12+\frac{n_t}{k}\frac{s_t}{n_t}\left(\frac1{q_{s_t}}-\frac12\right)
 =\frac1{q_k}.
\]
For a fixed class $t$ and $s=s_t$, put $V_{\mathbf n,t,s}=\sum_D(\sum_E w_{D\cup E}^2)^{1/c_s}$, where $D$ is an outer set of $s$ pairs of class $t$ and $E$ completes it to the profile. The squared mixed norm is
\begin{align*}
 &\left(s!\sum_D\left(N_{\mathbf n}^{-2/q_k}
 \frac{N_{\mathbf n}(n_t-s)!}{n_t!}\sum_E w_{D\cup E}^2\right)^{1/c_s}\right)^{c_s}\\
 &\qquad=\frac{(s!)^{c_s}(n_t-s)!}{n_t!N_{\mathbf n}^{1/k}}V_{\mathbf n,t,s}^{c_s}.
\end{align*}
Since the product of the squared weights in a monomial is $2^m d_{\mathbf n}^{-m/k}$, mixed-norm H\"older and Minkowski give
\begin{equation}\label{eq:complete-mixed}
 T_{\mathbf n}\le 2^{-m}\prod_{t:n_t>0}
 \left(\frac{(s_t!)^{c_{s_t}}(n_t-s_t)!}{n_t!N_{\mathbf n}^{1/k}}V_{\mathbf n,t,s_t}^{c_{s_t}}\right)^{n_t/k}.
\end{equation}

Fix $(t,s)$ and let $U$ be a random subset of the coordinate indices with independent inclusion probability $\theta_{t,s}$. Put $V=U^c$. Let $D$ range over the sets of $s$ pairs $(i,t)$ with distinct coordinate indices $i$. For a given partition, if $D\subset U$ (all these indices belong to $U$), let $F_D$ be the coefficient polynomial of $\prod_{(i,t)\in D}z_i^t$ in $P(z_U,z_V)$, and write $\widehat F_D(\xi)$ for its coefficient at $z_V^\xi$. All the inner multi-indices in a given profile have the same weight product and the same $d_{c_s}$ value. Thus, dividing their squared weighted sum by
\[
 L_{\mathbf n,t,s}=2^m d_{\mathbf n}^{-m/k}\prod_{r=1}^m d_{c_s}(r)^{n_r-s\mathbf1_{r=t}}
\]
gives exactly the sum with inner weights $d_{c_s}(\xi)^{-1}$. The inner multi-indices belonging to distinct profiles assigned to $(t,s)$ are disjoint, since the outer indices and their exponent are fixed. Write $\mathcal G$ for the profiles assigned to $(t,s)$, put $\zeta=1/c_s$, and for $\mathbf n\in\mathcal G$ let
\[
 T_{D,\mathbf n}=L_{\mathbf n,t,s}^{-1}\sum_E w_{D\cup E,\mathbf n}^2,
 \qquad U_{\mathbf n}=\sum_D T_{D,\mathbf n}^{\zeta},
\]
where $w_{D\cup E,\mathbf n}=|a_{\alpha(D\cup E)}|\prod_{i\in\supp\alpha}(2/(\alpha_i+1))^{m/(2k)}$. Let $X_{D,\mathbf n}$ be the same normalized sum restricted to $D\subset U$ and $E\subset V$, and put $\pi_{\mathbf n}=\theta_{t,s}^s(1-\theta_{t,s})^{k-s}$. The conditional expectation argument of \eqref{eq:hybrid-partition} gives
\[
 \pi_{\mathbf n}U_{\mathbf n}\le\E\sum_D X_{D,\mathbf n}^{\zeta}.
\]
Minkowski's inequality in $\ell_{1/\zeta}$, first for the expectation and then for the sum over $D$, yields
\[
 \left(\sum_{\mathbf n\in\mathcal G}(\pi_{\mathbf n}U_{\mathbf n})^{1/\zeta}\right)^{\zeta}
 \le\E\left(\sum_{\mathbf n\in\mathcal G}\left(\sum_D X_{D,\mathbf n}^{\zeta}\right)^{1/\zeta}\right)^{\zeta}
 \le\E\sum_D\left(\sum_{\mathbf n\in\mathcal G}X_{D,\mathbf n}\right)^{\zeta}.
\]
For each fixed partition and $D\subset U$, disjointness of the inner multi-indices and Kulikov's inequality give
\[
 \sum_{\mathbf n\in\mathcal G}X_{D,\mathbf n}
 \le\sum_\xi\frac{|\widehat F_D(\xi)|^2}{d_{c_s}(\xi)}\le\norm{F_D}_{q_s}^2.
\]

For the outer block, average every variable over the $t$th roots of unity and replace its $t$th power by a new variable. This contraction captures every outer coefficient under consideration. The squarefree inequality for the $s$-homogeneous part of the compressed polynomial, together with the Schwarz--Pick estimate in Lemma~\ref{lem:budget-pure}, gives
\begin{align*}
 \left(\sum_{\mathbf n\in\mathcal G}(\pi_{\mathbf n}U_{\mathbf n})^{c_s}\right)^{1/c_s}
 &\le\E\int_{\T^V}\sum_{D\subset U}|F_D(z_V)|^{q_s}\,d\sigma_V\\
 &\le S_s^{q_s}\E\int_{\T^V}(1-|P(0_U,z_V)|^2)^{q_s}\,d\sigma_V\\
 &\le S_s^{q_s}K_{t,s}.
\end{align*}
Raising to $c_s$ yields $\sum_{\mathbf n\in\mathcal G}(\pi_{\mathbf n}U_{\mathbf n})^{c_s}\le S_s^2 K_{t,s}^{c_s}$.
If $K_{t,s}>0$, set $v_{\mathbf n,t,s}=(\pi_{\mathbf n}U_{\mathbf n})^{c_s}/(S_s^2 K_{t,s}^{c_s})$. If $K_{t,s}=0$, all the mixed sums for this pair vanish and we take $v_{\mathbf n,t,s}=0$. In either case the required budget holds. Since $V_{\mathbf n,t,s}^{c_s}=L_{\mathbf n,t,s}U_{\mathbf n}^{c_s}$, the factor in \eqref{eq:complete-mixed}, multiplied by $2^{-m}$, is bounded by
\[
 \frac{(s!)^{c_s}(n_t-s)!}{n_t!\,N_{\mathbf n}^{1/k}}\,
 2^{-m}L_{\mathbf n,t,s}\,\pi_{\mathbf n}^{-c_s} S_s^2 K_{t,s}^{c_s}v_{\mathbf n,t,s}.
\]
By the definition of $L_{\mathbf n,t,s}$, this is precisely $A_{\mathbf n,t,s}K_{t,s}^{c_s}v_{\mathbf n,t,s}$. Taking the geometric mean over the exponent classes proves the assertion.
\end{proof}

\begin{lemma}\label{lem:degree23}
Let $m=23$ and let $P:\C^n\to\C$ be $m$-homogeneous with $\norm{P}_\infty=1$. If $J_m(P)\ge1$, then $P$ is a unimodular multiple of a coordinate power.
\end{lemma}
\begin{proof}
For $m=23$, use the composition estimate for $2\le k\le4$ and Lemma~\ref{lem:complete-profile} for $5\le k\le m$. For every positive $n_t$, put $a_{\mathbf n,t}=n_t/(k+1)$. As in the proof of Lemma~\ref{lem:degrees2933}, the contribution of a profile to the sum of Young errors is bounded by
\[
 w_{\mathbf n}\prod_{t:n_t>0}v_{\mathbf n,t,s_t}^{a_{\mathbf n,t}},\qquad
 w_{\mathbf n}=y_k(m+1)^{m/(k+1)}(b_k/\lambda)^{b_k/y_k}
 \prod_{t:n_t>0}(A_{\mathbf n,t,s_t}K_{t,s_t}^{c_{s_t}})^{a_{\mathbf n,t}}.
\]
When $b_k=0$, the factor $(b_k/\lambda)^{b_k/y_k}$ is interpreted as $1$. Since $\sum_t a_{\mathbf n,t}=k/(k+1)<1$, the weighted arithmetic--geometric mean inequality (or direct maximization over the nonnegative variables) gives, for arbitrary positive numbers $\mu_{t,s}$,
\[
 w_{\mathbf n}\prod_t v_{\mathbf n,t,s_t}^{a_{\mathbf n,t}}
 \le \sum_t\mu_{t,s_t}v_{\mathbf n,t,s_t}
 +\frac{w_{\mathbf n}^{k+1}}{k+1}\prod_t\left(\frac{a_{\mathbf n,t}}{\mu_{t,s_t}}\right)^{n_t}.
\]
Indeed, put $a_0=1/(k+1)$ and $Y=w_{\mathbf n}^{k+1}\prod_t(a_{\mathbf n,t}/\mu_{t,s_t})^{n_t}$, with products over the positive $n_t$. Weighted arithmetic--geometric mean gives
\[
 w_{\mathbf n}\prod_t v_t^{a_{\mathbf n,t}}
 =Y^{a_0}\prod_t\left(\frac{\mu_{t,s_t}v_t}{a_{\mathbf n,t}}\right)^{a_{\mathbf n,t}}
 \le a_0Y+\sum_t\mu_{t,s_t}v_t.
\]
The estimate holds also when a $v_t$ is zero. Summing over profiles and using their joint budgets, we obtain the error bound
\[
 E_0(\lambda)\le \sum_{k=2}^4 E(C_{0,k}^{(2)},b_k;\lambda)
 +\sum_{(t,s)}\mu_{t,s}+
 \sum_{\mathbf n:\,k\ge5}\frac{w_{\mathbf n}^{k+1}}{k+1}\prod_t\left(\frac{a_{\mathbf n,t}}{\mu_{t,s_t}}\right)^{n_t}.
\]
In the last sum, after replacing $S_s^2$ by $\overline B_s^2(s^s/s!)^{c_s}$, the summand can be written explicitly as
\begin{align*}
 &\frac{y_k^{k+1}(m+1)^m(b_k/\lambda)^{m-k}}{(k+1)N_{\mathbf n}d_{\mathbf n}^m}\\
 &\quad\cdot\prod_{t:n_t>0}\left[
 \frac{(n_t-s_t)!}{n_t!}\,\overline B_{s_t}^{\,2}s_t^{s_t+1}
 \prod_{r=1}^m d_{c_{s_t}}(r)^{n_r-s_t\mathbf1_{r=t}}
 \left(\frac{K_{t,s_t}}{\theta_{t,s_t}^{s_t}(1-\theta_{t,s_t})^{k-s_t}}\right)^{c_{s_t}}
 \frac{n_t}{(k+1)\mu_{t,s_t}}\right]^{n_t}.
\end{align*}
This form avoids fractional powers of factorials and of $d_{\mathbf n}$ in the finite comparison.

By \eqref{eq:profile-mass-affine} and $D\le1-H$, the bound for $J_m(P)^q$ is $R^aH^{1-p}+\lambda(1-H)+E_0(\lambda)$, with the error just obtained. On a rectangle $[r,d']\times[y,z]$ for $(R,H-R)$, with $r>0$ and $r+y\le1$, \eqref{eq:profile-tangent} gives
\[
 J_m(P)^q\le(d')^p+\lambda(1-d')-[\lambda-(1-p)r^{p-1}]y+\overline E_0,
\]
where $\overline E_0$ denotes the preceding error bound with $R$ replaced by $r$ and $x$ by $r/\sqrt{r+z}$ in the decreasing factors $K_{t,s}$. There are 1105 profiles with $k\ge5$. The degree-23 global certificate contains eight sets of rational parameters, each specifying $\lambda$, the pairs $(t,s)$, their probabilities and multipliers, and the choices of $s_t$ in all profiles. For $R\le\epsilon=10^{-5}$ the certificate gives an upper bound $0.883354$ for $J_m(P)^q$. For the remaining region start with $[\epsilon,0.66]\times[0,1]$ in $(R,Y)$, discard rectangles with $r+y>1$ or $r^2\ge(0.781)^2(r+z)$, and use \eqref{eq:profile-tangent} and the factors $K$ at $r,r/\sqrt{r+z}$. The latter discard is justified by the local comparison below. The 28 accepted rectangles give the upper bound $0.998566$. Selection of the trial parameter set uses floating-point arithmetic only to order the trials; each accepted inequality is checked with outward-rounded interval arithmetic at 45 decimal digits.

For $\lambda=1/2$, Lemma~\ref{lem:shared-profiles} gives the component errors in \eqref{eq:profile-local-loss}; the degree-23 local certificate yields $B<2.678$. Taking $d'-b=1/1000$ in \eqref{eq:profile-local-ratio} gives
\[
 \frac{J_m(Q)^q}{1-(1-\delta)^q}<0.999260\qquad(0<\delta\le0.219).
\]
If $R>0.66$, then $x\ge R>1/2$ and
\[
 x^2+(1-x)^2\ge R>0.66>(0.781)^2+(0.219)^2,
\]
so $x>0.781$. On the discarded rectangles with $r^2\ge(0.781)^2(r+z)$ we also have $x\ge0.781$. In both cases $\delta\le0.219$. The global comparisons give $J_m(P)^q<1$ on the other rectangles. Therefore $J_m(P)\ge1$ implies $\delta=0$, and \eqref{eq:component-fejer} gives $Q=0$.
\end{proof}

For degrees $21$ and $22$, a preliminary global bound gives a stronger local estimate. The preliminary bound need not be sharp.
\begin{lemma}\label{lem:degree22}
Let $m=22$ and let $P:\C^n\to\C$ be $m$-homogeneous with $\norm{P}_\infty=1$. If $J_m(P)\ge1$, then $P$ is a unimodular multiple of a coordinate power.
\end{lemma}
\begin{proof}
Let $Q_j=z_1^jF_j$ be a component of an $m$-homogeneous polynomial. The proof of Lemma~\ref{lem:complete-profile} applies to $F_j$ with $\sum_t tn_t=m-j$ and the same exponent $m$ in the coefficient weights: their squared product is still $2^m d_{\mathbf n}^{-m/k}$. On a profile of $F_j$, the divisor of the corresponding monomial of $Q_j$ is $(j+1)d_{\mathbf n}$. In the interpolation estimate this replaces $(m+1)^{m/(k+1)}$ by $((m+1)/(j+1))^{m/(k+1)}$ in $w_{\mathbf n}$. Raising to $k+1$ gives the factor $((m+1)/(j+1))^m$ in the profile error. Since $\norm{F_j}_\infty=\norm{Q_j}_\infty$, the budget one is valid for a normalized component.

In Lemma~\ref{lem:complete-profile}, absorb the budget into the variables as follows. Write $g=(t,s)$, $c_g=1+1/s$, and $u_{\mathbf n,g}=K_g^{c_g}v_{\mathbf n,g}$. Then $\sum_{\mathbf n}u_{\mathbf n,g}\le K_g^{c_g}$. Apply the weighted arithmetic--geometric mean inequality above to the $u_{\mathbf n,g}$ with positive prices $\mu_g$. Denote by $L_{\mathbf n}(\lambda,\mu)$ the last displayed profile error in the proof of Lemma~\ref{lem:degree23} with every $K_g$ replaced by one (and with the indicated component factor if $j>0$). The resulting mixed-coefficient bound is
\begin{equation}\label{eq:22-affine}
 J_m(P;\{\alpha:s(\alpha)\ge2\})^q
 \le \lambda D+\sum_g\mu_g K_g^{c_g}
 +\sum_{k=2}^4 E(C_{0,k}^{(2)},b_k;\lambda)
 +\sum_{\mathbf n:k\ge5}L_{\mathbf n}(\lambda,\mu).
\end{equation}
For $Q_j$, $j>0$, replace $C_{0,k}^{(2)}$ by $C_{j,k}^{(2)}$ in the first sum, start that sum at $k=1$, and retain only $k\le m-j$ in both error sums. The profile degrees are $m-j$. Here $k$ counts the variables other than the first one, whereas $D$ in the component estimate counts all the coefficients being estimated.

In degree 22 use the full budget $K_g=\min\{1-A_gR-A_g^m D,1-A_g+A_g\psi_s(x)\}$, where $A_g=1-\theta_g$. For $s=1$ use only the first entry. The derivative in $D$ of $\sum_g\mu_gK_g^{c_g}$ is bounded below by $-\sum_g\mu_gc_g A_g^m$ (the same estimate holds across the corner of the minimum). If the latter sum is smaller than $\lambda$, the right side of \eqref{eq:22-affine} is nondecreasing in $D$. Thus $D$ may be replaced by $1-H$ for the global comparison. With $Y=H-R$, a rectangle $[r,d']\times[y,z]$ is bounded using $x\ge r/\sqrt{r+z}$, the pure term $R^aH^{1-p}\le (d')^a(d'+z)^{1-p}$, and, alternatively, \eqref{eq:profile-tangent}. At $r=0$ take the lower bound zero for $x$.

To enlarge the local region, suppose that an initial local comparison and a global comparison together establish
\begin{equation}\label{eq:auxiliary-cap}
 J_m(F)^q\le C_*\norm{F}_\infty^q
\end{equation}
for every $m$-homogeneous polynomial, where $C_*>1$. In the decomposition $P=xz_1^m+\sum_{j=0}^{m-1}Q_j$, put $\delta=1-x$. By \eqref{eq:component-fejer}, $\norm{Q_0}_\infty\le\delta$. Thus $J_m(Q_0)^q\le C_*\delta^q$. Apply the affine component estimates only to $Q_j$ for $j>0$. Use $L=361/180$ and the function $\varphi$ of Lemma~\ref{lem:component-fejer}. Fix $\lambda=1/2$ and let $E_j$ be an upper bound for the mixed error of the normalized component $Q_j/N_j$, where $N_j=\norm{Q_j}_\infty>0$, obtained by the composition or profile estimates. For a zero component its contribution is zero. For $\delta>0$, we have
\begin{equation}\label{eq:22-local}
 \frac{J_m(P)^q-x^q}{\delta}
 \le \lambda(m-1)^{1-p}\min\{(Lm)^p\delta^{q-1},\delta^{p-1}(2-\delta)^p\}
 +\delta^{q-1}\left(C_*+\sum_{j=1}^{m-1}\varphi((m-j)/m)E_j\right).
\end{equation}
Indeed, for $j>0$, all coefficients of $Q_j$ are mixed. Put $D^{(j)}=\norm{Q_j}_2^2$. By Parseval, $D^{(j)}\le N_j^2$, and the affine estimate gives
\[
 J_m(Q_j)^q\le \lambda N_j^{q-2}D^{(j)}+N_j^qE_j
 \le\lambda(D^{(j)})^p+N_j^qE_j.
\]
The last inequality uses $q=2p<2$ and $D^{(j)}\le N_j^2$. The components have disjoint coefficient sets, so
\[
 \sum_{j=1}^{m-1}(D^{(j)})^p\le (m-1)^{1-p}\left(\sum_{j=1}^{m-1}D^{(j)}\right)^p
 \le(m-1)^{1-p}\min\{Lm\delta^2,2\delta-\delta^2\}^p.
\]
Here the first quadratic bound follows from \eqref{eq:component-sum}, the second from Parseval and $x=1-\delta$. Also $N_j^q\le\delta^q\varphi((m-j)/m)$. Add the bound for $Q_0$ from \eqref{eq:auxiliary-cap} and divide by $\delta$ to obtain \eqref{eq:22-local}.

For $m=22$ the certificate first uses the estimate \eqref{eq:profile-local-ratio} with $B<3.465$ for $\delta\le0.163$. The global comparison, using \eqref{eq:22-affine} and discarding rectangles in this local region, gives $C_*=1.065$. For instance the initial rectangle has $R\le0.73$, since $x<0.837$ implies $R\le x^2+(1-x)^2$ if $x\ge1/2$, and $R\le x$ otherwise. With $C_*=1.065$, the coefficient of $\delta^{q-1}$ in \eqref{eq:22-local} is smaller than $1.6$. Thus for $0<\delta\le0.360$,
\[
 \frac{J_m(P)^q-x^q}{1-x^q}
 \le\frac{\tfrac12(m-1)^{1-p}\min\{(Lm)^p\delta^{q-1},\delta^{p-1}(2-\delta)^p\}+1.6\delta^{q-1}}{\ell_q(\delta)}.
\]
The interval comparison, with the actual certified coefficient in place of $1.6$, gives the enlarged range. The second global comparison uses $R\le0.54$ and discards rectangles with $r^2\ge(0.640)^2(r+z)$. The maximum of the accepted upper bounds is less than $0.999990$. All local comparisons are on the mesh $1/1000$, including the first interval adjacent to zero using the increasing quadratic bound. The ratios to the local loss are at most $0.999638$ and $0.995586$, respectively. The auxiliary and final global comparisons accept 12 and 51 rectangles. These comparisons are given in \texttt{verify\_degree22.py}. If $x\le0.640$, then $R\le0.54$: for $x\le1/2$ this follows from $R\le x$, and for $1/2<x\le0.640$ from $R\le x^2+(1-x)^2\le0.5392$. The final global estimate gives $J_m(P)^q<1$ in this region. If $0.640<x<1$, the local estimate gives the same strict inequality. Thus $J_m(P)\ge1$ implies $x=1$, and $Q=0$ by \eqref{eq:component-fejer}.
\end{proof}

\begin{lemma}\label{lem:degree21}
Let $m=21$ and let $P:\C^n\to\C$ be $m$-homogeneous with $\norm{P}_\infty=1$. If $J_m(P)\ge1$, then $P$ is a unimodular multiple of a coordinate power.
\end{lemma}
\begin{proof}
For a normalized $m$-homogeneous polynomial, retain $R=\sum_i|a_{me_i}|^2$ and put
\[
 D_k=\sum_{s(\alpha)=k}|a_\alpha|^2\quad(2\le k\le m),\qquad D=\sum_{k=2}^mD_k.
\]
The argument of Lemma~\ref{lem:budget-pure}, before replacing the probability that the support is contained in the inner variables by $A_g^m$, gives
\begin{equation}\label{eq:21-budget}
 K_g\le 1-A_gR-\sum_{k=2}^m A_g^kD_k.
\end{equation}
Indeed, in the random partition the coefficient of a monomial of support size $k$ contributes to the quadratic norm of the restriction to the inner variables with probability $A_g^k$. The compression in the outer variables preserves the constant term, so the Schwarz--Pick estimate still applies.

Fix a rectangle $[r,d']\times[y,z]$ for $(R,Y)$. Discard it if $r+y>1$. Write $D_* =1-r-y$, $K_g^0=1-A_gr$. For $D_*>0$ the simplex of vectors $\mathbf D=(D_2,\ldots,D_m)$ with nonnegative entries and sum at most $D_*$ has vertices $0,D_*e_2,\ldots,D_*e_m$. Its convex function
\[
 U(\mathbf D)=\sum_g\mu_g\left(K_g^0-\sum_{k=2}^m A_g^kD_k\right)^{c_g}
\]
is bounded above by the affine interpolant of its values at the vertices. All bases are nonnegative since $D_*\le1-r$. In particular
\begin{align*}
 U(\mathbf D)&\le U(0)-\sum_{k=2}^m\ell_kD_k,\\
 \ell_k&=\sum_g\mu_g\frac{(K_g^0)^{c_g}-(K_g^0-A_g^kD_*)^{c_g}}{D_*}.
\end{align*}
At $D_*=0$ the mixed masses vanish; the same expression is interpreted by its right limit. Using the support-dependent Young price $\lambda_k=\lambda+\ell_k>0$ in the argument of \eqref{eq:22-affine}, the contribution $-\sum_k\ell_kD_k$ cancels the corresponding extra prices. Consequently
\begin{equation}\label{eq:21-rectangle}
 J_m(P)^q\le (d')^a(d'+z)^{1-p}+\lambda D_*+U(0)
 +\sum_{k=2}^4 E(C_{0,k}^{(2)},b_k;\lambda_k)
 +\sum_{\mathbf n:k\ge5}L_{\mathbf n}(\lambda_k,\mu).
\end{equation}
Here each $L_{\mathbf n}(\lambda_k,\mu)$ depends on $\lambda_k$ only through the factor $\lambda_k^{-(m-k)}$. This permits computing the profile coefficients once and then evaluating the bound for each rectangle. Lower bounds for $\ell_k$ may be substituted in the error terms, which are nonincreasing in their price.

In degree 21 the original component estimate gives $B<2.453$ and the local inequality holds for $\delta\le0.231$. With $x_0=0.769$, start with $R\le x_0^2+(1-x_0)^2$, and discard rectangles with $r^2\ge x_0^2(r+z)$, for $r>0$. The bound \eqref{eq:21-rectangle} gives $C_*=1.04$ in \eqref{eq:auxiliary-cap}. Apply \eqref{eq:22-local}, with the composition and profile errors for degree 21. The new local cutoff is $\delta=0.337$. The final global comparison uses the same procedure with $x_0=0.663$ and $C_*=1$ as target, not as an input to the local estimate. The certificate \texttt{verify\_degree21\_support.py} uses 17 rational parameter sets and gives the following outward-rounded upper bounds:
\[
\begin{array}{c|r|c|c}
\text{comparison}&\text{accepted rectangles}&\text{global upper bound}&\text{local ratio}\\\hline
\text{auxiliary}&68&1.039052&0.999263\\
\text{sharp}&229&0.999999825&0.999821
\end{array}
\]
In the second row, $C_*=1.04$ from the first comparison is used in \eqref{eq:22-local}. The last entry gives
\[
 J_m(P)^q-x^q\le0.999821(1-x^q)\qquad(0.663\le x<1).
\]
For $x<0.663$, the global bound in the second row gives $J_m(P)^q<1$. Hence $J_m(P)\ge1$ implies $x=1$, and \eqref{eq:component-fejer} gives $Q=0$.
\end{proof}

\begin{proof}[Proof of Theorem~\ref{thm:explicit} for $21\le m\le42$]
The assertions for degrees $21$ through $42$ follow from Lemmas~\ref{lem:degrees4142}--\ref{lem:degree21}. Since $J_m(z_j^m)=1$, they give both the optimal constant and the asserted equality characterization.
\end{proof}

\section{Proof of Theorem~\ref{thm:homogeneous-unified}}\label{sec:homogeneous-refinements}
\begin{proof}[Proof of Theorem~\ref{thm:homogeneous-unified}]
Fix $0<u\le2$ and put $c=2/u$. Applying Kulikov's inequality to a linear polynomial $L(z)=\sum_{i=1}^n b_i z_i$, we have
\[
 \frac1c\sum_{i=1}^n|b_i|^2\le\norm{L}_u^2.
\]
By the definition of $A_u$, it follows that $A_u\ge1/\sqrt c$.

Let $F:\C^n\to\C$ be homogeneous of degree $d\ge1$, with coefficients $b_\alpha$. For $|\alpha|=d$, put $j(\alpha)=\max\supp\alpha$. We claim that
\begin{equation}\label{eq:ordered-stopping}
 \sum_{|\alpha|=d}\frac{|b_\alpha|^2}{d_c(\alpha)}
 \bigl(1+(cA_u^2-1)\mathbf1_{\{\alpha_{j(\alpha)}=1\}}\bigr)
 \le\norm{F}_u^2.
\end{equation}
For $d=1$, all the indicators are one and \eqref{eq:ordered-stopping} is precisely Khintchine's inequality. For $n=1$ and $d\ge2$, the indicator is zero and the assertion follows from $d_c(d)\ge1$.

Suppose $n\ge2$ and $d\ge2$, and assume \eqref{eq:ordered-stopping} for polynomials of positive degree in $n-1$ variables. Write
\[
 F(z_1,w)=\sum_{a=0}^d z_1^a F_a(w),\qquad
 F_a(w)=\sum_{|\xi|=d-a}b_{(a,\xi)}w^\xi,
 \qquad w\in\C^{n-1}.
\]
By Minkowski's inequality in $\ell_{2/u}^{d+1}$ and the one-variable inequality of Kulikov, we have
\begin{align*}
 \left(\sum_{a=0}^d\frac{\norm{F_a}_u^2}{d_c(a)}\right)^{u/2}
 &=\left(\sum_{a=0}^d
 \left(\int_{\T^{n-1}}\frac{|F_a(w)|^u}{d_c(a)^{u/2}}\,d\sigma_{n-1}(w)\right)^{2/u}\right)^{u/2}\\
 &\le\int_{\T^{n-1}}\left(\sum_{a=0}^d
 \frac{|F_a(w)|^2}{d_c(a)}\right)^{u/2}d\sigma_{n-1}(w)\\
 &\le\int_{\T^{n-1}}\int_{\T}|F(z_1,w)|^u\,d\sigma_1(z_1)\,d\sigma_{n-1}(w)\\
 &=\norm{F}_u^u.
\end{align*}
For $0\le a<d$, the induction hypothesis applied to $F_a$ yields
\[
 \sum_{|\xi|=d-a}\frac{|b_{(a,\xi)}|^2}{d_c(\xi)}
 \bigl(1+(cA_u^2-1)\mathbf1_{\{\xi_{j(\xi)}=1\}}\bigr)
 \le\norm{F_a}_u^2.
\]
Multiplying by $1/d_c(a)$ and summing over $0\le a<d$, and using $F_d=b_{(d,0,\ldots,0)}$, we obtain
\begin{align*}
 &\sum_{|\alpha|=d}\frac{|b_\alpha|^2}{d_c(\alpha)}
 \bigl(1+(cA_u^2-1)\mathbf1_{\{\alpha_{j(\alpha)}=1\}}\bigr)\\
 &\qquad\le\sum_{a=0}^d\frac{\norm{F_a}_u^2}{d_c(a)}
 \le\norm{F}_u^2.
\end{align*}
Here we used $d_c((a,\xi))=d_c(a)d_c(\xi)$; for the monomial with $a=d$, the indicator is zero because $d\ge2$. This completes the induction.

For a permutation $\pi$ of $\{1,\ldots,n\}$, let $j_\pi(\alpha)$ be the last index of $\supp\alpha$ in the order $\pi(1),\ldots,\pi(n)$. By permuting the variables in \eqref{eq:ordered-stopping}, we obtain the same inequality with $j_\pi(\alpha)$ in place of $j(\alpha)$. Among the $n!$ permutations, each of the $s(\alpha)$ indices in $\supp\alpha$ occurs last equally often. Thus
\[
 \frac1{n!}\sum_\pi \mathbf1_{\{\alpha_{j_\pi(\alpha)}=1\}}
 =\frac{n_1(\alpha)}{s(\alpha)}.
\]
Averaging \eqref{eq:ordered-stopping} over the $n!$ orders gives
\[
 \sum_{|\alpha|=d}\frac{|b_\alpha|^2}{d_c(\alpha)}
 \left(1+(cA_u^2-1)\frac{n_1(\alpha)}{s(\alpha)}\right)
 \le\norm{F}_u^2,
\]
as desired.
\end{proof}

\section{Proof of Theorem~\ref{thm:explicit}: degree 20}\label{sec:degree20-local}
Put $m=20$, $p=m/(m+1)$, $q=2p$ and $x_0=0.704$. We retain the normalized coefficient functional $J_m$ of Section~\ref{sec:effective}. For an $m$-homogeneous polynomial $P:\C^n\to\C$ with $\norm{P}_\infty=1$, let $x=\max_i|a_{me_i}|$, $\delta=1-x$, $S=\sum_i|a_{me_i}|$, $R=\sum_i|a_{me_i}|^2$ and $D=\sum_{s(\alpha)\ge2}|a_\alpha|^2$. After a rotation and a permutation of the coordinates, write $P=xz_1^m+\sum_{j=0}^{m-1}Q_j$, where $Q_j=z_1^jF_j(z_2,\ldots,z_n)$ is the component with first exponent $j$. Theorem~\ref{thm:homogeneous-unified} improves the complete-profile estimates used in the preceding section.

Use the notation of Lemma~\ref{lem:complete-profile}. For the full polynomial and the component $Q_0$ put $j=0$. For a component with first exponent $j$, use the exponent profile $\mathbf n=(n_1,\ldots,n_m)$ of the remaining variables, so that $\sum_r rn_r=m-j$ and $k=\sum_r n_r$. Here $q_s=2s/(s+1)$ and $c_s=2/q_s$. If the outer block has $s<k$ indices of exponent $t$, the inner coefficient polynomial has degree $m-j-ts$, and its inner multi-indices have support size $k-s$ and exactly $n_1-s\mathbf1_{t=1}$ unit exponents.

\begin{lemma}\label{lem:20-refined-profile}
In Lemma~\ref{lem:complete-profile}, for the profiles just described, the constant $A_{\mathbf n,t,s}$ may be divided by
\begin{equation}\label{eq:20-kulikov-gain}
 H_{\mathbf n,t,s}=1+(c_s A_{q_s}^2-1)\frac{n_1-s\mathbf1_{t=1}}{k-s}.
\end{equation}
The constraint $\sum_{\mathbf n}v_{\mathbf n,t,s}\le1$ is unchanged.
\end{lemma}
\begin{proof}
Apply Theorem~\ref{thm:homogeneous-unified} with $u=q_s$. The inner coefficient weight $d_{c_s}(\xi)^{-1}$ is multiplied by $H_{\mathbf n,t,s}$.
This factor is constant on the inner multi-indices of a fixed profile. Indeed, if $T$ is their squared weighted sum in the notation of Lemma~\ref{lem:complete-profile}, then $T/L_{\mathbf n,t,s}$ is the sum of $|\widehat F_D(\xi)|^2/d_{c_s}(\xi)$ over this profile. Let $X_{D,\mathbf n}$ be the normalized restricted sum in the proof of Lemma~\ref{lem:complete-profile}. For fixed $D\subset U$, the inner profiles are disjoint. Theorem~\ref{thm:homogeneous-unified} gives
\[
 \sum_{\mathbf n\in\mathcal G}H_{\mathbf n,t,s}X_{D,\mathbf n}
 \le\sum_{|\xi|>0}\frac{|\widehat F_D(\xi)|^2}{d_{c_s}(\xi)}
 \left(1+(c_s A_{q_s}^2-1)\frac{n_1(\xi)}{s(\xi)}\right)
 \le\norm{F_D}_{q_s}^2.
\]
Here $F_D$ is homogeneous of positive degree, since the inner sets are nonempty. Thus one may replace $X_{D,\mathbf n}$ by $H_{\mathbf n,t,s}X_{D,\mathbf n}$ throughout that proof. The corresponding $U_{\mathbf n}$ is multiplied by $H_{\mathbf n,t,s}^{1/c_s}$, so the new budget numbers satisfy
\[
 \sum_{\mathbf n\in\mathcal G}
 \frac{H_{\mathbf n,t,s}(\pi_{\mathbf n}U_{\mathbf n})^{c_s}}{S_s^2 K_{t,s}^{c_s}}\le1
 \qquad(K_{t,s}>0).
\]
The zero-budget case is as in Lemma~\ref{lem:complete-profile}. Replacing $L_{\mathbf n,t,s}$ by $L_{\mathbf n,t,s}/H_{\mathbf n,t,s}$ in the estimate for \eqref{eq:complete-mixed} gives the desired factor $A_{\mathbf n,t,s}/H_{\mathbf n,t,s}$.

The rational Khintchine factors $f_i$ in the proof of Lemma~\ref{lem:degree35} give $A_{q_s}\ge1/f_{s+1}$ for $1\le s\le8$. For $s=9$, Weissler's inequality \cite{Weissler} gives $A_{q_9}\ge2^{-1/18}$. Substitution in \eqref{eq:20-kulikov-gain} gives the lower bounds for $H_{\mathbf n,t,s}$ used in the finite comparisons.
\end{proof}

The component $Q_0$ is independent of the distinguished variable. Throughout the rest of this section, let
\[
 C=\sup\{J_m(F)^q:\ F\text{ is }m\text{-homogeneous},\ \norm{F}_\infty=1\},
\]
where the supremum is taken over all finite dimensions. By \eqref{eq:CDS} and a coordinate power, $1\le C<\infty$.

\begin{proposition}\label{prop:20-combined}
For an $m$-homogeneous polynomial $P$ with $\norm{P}_\infty=1$ and $0<x\le x_0$,
\begin{align}\label{eq:20-combined}
 J_m(P)^q\le{}&x^q+1.560583\delta^q+\tfrac57(S-x)^q\\
 &+\tfrac12\delta^{q-2}D+\tfrac27(C-1)\delta^q.\notag
\end{align}
\end{proposition}
\begin{proof}
Rotate and permute the coordinates so that $a_{me_1}=x$. Write $P=xz_1^m+\sum_{j=0}^{m-1}Q_j$, where $Q_j$ is the sum of the monomials with first exponent $j$. The estimate \eqref{eq:component-fejer} and the coefficient estimate $|b_r|\le1-x^2$ for $r\ge1$ and a function $f(t)=x+\sum_{r\ge1}b_rt^r$ bounded by one on the disk give
\[
 \norm{Q_j}_\infty\le L_j\delta,\qquad
 L_j=\min\{1.704,2\cos(\pi/(\lfloor20/(20-j)\rfloor+2))\},\quad 1\le j<20.
\]
For the second coefficient estimate average over the $r$th roots of unity and apply Schwarz--Pick at zero to the resulting analytic function of $t^r$. Notice that $L_j\ge1$ and $\norm{Q_0}_\infty\le\delta$.

Write $D^{(j)}$ for the sum of the squared moduli of the mixed coefficients of $Q_j$, and $E_j$ for the corresponding error in the affine estimate \eqref{eq:22-affine} with the refined profile weights. For $j>0$ all the coefficients of $Q_j$ are mixed. By \eqref{eq:22-affine} with $\lambda=1/2$,
\begin{equation}\label{eq:20-component-affine}
 J_m(Q_j)^q\le\tfrac12 (L_j\delta)^{q-2}D^{(j)}+(L_j\delta)^q E_j.
\end{equation}
Since $L_j\ge1$ and $q-2<0$, summation over $j$ gives
\[
 \sum_{j=1}^{19} J_m(Q_j)^q\le\tfrac12\delta^{q-2}\sum_{j=1}^{19}D^{(j)}+\delta^q\sum_{j=1}^{19} L_j^q E_j.
\]
With the weights of Lemma~\ref{lem:20-refined-profile}, the program
\texttt{\detokenize{verify_degree20_local_wiener.py}} gives
\begin{equation}\label{eq:20-component-error}
 1+\sum_{j=1}^{19}L_j^q E_j<1.818440.
\end{equation}

There are two bounds for $Q_0$. By the definition of $C$ and the norm bound just proved,
\[
 J_m(Q_0)^q\le C\delta^q.
\]
Alternatively, use the affine mixed estimate at price $7/10$ on $Q_0/\delta$. Its pure coefficient contribution is at most $(S-x)^q$. The complete-profile error at this price is $E_0<0.639$ in \texttt{verify\_degree20\_local\_combined.py}. Thus
\[
 J_m(Q_0)^q\le (S-x)^q+\tfrac7{10}\delta^{q-2}D^{(0)}+0.639\delta^q.
\]
Taking a convex combination of the two bounds for $Q_0$, we obtain
\[
 J_m(Q_0)^q\le \tfrac57(S-x)^q+\tfrac12\delta^{q-2}D^{(0)}
 +\left(\tfrac57\,0.639+\tfrac27 C\right)\delta^q.
\]
Since $\sum_{j=0}^{19}D^{(j)}=D$, summing this estimate and \eqref{eq:20-component-affine} and using \eqref{eq:20-component-error} together with
\[
 1.818440-\tfrac57(1-0.639)<1.560583,
\]
gives \eqref{eq:20-combined}.
\end{proof}

\begin{lemma}\label{lem:20-local-rectangle}
If $x\le0.704$, $0.40\le R\le0.435$ and $0.565\le D\le0.60$, then $J_m(P)^q\le0.979804+\tfrac27(C-1)\delta^q<C$.
\end{lemma}
\begin{proof}
Use $B'=1.818440-\frac57(1-0.639)$ in place of $1.560583$. By \eqref{eq:36-pure-mass}, $S^2+D\le1$. Also $R\le xS$ and $R\le x^2+(S-x)^2$, by the definition of $x$. These inequalities give
\[
 x\ge\frac{R}{\sqrt{1-D}}\quad(D<1),\qquad
 x\ge\frac{\sqrt{1-D}+\sqrt{2R+D-1}}{2}\quad\text{if }2R+D>1.
\]
If $D=1$, Parseval gives $R=0$, so $x=0$. For the second estimate, the first inequality implies $x>\sqrt{1-D}/2$, so the correct root of the quadratic is the larger one. On the rectangle $0.40\le R\le0.435$, $0.565\le D\le0.60$ subdivide each side at mesh $1/2000$. On a cell $[r,d']\times[e,f]$ with $x\le0.704$, use the lower bound for $x$ obtained from the displayed formulas with $R=r$, $D=e$, and the upper bound $\min(0.704,\sqrt{d'})$. The function $x^q+B'(1-x)^q$ is convex, so its upper bound on the resulting interval is the larger endpoint value. Use $S-x\le\sqrt{1-e}-x$ and $D\le\min(f,1-r,1-r^2/0.704^2)$ in the other terms of \eqref{eq:20-combined}. The certificate accepts 2554 cells and excludes 2346 by the necessary mass restrictions. It gives the upper bound $0.979804$ for the sum of the first four terms on the right of \eqref{eq:20-combined} throughout the feasible part of this rectangle. In particular,
\[
 J_m(P)^q\le0.979804+\tfrac27(C-1)\delta^q<C
\]
there, for every $C\ge1$. 
\end{proof}

For $2\le k\le4$ and $1\le s<k$, write $q_j=2j/(j+1)$. Let $\overline B_j=\prod_{i=2}^j f_i$, with the rational factors in the proof of Lemma~\ref{lem:degree35}, and $\overline B_1=1$. For $h\in\{2,\ldots,20\}$, let $L_{k,h}$ be the number of occupied boxes when $h$ labeled objects are independently assigned to $k$ labeled boxes with equal probabilities. Its distribution is
\[
 \Pr(L_{k,h}=l)=\frac{\binom{k}{l}}{k^h}
 \sum_{i=0}^l(-1)^{l-i}\binom li i^h,
 \qquad 1\le l\le\min(k,h).
\]
Let $\ell_{k,h}(u)$ be its increasing quantile, $0<u<1$, and set
\[
 b_{k,s,h}(u)=\frac{\binom{k-\ell_{k,h}(u)}s}{\binom ks},
\]
with the numerator zero if $k-\ell_{k,h}(u)<s$. For a normalized polynomial $P$, put $D_h=\sum_{s(\alpha)=h}|a_\alpha|^2$ for $2\le h\le20$, and write $\mathbf D=(D_2,\ldots,D_{20})$. Set
\[
 G_{k,s}(R,\mathbf D)=
 \left(\frac{\overline B_s f_{s+1}^{k-s}}{\overline B_k}\right)^{q_k}
 \int_0^1\left(1-\frac{k-s}{k}R-
 \sum_{h=2}^{20}D_h b_{k,s,h}(u)\right)^{q_k/q_s}\,du .
\]
The bases of the powers are nonnegative, because $R+\sum_h D_h\le1$.

\begin{lemma}\label{lem:20-occupancy}
For $2\le k\le4$ and $1\le s<k$, the degree-20 composition estimate admits the Young error
\[
 E(C_{0,k}^{(2)},b_k;\lambda_k)G_{k,s}(R,\mathbf D).
\]
This remains true if only a specified set of exponent profiles of support size $k$ is estimated by compositions: in that case multiply the error also by the fraction of the weighted composition sum belonging to those profiles.
\end{lemma}
\begin{proof}
Use the random partition into $k$ blocks in Lemma~\ref{lem:layer}. Fix a composition and let $T$ be the associated $k$-linear form. For a set $I$ of $s$ block indices, use the mixed norm with exponent $q_s$ on the indices in $I$ and exponent $2$ on the remaining indices. Iterating the lower Steinhaus Khintchine inequality bounds this mixed norm by $f_{s+1}^{k-s}$ times the $L^{q_s}$ norm of the coefficient $\ell_{q_s}$ norm of the corresponding $s$-linear forms.

To estimate these forms, first average over roots of unity and compress the powers in the outer variables, leaving the inner variables unchanged. Extract the degree one part in each of the $s$ outer blocks. The Schwarz--Pick coefficient estimate, applied after simultaneous rotation in the compressed outer variables, bounds the norm of this extracted form by $1-|P(0_{U_I},z)|^2$. The blockwise projections onto degree one are contractions. Apply the $s$-linear Bohnenblust--Hille inequality and integrate in the inner variables. The remaining projections and root averages in those variables are contractions in $L^{q_s}$; they can be performed after the outer coefficient extraction. Since $q_s\ge1$, the resulting mixed norm to the power $q_s$ is at most
\[
 (\overline B_s f_{s+1}^{k-s})^{q_s}
 (1-\|P(0_{U_I},\cdot)\|_2^2).
\]
The mixed-norm inequality, followed by the arithmetic--geometric mean inequality over the $\binom ks$ choices of $I$, bounds the coefficient $\ell_{q_k}$ norm of $T$ to the power $q_k$ by
\[
 (\overline B_s f_{s+1}^{k-s})^{q_k}
 \left(1-\frac1{\binom ks}\sum_{|I|=s}\|P(0_{U_I},\cdot)\|_2^2\right)^{q_k/q_s}.
\]
For each monomial of support size $h$, its coefficient mass enters the average of the quadratic norms with factor $\binom{k-L}{s}/\binom ks$, where $L$ is the number of blocks occupied by its support. Pure monomials have factor $(k-s)/k$.

It remains to take the expectation over the random partitions. The monomials need not have disjoint supports. For nonnegative weights $w_j$ and random variables $X_j$ on a finite equiprobable space, the vector of values of $\sum_j w_jX_j$ is majorized by the vector obtained by sorting each $X_j$ in the same order and summing. Indeed, the sum of the $r$ largest entries of the first vector is at most the sum over $j$ of $w_j$ times the $r$ largest entries of $X_j$; the total sums coincide. Apply the convex function $v\mapsto(1-(k-s)R/k-v)^{q_k/q_s}$ on the interval of possible sums. Since the factors $\binom{k-L}{s}/\binom ks$ all decrease with $L$, their common decreasing rearrangement is $b_{k,s,h}(u)$. The preceding bound therefore gives the integral defining $G_{k,s}$, times $\overline B_k^{q_k}$.

Sum over the chosen compositions with their divisor weights, and take the expectation as in Lemma~\ref{lem:layer}. This multiplies the quantity inside the parentheses in $C_{0,k}^{(2)}$ by $G_{k,s}$ and by the indicated composition fraction. In the Young error the exponent of this quantity is $y_k(1+b_k/y_k)=1$. This proves the assertion, including the restriction to a subset of profiles.
\end{proof}

When $D>0$, put $d_h=D_h/D$ and $M=\sum_{h=2}^{20}h d_h$. Thus $\mathbf d=(d_2,\ldots,d_{20})$ is a probability vector and $2\le M\le20$. When $D=0$, choose any such probability vector and define $M$ by the same formula; all terms $D_h=Dd_h$ then vanish.
For a region
\[
 r_0\le R\le r_1,\qquad d_0\le D\le d_1,\qquad a_0\le M\le a_1,
\]
write $g=(t,s)$ for an outer-block choice, $\theta_g=\theta_{t,s}$ and $c_g=1+1/s$. Let $\mu=(\mu_g)_g$ be the family of positive multipliers. Choose the composition profiles, outer blocks, probabilities and positive Young prices as in the complete-profile argument. Its proof applies also to $2\le k\le4$ whenever a profile is assigned to an exact-profile rather than a composition estimate: the counting argument requires only $1\le s_t\le n_t$ and $s_t<k$. Use the factor \eqref{eq:20-kulikov-gain} in each exact-profile coefficient estimate. Denote by $L_{\mathbf n}(\lambda_k,\mu)$ the resulting profile error with budgets set to one, and by $e_k$ the restricted composition error at price $\lambda_k$. For each composition layer choose either the factor $G_{k,s}$ or the factor one, denoting the choice by $g_k$. Combining Lemma~\ref{lem:20-occupancy} with \eqref{eq:21-budget} and the shared Young estimate gives the upper bound
\begin{align}\label{eq:20-mean-envelope}
 J_{20}(P)^q\le{}& R^{q-1}(1-D)^{1-p}+\sum_{h=2}^{20}\lambda_hD_h\notag\\
 &+\sum_g\mu_g\left(1-(1-\theta_g)R-\sum_h(1-\theta_g)^hD_h\right)^{c_g}\notag\\
 &+\sum_{\mathbf n}L_{\mathbf n}(\lambda_k,\mu)+\sum_{k=2}^4 e_k g_k.
\end{align}
Here $k=\sum_t n_t$ in $L_{\mathbf n}(\lambda_k,\mu)$, the sum over $h$ in each budget runs from $2$ to $20$, and the first sum on the last line runs over the profiles assigned to the exact-profile estimate. All choices are fixed throughout a region.

Put $a=q-1$ and $b=1-p$, so $a+b=p<1$. The weighted geometric mean $R^a(1-D)^b\cdot1^{1-p}$ is concave in $(R,1-D)$ by H\"older's inequality. At any point $(R_0,Y_0)$ with $R_0,Y_0>0$, its tangent gives the upper bound
\[
 R^a(1-D)^b\le R_0^aY_0^b\left(1-a-b+a\frac R{R_0}+b\frac{1-D}{Y_0}\right).
\]
For fixed $\mathbf d$, each $D_h=Dd_h$ is linear in $D$; for fixed $(R,D)$ it is linear in $\mathbf d$. The budget terms are positive multiples of powers of nonnegative affine functions, with exponents $c_g\ge1$. The same is true under the integral in $G_{k,s}$, since $q_k/q_s\ge1$. Together with the affine tangent bound, this proves convexity of the resulting upper bound in each of $(R,D)$ and $\mathbf d$ separately. The polytope of probability vectors with mean in $[a_0,a_1]$ has vertices supported on one index in that interval or on two indices with mean equal to an endpoint. In the second case the weights at indices $h<j$ are $(j-M)/(j-h)$ and $(M-h)/(j-h)$. Indeed, at an interior mean, two positive coordinates permit a nonzero perturbation preserving normalization and keeping the mean within the interval. At an endpoint, three positive coordinates permit a nonzero perturbation preserving both the normalization and the mean. In either case sufficiently small perturbations of both signs preserve nonnegativity, contradicting extremality. Solving the two affine equations for two coordinates gives the stated weights. A convex function on either polytope is bounded above by its maximum at the vertices; applying this first with $\mathbf d$ fixed and then at each mass vertex gives the asserted comparison of pairs of vertices.

For $x\le x_0=0.704$, necessary mass constraints are $R+D\le1$, $R\le x_0^2+(1-x_0)^2$ and $R^2\le x_0^2(1-D)$. The last one can be relaxed to the finitely many linear constraints $2tR+x_0^2D\le x_0^2+t^2$, at $t=r_0,(r_0+r_1)/2,r_1$. Thus the separate convexity reduces the comparison to pairs of vertices of rational polytopes. The integrals in $G_{k,s}$ are finite sums on the common refinement of the rational occupancy quantiles.

\begin{lemma}\label{lem:20-global-bounds}
Let $P$ be a normalized polynomial of degree $20$ with $x\le x_0=0.704$. Then
\begin{equation}\label{eq:20-wiener-final}
 J_m(P)^q\le x^q+1.818440\delta^q+\tfrac12\,19^{1-p}D^p+(C-1)\delta^q.
\end{equation}

Let $\theta_g,\mu_g$ be the probabilities and multipliers in the first local parameter set for $Q_0$ in the Wiener program (the entry with index $0$ of \texttt{LOCAL\_PARAMS}). Let $T_k=\sum_{\mathbf n:\,\sum_r n_r=k}L_{\mathbf n}(1,\mu)$ for $5\le k\le20$. The errors here include the multiplier \eqref{eq:20-kulikov-gain}. These parameters are reproduced in the complete degree-20 program. Put $t=33/40$. Here $c_g=1+1/s$ for $g=(t',s)$, and the constants are those of \eqref{eq:20-mean-envelope} with $\lambda_k=1$ and the indicated multipliers. Then
\begin{equation}\label{eq:20-rescaled}
 J_m(P)^q\le R^{q-1}(1-D)^{1-p}+D
 +t\sum_g\mu_g(1-(1-\theta_g)R)^{c_g}
 +\sum_{k=5}^{20}t^{-k}T_k+\sum_{k=2}^4 E(C_{0,k}^{(2)},b_k;1).
\end{equation}
\end{lemma}
\begin{proof}
Assume first that $0<x\le x_0$. Use $D^{(j)}$, $L_j$ and $E_j$ as in the proof of Proposition~\ref{prop:20-combined}. By Parseval, $D^{(j)}\le (L_j\delta)^2$ for $j>0$. Since $p=q/2<1$,
\[
 (L_j\delta)^{q-2}D^{(j)}\le (D^{(j)})^p.
\]
Thus \eqref{eq:20-component-affine} and the bound $J_m(Q_0)^q\le C\delta^q$ give
\begin{align*}
 J_m(P)^q&\le x^q+C\delta^q+\tfrac12\sum_{j=1}^{19}(D^{(j)})^p
 +\delta^q\sum_{j=1}^{19}L_j^q E_j\\
 &\le x^q+C\delta^q+\tfrac12\,19^{1-p}D^p
 +\delta^q\sum_{j=1}^{19}L_j^q E_j.
\end{align*}
By \eqref{eq:20-component-error}, this gives \eqref{eq:20-wiener-final}.
The component bounds and the estimates \eqref{eq:20-combined} and \eqref{eq:20-wiener-final} extend to $x=0$ by continuity: add a pure monomial of arbitrarily small coefficient in a new variable and normalize.

For the second estimate we take $\lambda=1$ in \eqref{eq:22-affine}. The terms with $2\le k\le4$ are estimated by the composition bound and those with $k\ge5$ by Lemma~\ref{lem:complete-profile}. The profile error is homogeneous of degree $-k$ in the multipliers, since $\sum_r n_r=k$. Thus
\[
 L_{\mathbf n}(1,t\mu)=t^{-k}L_{\mathbf n}(1,\mu),\qquad
 \sum_{\mathbf n:\,\sum_r n_r=k}L_{\mathbf n}(1,t\mu)=t^{-k}T_k.
\]
Moreover, $D_h\ge0$ and $0<\theta_g<1$, so
\[
 \left(1-(1-\theta_g)R-\sum_h(1-\theta_g)^hD_h\right)^{c_g}
 \le (1-(1-\theta_g)R)^{c_g}.
\]
It follows from \eqref{eq:20-mean-envelope} that \eqref{eq:20-rescaled} holds.
\end{proof}

\begin{lemma}\label{lem:20-cover}
For every normalized polynomial of degree $20$ with $x\le x_0$,
\[
 J_{20}(P)^q\le 0.9994+(C-1).
\]
\end{lemma}
\begin{proof}
The program \texttt{\detokenize{verify_degree20_complete.py}} contains 450 boxes in $(R,D,M)$ and the rational parameters for \eqref{eq:20-mean-envelope} on each box. For $D=0$, choose any probability vector $\mathbf d$; the envelope is independent of that choice. The program checks every pair of vertices described above, with the tangent to the pure term taken at the midpoint of the rectangle in $(R,1-D)$ (using $10^{-5}$ in place of a smaller coordinate). The largest upper bound over the 450 boxes is $0.99939922$.

The profile constants, composition errors and tangent values are first enclosed by interval arithmetic at 45 decimal digits. The upper and lower endpoints needed in the positive sums and products are rounded outward to integer multiples of $1/H$, where $H=10^8$. For a power $z^{a/b}$ with positive integer exponents $a,b$ and $0\le z\le1$, use $j=\lceil Nz\rceil$, $N=10^4$. The table entry $y/H$ satisfies the exact integer inequality
\[
 y^bN^a\ge H^bj^a.
\]
Thus $y/H\ge z^{a/b}$. Lower bounds are used for the quantities subtracted from one in the budgets, and upper bounds for the positive terms. The integer products are divided by $H$ with rounding in the required direction. The program checks the range of its integer products before multiplication. The maximum reported above is the integer upper bound $99939922$ divided by $H$.

The three rational subdivisions in the program partition
\[
 [0,x_0^2+(1-x_0)^2]\times[0,1]\times[2,20]
\]
 into $92\cdot39\cdot20=71760$ closed cells. A cell is accepted by the global comparison only if each of its three closed intervals is contained in the corresponding interval of a verified box. The necessary mass restrictions exclude cells with $r+e>1$ or $r^2>x_0^2(1-e)$, where $r,e$ are the lower endpoints of the $R,D$ intervals. On the other cells, use the bounds for $x$ in the proof of Lemma~\ref{lem:20-local-rectangle}. The larger-root bound there is nondecreasing in $R,D$ on its feasible domain: in the $D$ variable this follows from $2R+D-1\le1-D$. Thus the endpoint estimates used in that comparison apply on every cell. An empty interval for $x$ excludes the cell as well. The upper bound for $D$ is $\min(f,1-r,1-r^2/x_0^2)$ on $[r,r']\times[e,f]$.

Let $[v,w]$ be the resulting interval for $x$ on a cell $[r,r']\times[e,f]$ in the mass variables, and put $D^*=\min\{f,1-r,1-r^2/x_0^2\}$. For $b>0$ write
\[
 M_b(v,w)=\max\{v^q+b(1-v)^q,\ w^q+b(1-w)^q\}.
\]
Convexity of $x\mapsto x^q+b(1-x)^q$ bounds this function by $M_b(v,w)$. Put $B'=1.818440-\frac57(1-0.639)$ as in Lemma~\ref{lem:20-local-rectangle}. The proof of \eqref{eq:20-combined} gives
\[
 J_m(P)^q-\tfrac27(C-1)\delta^q
 \le M_{B'}(v,w)+\tfrac57(\sqrt{1-e}-v)^q
 +\tfrac12(1-w)^{q-2}D^*.
\]
By \eqref{eq:20-wiener-final} and \eqref{eq:20-rescaled}, respectively,
\begin{align*}
 J_m(P)^q-(C-1)\delta^q
 &\le M_{1.818440}(v,w)+\tfrac12\,19^{1-p}(D^*)^p,\\
 J_m(P)^q&\le (r')^{q-1}(1-e)^{1-p}+D^*
 +t\sum_g\mu_g(1-(1-\theta_g)r)^{c_g}\\
 &\quad+\sum_{k=5}^{20}t^{-k}T_k+\sum_{k=2}^4 E(C_{0,k}^{(2)},b_k;1).
\end{align*}
The parameters in the last bound are those of \eqref{eq:20-rescaled}. The following table records the counts and upper bounds from the certified interval comparisons, with the terms containing $C-1$ excluded.
\begin{center}
\begin{tabular}{lrr}
\toprule
Estimate & Cells & Upper bound\\
\midrule
Mass restrictions & 22660 & ---\\
\eqref{eq:20-mean-envelope} & 27040 & $0.99939922$\\
\eqref{eq:20-rescaled} & 600 & $0.898453$\\
\eqref{eq:20-combined} & 19174 & $0.992891$\\
\eqref{eq:20-wiener-final} & 2286 & $0.986631$\\
\midrule
Total & 71760 & \\
\bottomrule
\end{tabular}
\end{center}
The counts in the table sum to $71760$. The coefficients of $C-1$ in the local estimates are at most one, and $C\ge1$. The stated inequality follows.
\end{proof}

\begin{lemma}\label{lem:20-contraction}
If $0\le\delta\le0.296$, then $J_{20}(P)^q\le1+(C-1)\delta^q$. The inequality is strict for $\delta>0$.
\end{lemma}
\begin{proof}
Since $J_m(F)^q\le C\norm F_\infty^q$ for every $m$-homogeneous polynomial $F$, we may apply \eqref{eq:22-local} with $C_*=C$ (the proof also holds for $C=1$). Here $m=20$ and $L=361/180$. Use the affine errors $E_j$ at price $1/2$ in the local contraction program (Section~\ref{sec:reproduction}), without the multiplier of Lemma~\ref{lem:20-refined-profile}. Put $F(r)=\varphi(r/20)$ for $1\le r\le19$, with $\varphi$ as in Lemma~\ref{lem:component-fejer}. The program computes
\[
 B=1+\sum_{j=1}^{19}F(20-j)E_j<1.905003.
\]
By \eqref{eq:22-local}, for $0<\delta\le0.296$,
\begin{align*}
 \frac{J_{20}(P)^q-(1-\delta)^q}{\delta}
 &\le G(\delta)+(C-1)\delta^{q-1},\\
 G(\delta)&=\tfrac12\,19^{1-p}\min\{(20L)^p\delta^{q-1},
 \delta^{p-1}(2-\delta)^p\}\\
 &\quad+B\delta^{q-1}.
\end{align*}
For $0<\delta\le1$, put $\ell(\delta)=(1-(1-\delta)^q)/\delta$. This is nonincreasing, by the concavity argument in Lemma~\ref{lem:extremal-test}. On each interval $[b,d]=[i/1000,(i+1)/1000]$, $0\le i\le295$, put
\[
 U_{b,d}=\tfrac12\,19^{1-p}\min\{(20L)^pd^{q-1},
 b^{p-1}(2-b)^p\}+Bd^{q-1},
\]
where the second entry of the minimum is omitted for $b=0$. The first entry increases in $\delta$, the second decreases, and hence $G(\delta)\le U_{b,d}$. Since $\ell(\delta)\ge\ell(d)$ on this interval, the interval comparison in the program gives
\[
 \frac{G(\delta)}{\ell(\delta)}\le\frac{U_{b,d}}{\ell(d)}<0.999732<1.
\]
Thus $\delta G(\delta)<1-(1-\delta)^q$, and
\[
 J_{20}(P)^q
 \le(1-\delta)^q+\delta G(\delta)+(C-1)\delta^q
 <1+(C-1)\delta^q.
\]
If $\delta=0$, Lemma~\ref{lem:local} gives $P=z_j^{20}$ up to a unimodular scalar and $J_{20}(P)^q=1$. This proves the lemma.
\end{proof}

\begin{proof}[Proof of Theorem~\ref{thm:explicit} for $m=20$]
By Lemmas~\ref{lem:20-cover} and~\ref{lem:20-contraction},
\[
 C\le\max\{0.9994+C-1,\;1+(C-1)(0.296)^q\}.
\]
If $C>1$, then
\begin{align*}
 0.9994+C-1&=C-0.0006<C,\\
 1+(C-1)(0.296)^q&<C,
\end{align*}
a contradiction. Since $C\ge1$, we have $C=1$.

Let $\norm{P}_\infty=1$. For $x\le0.704$, Lemma~\ref{lem:20-cover} gives $J_{20}(P)^q\le0.9994$. For $0.704<x<1$, Lemma~\ref{lem:20-contraction} gives $J_{20}(P)^q<1$. Finally, if $x=1$, Parseval's identity implies that all coefficients except one vanish. Thus the normalized extremizers are precisely the unimodular multiples of coordinate powers. By homogeneity, $W_{20}=1/\sqrt{21}$, with the asserted equality characterization.
\end{proof}

\section{A quadratic example}\label{sec:quadratic}
\begin{lemma}\label{lem:quadratic-example}
The first two constants satisfy $W_1=1/\sqrt2$ and $W_2\ge 3^{-1/2}(17/16)^{1/4}>1/\sqrt3$. In particular, $m_0\ge3$.
\end{lemma}
\begin{proof}
For $m=1$, we have $q_1=1$ and $d(e_j)=2$ for each $j$. Thus, for $P(z)=\sum_{j=1}^n a_{e_j}z_j$,
\[
 \sum_{j=1}^n\frac{|a_{e_j}|}{\sqrt{d(e_j)}}
 =\frac1{\sqrt2}\sum_{j=1}^n|a_{e_j}|
 =\frac1{\sqrt2}\norm P_\infty.
\]
In particular, $W_1=1/\sqrt2$. For $m=2$, take
\[
 P(z_1,z_2)=z_1^2+\frac3{\sqrt2}z_1z_2-z_2^2.
\]
For $(z_1,z_2)\in\T^2$, write $z_1/z_2=e^{it}$. Then
\[
 |P(z_1,z_2)|^2
 =|z_1z_2|^2\left|e^{it}+\frac3{\sqrt2}-e^{-it}\right|^2
 =\frac92+4\sin^2t\le\frac{17}2,
\]
with equality at $t=\pi/2$. Hence $\norm{P}_\infty=\sqrt{17/2}$. Since $q_2=4/3$, $d(2,0)=d(0,2)=3$ and $d(1,1)=4$, the fourth power of the quotient of the weighted coefficient norm by $\norm{P}_\infty$ is
\[
 \frac{\left(2\,3^{-2/3}+(3/(2\sqrt2))^{4/3}\right)^3}{(17/2)^2}
 =\frac{17}{144}.
\]
Consequently
\[
 W_2\ge\frac1{\sqrt3}\left(\frac{17}{16}\right)^{1/4}>\frac1{\sqrt3}.
\]
In particular, $m_0\ge3$.
\end{proof}

\section{Dirichlet polynomials}\label{sec:dirichlet}
Under the Bohr transform the weighted inequality has the following arithmetic formulation. Write $d(N)$ for the number of positive divisors of an integer $N\ge1$, and $\Omega(N)$ for the number of its prime factors counted with multiplicity, with $\Omega(1)=0$. For a Dirichlet polynomial $F:\C\to\C$ of the form $F(w)=\sum_{\Omega(N)=m} c_N N^{-w}$, with only finitely many nonzero $c_N\in\C$, define
\[
 \norm{F}_{\mathcal H^\infty}=\sup_{t\in\mathbb R}|F(it)|.
\]
If $p_1,\ldots,p_n$ are the primes occurring in these integers, the Bohr transform replaces $N=\prod_jp_j^{\alpha_j}$ by $z^\alpha$. The logarithms of distinct primes are linearly independent over the rationals, by unique factorization. Kronecker's theorem and the maximum modulus principle therefore identify this norm with the supremum norm of the corresponding homogeneous polynomial. Also $d(N)=d(\alpha)$ in the notation of the introduction.
\begin{samepage}
\begin{corollary}\label{cor:dirichlet}
For every $m\ge m_0$ and every such Dirichlet polynomial,
\[
 \left(\sum_{\Omega(N)=m}\frac{|c_N|^{q_m}}{d(N)^{q_m/2}}\right)^{1/q_m}
 \le \frac{\norm{F}_{\mathcal H^\infty}}{\sqrt{m+1}}.
\]
The constant is optimal. For every $m\ge20$, the nonzero extremizers are precisely $F(w)=c\,p^{-mw}$ with $p$ prime and $c\ne0$.
\end{corollary}
\end{samepage}
\begin{proof}
By the definition of $m_0$, the best constant for $m\ge m_0$ is $(m+1)^{-1/2}$. For $m\ge20$, Theorems~\ref{thm:fixed} and \ref{thm:explicit} identify the extremizers, and the Bohr transform identifies coordinate powers with prime powers $p^m$.
\end{proof}

\section{Weights depending on the degree}\label{sec:transition}

For every $|\alpha|=m$, we have $m+1\le d(\alpha)\le 2^m$: the lower bound follows by expanding the product defining $d(\alpha)$, and the upper bound follows from $1+j\le 2^j$ for every $j\in\N_0$. Hence, for every $\beta\ge0$,
\begin{equation}\label{eq:transition-classical}
 2^{-m\beta}D_m\le W_{m,\beta}\le(m+1)^{-\beta}D_m.
\end{equation}
If $m\beta_m\to c\in[0,\infty)$ for a sequence $(\beta_m)$ of nonnegative numbers, then
\[
 2^{-c}\le\liminf_{m\to\infty}\frac{W_{m,\beta_m}}{D_m}
 \le\limsup_{m\to\infty}\frac{W_{m,\beta_m}}{D_m}\le1.
\]
In particular, $W_{m,\beta_m}/D_m\to1$ whenever $m\beta_m\to0$.

For $0<r<1$, put
\[
 h(r)=-r\log r-(1-r)\log(1-r),\qquad
 L(r)=(1-r)^2\sum_{j=1}^{\infty}r^{j-1}\log(j+1).
\]
The behavior in Theorem~\ref{thm:fixed} is not uniform as $\beta$ tends to zero. We first give a lower bound for sequences satisfying $m\beta_m\to c\in[0,\infty)$, using a product of Blaschke factors and homogenization as in \cite[Section~6]{PTgrowth}.

\begin{proposition}\label{prop:transition-lower}
Let $(\beta_m)$ be a sequence of positive numbers such that $m\beta_m\to c\in[0,\infty)$. Then
\[
 \liminf_{m\to\infty} W_{m,\beta_m}
 \ge \sup_{0<r<1}\exp(h(r)-cL(r)).
\]
In particular, the lower limit is at least $2$ if $m\beta_m\to0$, and it is greater than $1.2492$ if $\beta_m=1/m$. Moreover,
\[
 \liminf_{\beta\downarrow0}\beta m_0(\beta)
 \ge \sup_{0<r<1}\frac{h(r)}{L(r)}\ge\frac{7983}{5000}.
\]
\end{proposition}
\begin{proof}
Fix $r\in(0,1)$ and set
\[
 b_r(z)=\frac{\sqrt r-z}{1-\sqrt r\,z}=\sum_{j=0}^{\infty}b_jz^j.
\]
The numbers $p_j=|b_j|^2$ form a probability distribution on $\N_0$, with $p_0=r$ and $p_j=(1-r)^2r^{j-1}$ for $j\ge1$. Summing the geometric series and its derivative gives
\[
 \sum_{j\ge0}jp_j=1,\qquad
 -\sum_{j\ge0}p_j\log p_j=2h(r),\qquad
 \sum_{j\ge0}p_j\log(j+1)=L(r).
\]
This distribution has finite second moment.

Let $H=\lfloor m^{3/4}\rfloor$, $N=m-H$ and take $m$ sufficiently large that $N\ge1$. Set $B(z)=\prod_{i=1}^N b_r(z_i)$ for $z\in\C^N$ in the unit polydisc. Write $K_H(t)$ for the Fej\'er kernel of order $H$, normalized to have integral one with respect to $dt/(2\pi)$; its Fourier coefficients are $(1-|j|/(H+1))_+$. Here $t_+=\max(t,0)$. The polynomial
\[
 Q(z)=\int_0^{2\pi}K_H(t)e^{-iNt}B(e^{it}z)\,\frac{dt}{2\pi}
\]
has degree at most $N+H=m$ and supremum norm at most one. Its homogenization $P(w,z)=w^m Q(z/w)$, interpreted as a polynomial also at $w=0$, is $m$-homogeneous and has supremum norm at most one, as is seen on the torus. If $\mathbf j=(j_1,\ldots,j_N)$, $S=\sum_i j_i\le m$, the coefficient of $w^{m-S}z^{\mathbf j}$ is
\[
 \left(1-\frac{|S-N|}{H+1}\right)_+\prod_{i=1}^N b_{j_i}.
\]

Let $X_1,\ldots,X_N$ be independent random variables with distribution $(p_j)$ and put $S_N=\sum_iX_i$. The $q_m$th power of the weighted coefficient norm of $P$ is the expectation of the following random variable on $S_N\le m$:
\begin{align*}
 &\left(1-\frac{|S_N-N|}{H+1}\right)_+^{q_m}
 (1+m-S_N)^{-\beta_m q_m}\\
 &\qquad\times\exp\left(
 -\frac1{m+1}\sum_{i=1}^N\log p_{X_i}
 -\beta_m q_m\sum_{i=1}^N\log(1+X_i)\right),
\end{align*}
The random variable is defined to be zero on $S_N>m$, and the expectation is over the whole product probability space. Indeed $q_m/2=1-1/(m+1)$, and the probability of $\mathbf j$ is $\prod_i p_{j_i}$. By Chebyshev's inequality, $|S_N-N|/H\to0$ in probability, so the truncation factor tends to one and $\Pr(S_N\le m)\to1$. Also
\[
 (1+m-S_N)^{-\beta_m q_m}\ge(m+1)^{-\beta_m q_m}\to1
\]
on that event. The weak law of large numbers, $N/m\to1$ and $q_m\to2$ show that the exponent in the last display for the integrand converges in probability to $2h(r)-2cL(r)$. Since the integrands are nonnegative, their expectations have lower limit at least $\exp(2h(r)-2cL(r))$: for any $\epsilon>0$, the probability of being at least $\exp(2h(r)-2cL(r))-\epsilon$ tends to one. Taking the $q_m$th root and then the supremum over $r$ proves the first assertion.

For $c=0$ choose $r=1/2$. For $c=1$ choose $r=13/20$, giving $e^{h(r)-L(r)}>1.2492$. If $0<c<h(r)/L(r)$ and $m=\lfloor c/\beta\rfloor$, then $m\beta\to c$ as $\beta\downarrow0$. The same lower-bound argument along this sequence gives $W_{m,\beta}>1$ for all sufficiently small $\beta$. Thus $m_0(\beta)>m$, and taking the lower limit and then the supremum over $c$ and $r$ proves the threshold bound. At $r=41/50$ we have $h(r)/L(r)>7983/5000$.

The two numerical comparisons just used follow by summing $L(r)$ through $j=250$ and bounding the remaining terms, using $\log(j+1)\le j$, by
\[
 (1-r)^2\sum_{j>250}jr^{j-1}
 =r^{250}\bigl(251(1-r)+r\bigr).
\]
Both comparisons are checked by \texttt{verify\_transition.py}.
\end{proof}

\begin{proposition}\label{prop:transition-upper}
There is an absolute constant $C_0>0$ such that, if $0<\beta\le1$, $m\ge3$ and
\begin{equation}\label{eq:transition-condition}
 \beta^2m\ge C_0\bigl(\log D_m+\log(2em)\bigr),
\end{equation}
then $W_{m,\beta}=(m+1)^{-\beta}$, and the nonzero extremizers are precisely the scalar multiples of coordinate powers. Consequently
\[
 m_0(\beta)=O\bigl(\beta^{-2}\log(2/\beta)\bigr)\qquad(\beta\downarrow0).
\]
For a sufficiently large absolute constant $A$, the sequence
\[
 \beta_m=A\sqrt{\frac{\log(2em)}m}
\]
tends to zero and satisfies $W_{m,\beta_m}\le1$ for every $m\ge1$, with $W_{m,\beta_m}=(m+1)^{-\beta_m}\to1$ for all sufficiently large $m$.
\end{proposition}
\begin{proof}
We may take $C_0=10^4$ in \eqref{eq:transition-condition}. Since $D_m\ge1$ and $\beta\le1$, this condition implies $\beta m\ge10^4\log(2em)$ and $m\ge10^4\log(2em)$. Normalize $\norm P_\infty=1$ and put $q=q_m$,
\[
 K=\left\lfloor\frac{\beta m\log2}{64}\right\rfloor,
 \qquad R_k=\sum_{s(\alpha)=k}|a_\alpha|^2.
\]
Then $2\le K<m/4$. For $2\le k\le K$, set $\theta=k/m$ and $t=\beta q_k/\theta=2\beta m/(k+1)$. Since $1/q=\theta/q_k+(1-\theta)/2$, H\"older's inequality gives
\[
 J_{m,\beta}(P;\{s(\alpha)=k\})^q
 \le\left(\sum_{s(\alpha)=k}|a_\alpha|^{q_k}
  \left(\frac{m+1}{d(\alpha)}\right)^t\right)^{\theta q/q_k}
 R_k^{(1-\theta)q/2}.
\]
In the coloring argument of Lemma~\ref{lem:layer}, the weight $\prod_i(j_i+1)^{-t}$ is constant on each composition $(j_1,\ldots,j_k)$ of $m$. The sum in parentheses is thus bounded by
\[
 B_k^{q_k}\frac{k^k}{k!}(m+1)^t
 \sum_{\substack{j_1+\cdots+j_k=m\\ j_i\ge1}}
 \prod_{i=1}^k(j_i+1)^{-t}.
\]
Here $t\ge4\beta m/(3k)\ge256/(3\log2)$ and $8t/15\ge3$. We have $V_{1,1}(8t/15)\le V_{1,1}(3)\le2$ by comparison with the integral of $(2/(x+1))^3$ on $[1,\infty)$. Lemma~\ref{lem:composition-refined} therefore yields
\begin{equation}\label{eq:transition-layer}
 J_{m,\beta}(P;\{s(\alpha)=k\})^q\le c_k R_k^{b_k},
 \qquad b_k=\frac{m-k}{m+1},
\end{equation}
where
\[
 c_k=\left(B_k^{q_k}\frac{k^k}{k!}k2^{k-1}\right)^{(k+1)/(m+1)}
 \left(\frac{m+1}{2^{k-1}(m-k+2)}\right)^{\beta q}.
\]
The identities $\theta q/q_k=(k+1)/(m+1)$ and $t\theta q/q_k=\beta q$ account for the exponents. By Lemma~\ref{lem:linear-B-bound}, $B_k\le e^{(k-1)/8}$, so the logarithm of the first parenthesis is at most $3k$. Since $m$ is large and $k\le K$, we also have
\[
 \log\frac{m+1}{m-k+2}\le\frac{k-1}{m-k+2}\le\frac{(k-1)\log2}{4}.
\]
Consequently
\[
 \log c_k
 \le\frac{3k(k+1)}{m+1}-\frac34\beta q(k-1)\log2
 \le\left(\frac9{64}-\frac34\right)\beta(k-1)\log2
 \le-\frac{\beta(k-1)\log2}{2},
\]
where we used $k+1\le3k/2$, $k\le\beta m\log2/64$, $k\le2(k-1)$ and $q\ge1$.

If $R_k\ge m^{-16}$, then
\[
 R_k^{b_k-1}\le\exp\left(\frac{16(k+1)\log m}{m+1}\right)
 \le\exp\left(\frac{\beta(k-1)\log2}{4}\right),
\]
using $k+1\le3(k-1)$ and $\beta m\ge10^4\log(2em)$. Write $\eta=1-2^{-\beta/4}$. Thus $c_kR_k^{b_k}\le(1-\eta)R_k$. If $R_k<m^{-16}$, then $c_k\le1$. Since $k\le m\log2/64$ and $m\ge10^4$, we have
\[
 1-b_k=\frac{k+1}{m+1}\le\frac{\log2}{64}+\frac1{m+1}<\frac1{16}.
\]
Thus $c_kR_k^{b_k}\le m^{-15}$. Summing \eqref{eq:transition-layer} gives an upper bound of $(1-\eta)\sum_{k=2}^K R_k+m^{-14}$ for those layers.

For the remaining supports, Lemma~\ref{lem:divisor-weight} and the classical constant give
\[
 J_{m,\beta}(P;\{s(\alpha)>K\})\le (m+1)^\beta 2^{-\beta(K+1)}D_m.
\]
The logarithm of this upper bound is at most
\[
 \log(m+1)+\log D_m-\frac{\beta^2m(\log2)^2}{64}
 \le-16\log m
\]
by \eqref{eq:transition-condition}. Using \eqref{eq:pure-layer} for $k=1$, and Parseval, we obtain
\begin{align*}
 J_{m,\beta}(P)^q
 &\le R_1^{q-1}+(1-\eta)(1-R_1)+2m^{-14}\\
 &\le1-\frac\eta2(1-R_1)+2m^{-14}.
\end{align*}
For the last inequality, concavity gives $R_1^{q-1}\le1-(q-1)(1-R_1)$, and $2/(m+1)\le\eta/2$ since $\eta\ge\beta(1-2^{-1/4})\ge\beta/8$ and $\beta m\ge10^4\log(2em)$.

This bound holds in every dimension and implies $J_{m,\beta}(S)\le2\norm S_\infty$ for every $m$-homogeneous polynomial $S$. If $J_{m,\beta}(P)\ge1$, it also gives $1-R_1\le4m^{-14}/\eta\le32m^{-13}$ (using $\beta m\ge1$). By Lemma~\ref{lem:layer}, $\max_j|a_{me_j}|\ge R_1$. Hence $\max_j|a_{me_j}|\ge1-1/(1024m^4)$, as $m\ge10^4$. The argument with $\varepsilon=1/(1024m^4)$ in the proof of Theorem~\ref{thm:fixed} now applies by Lemma~\ref{lem:criterion}. This proves the formula and the equality assertion.

By \cite[Theorem~A]{PTgrowth}, there is an absolute $C_1$ such that $\log D_m\le C_1\log(2em)$. Since $m/\log(2em)$ is increasing for $m\ge1$, \eqref{eq:transition-condition} holds for every $m$ beyond a constant multiple of $\beta^{-2}\log(2/\beta)$, for $\beta$ sufficiently small. This gives the asserted order of $m_0(\beta)$. Taking $A^2\ge C_0(C_1+1)$ proves the claim for $\beta_m\le1$ in degrees $m\ge3$. For the degrees with $\beta_m>1$, monotonicity of $W_{m,\beta}$ in $\beta$ gives $W_{m,\beta_m}\le W_{m,1}$, which is at most one for all sufficiently large $m$ by the first part. For the finitely many remaining degrees increase $A$ if necessary, using $W_{m,\beta}\le D_m(m+1)^{-\beta}$, a consequence of Lemma~\ref{lem:divisor-weight}. Finally $\beta_m\log(m+1)\to0$, which gives the stated limit.
\end{proof}

\begin{corollary}\label{cor:transition-classical}
We have
\[
 \log_2\bigl(\limsup_{m\to\infty}D_m\bigr)
 \le\limsup_{\beta\downarrow0}\beta m_0(\beta),
\]
where both sides are understood in the extended real sense. In particular, if $m_0(\beta)=O(\beta^{-1})$ as $\beta\downarrow0$, then the classical polynomial Bohnenblust--Hille constants are uniformly bounded.
\end{corollary}
\begin{proof}
If $m\ge m_0(\beta)$, then \eqref{eq:transition-classical} gives
\[
 D_m\le 2^{m\beta}(m+1)^{-\beta}.
\]
If $\limsup_{\beta\downarrow0}\beta m_0(\beta)=\infty$, there is nothing to prove. Otherwise fix $C>\limsup_{\beta\downarrow0}\beta m_0(\beta)$. For all sufficiently large $m$, taking $\beta=C/m$ gives $m_0(C/m)\le m$. It follows that
\[
 D_m\le2^C(m+1)^{-C/m}\le2^C.
\]
Taking the upper limit as $m\to\infty$ and then the infimum over such $C$ proves the assertion.
\end{proof}

\appendix
\section{Reproduction of the numerical comparisons}\label{sec:reproduction}
The finite comparisons used in the proofs require no supplementary data. The trial parameters and the interval-arithmetic programs are contained in this article: they are embedded as attachments in the PDF and as \texttt{filecontents*} environments in the \LaTeX{} source. The attachments can be saved from a PDF reader that supports embedded files; alternatively, compiling the source in a clean directory writes the programs in that directory. For TeX Live, the compilation may require setting the environment variable \texttt{buf\_size} to 2000000, owing to the length of the embedded data lines.

\begin{center}
\begin{tabular}{ll}
\toprule
Range & Program or program family\\
\midrule
$m\ge43$ & \texttt{\detokenize{verify_uniform43.py}}\\
$35\le m\le42$ & \texttt{\detokenize{verify_degrees35to42.py}}\\
$m=34$ & \texttt{\detokenize{verify_degree34.py}}\\
$29\le m\le33$ & \texttt{\detokenize{weighted_bh_verify_*.py}}\\
$21\le m\le28$ & Degree-specific programs\\
$m=20$ & Complete regional and local comparisons\\
Transition estimates & \texttt{\detokenize{verify_transition.py}}\\
\bottomrule
\end{tabular}
\end{center}

The driver \texttt{\detokenize{verify_all.py}} executes all twenty-two retained comparison programs, including the three degree-$20$ programs and the transition comparison. Use Python~3 with \texttt{mpmath} and \texttt{numpy} installed, and run \texttt{python verify\_all.py} in the directory containing the extracted programs. Assertions must remain enabled. No numerical optimizer or previously computed acceptance flags are required for the proof comparisons. The interval programs use outward-rounded enclosures with 45 or 60 decimal digits of working precision. Integer comparisons are exact. The analytical reductions specify the domains on which these finite comparisons suffice. The declared bounds in degree $20$ and the close comparisons in degree $21$ are also tested explicitly against the rational thresholds in the text.

The file \texttt{\detokenize{verification_record.txt}} contains the reproduced outputs, the Python and package versions, exit statuses and SHA-256 digests of the executed programs. For degree $20$, \texttt{\detokenize{verify_degree20_local_combined.py}} imports the Wiener component program and recomputes the constants of Proposition~\ref{prop:20-combined}; \texttt{\detokenize{verify_degree20_local_contraction.py}} tests the contraction; and \texttt{\detokenize{verify_degree20_complete.py}} checks the regional vertex bounds and the full rational covering in Lemma~\ref{lem:20-cover}. The latter uses only the embedded parameters and subdivisions and checks that there are no uncovered cells.

\subsection*{Declaration of AI use}
The first two authors have long been interested in the inequalities established in \cite{CDS}. In \cite{MNP}, D.M.P. and his coauthors obtained bounds independent of the degree for the constants in inequality (2.1) of \cite[Remarks~2.2(3)]{CDS}. More recently, D.N.-A. and his coauthors proved in \cite{CNS} that the corresponding optimal constants converge to one. Improving the constants in the weighted Bohnenblust--Hille inequality of \cite[Theorem~2.1]{CDS} was already an ongoing research project of the three authors.

The use of ChatGPT (OpenAI), in the context of the DARPA Exponentiating Mathematics program led by E.V.T., helped us bring this project to completion. We conceived the main argument of Theorem~\ref{thm:fixed}, with ChatGPT assisting in the identification of relevant references and in the choice and optimization of the estimates leading to the threshold $m=43$ for $\beta=1/2$. ChatGPT carried out the computational comparisons, which are supported by the embedded interval-arithmetic and integer certificates. For degree $20$, the authors developed a refinement of Kulikov's inequality that they had long envisaged. ChatGPT also assisted in developing the proofs of the quantitative transition estimates and in preparing the manuscript.

The authors take full responsibility for the mathematical content of the article.

\subsection*{Competing interests}
The authors declare that they have no competing interests.

\subsection*{Acknowledgments}\begingroup\emergencystretch=2em
D. N\'u\~nez-Alarc\'on and D. M. Pellegrino acknowledge partial support from CNPq through grants \mbox{406457/2023-9} and \mbox{403964/2024-5}. D. M. Pellegrino is also supported by CNPq grant \mbox{305807/2025-0}. E. V. Teixeira is supported by the Grayce B. Kerr Chair at Oklahoma State University and partially by the DARPA Exponentiating Mathematics (ExpMath) program under Agreement No. HR0011262E029.\par\endgroup

\end{document}